\pdfoutput=1
\documentclass[aap,preprint]{imsart}

\RequirePackage{amsthm,amsmath,amsfonts,amssymb,mathtools}
\RequirePackage[authoryear,round]{natbib}
\RequirePackage{microtype}
\RequirePackage{needspace}
\RequirePackage[colorlinks=true,linkcolor=blue,citecolor=blue,urlcolor=blue]{hyperref}

\startlocaldefs
\allowdisplaybreaks
\numberwithin{equation}{section}
\newtheorem{theorem}{Theorem}[section]
\newtheorem{proposition}[theorem]{Proposition}
\newtheorem{lemma}[theorem]{Lemma}
\newtheorem{corollary}[theorem]{Corollary}

\theoremstyle{definition}

\newtheorem{example}[theorem]{Example}

\newtheorem{remark}[theorem]{Remark}

\newcommand{\e}{\mathbb{E}}
\DeclareMathOperator{\va}{Var}
\newcommand{\p}{\mathbb{P}}

\newcommand{\JJ}{\mathcal{J}}

\newcommand{\ind}{\mathbf1}
\endlocaldefs

\begin{document}
\begin{frontmatter}

\title{A Cram\'er-Type Moderate Deviation Theorem for Self-Normalized
Sums of Locally Dependent Random Variables}
\runtitle{Self-normalized sums under local dependence}
\runauthor{J.-D. Zhang, S.-H. Liu and Z.-S. Zhang}

\begin{aug}
\author[A]{\fnms{Jin-Dong}~\snm{Zhang}\ead[label=e1]{12431115@mail.sustech.edu.cn}}
\author[B]{\fnms{Song-Hao}~\snm{Liu}\ead[label=e2]{liusonghao@dlut.edu.cn}}
\author[A,C]{\fnms{Zhuo-Song}~\snm{Zhang}\ead[label=e3]{zhangzs3@sustech.edu.cn}}

\address[A]{Department of Statistics and Data Science, Southern University of Science and Technology\printead[presep={,\ }]{e1}}
\address[B]{School of Mathematical Sciences, Dalian University of Technology\printead[presep={,\ }]{e2}}
\address[C]{Shenzhen International Center for Mathematics, Southern University of Science and Technology\printead[presep={,\ }]{e3}}
\end{aug}

\begin{abstract}
We establish a Cram\'er-type moderate deviation theorem for self-normalized sums of $n$ locally dependent random variables under finite fourth-moment conditions. The self-normalizer is constructed by truncating local covariance corrections at a data-driven cutoff determined by a trimmed sum of squared observations. Under a two-layer local dependence structure in which each outer dependence neighborhood intersects a uniformly bounded number of outer neighborhoods, if the normalized fourth-moment sum is of order $n^{-1}$, then the relative error of the normal tail approximation is $O\bigl((1+x^3)/\sqrt{n}\bigr)$ uniformly for $0<x\le cn^{1/6}$ for a sufficiently small constant $c>0$ and sufficiently large $n$. The proof combines exponential-moment estimates for quadratic transforms with Stein's method and a recursive argument. Applications include $m$-dependent sequences, simultaneous inference for high-dimensional means, sums of random variables admitting a bounded-degree dependency graph, and incomplete $U$-statistics whose observation pairs are selected by a graph of bounded maximum degree.
\end{abstract}



\pdfsubject{}
\end{frontmatter}

\section{Introduction}
The central limit theorem provides a normal approximation to the distribution of a standardized sum. For a sum of $n$ independent and identically distributed (i.i.d.) random variables with positive variance and a finite third absolute moment, the Berry--Esseen bound yields a uniform absolute error of order $n^{-1/2}$. When a threshold $x>0$ grows with $n$, as frequently occurs in multiple testing, the standard normal tail probability $1-\Phi(x)$ can be much smaller than this absolute error bound, where $\Phi$ denotes the standard normal distribution function.

Cram\'er-type moderate deviation theorems, initiated by \citet{Cramer1938}, address this limitation by approximating the tail ratio $\mathbb{P}(S_n/\sqrt{\operatorname{Var}(S_n)}\ge x)/(1-\Phi(x))$ over a growing range of $x$. For each $n\ge1$, let $X_1,\ldots,X_n$ be centered i.i.d.\ random variables and write $S_n=\sum_{i=1}^n X_i$. Assume that $\operatorname{Var}(X_1)=\sigma^2>0$ and that $\mathbb{E}\exp(t_0|X_1|/\sigma)\le c_0$ for constants $t_0>0$ and $c_0>0$ independent of $n$. As shown in \citet[Chapter~VIII]{petrov1975sums}, there exist positive constants $a_0$ and $C_0$, depending only on $c_0$ and $t_0$, such that
\[
 \left|\frac{\mathbb{P}(S_n/(\sqrt{n}\,\sigma)\ge x)}{1-\Phi(x)}-1\right|
 \le C_0\frac{1+x^3}{\sqrt{n}}
\]
uniformly for $0\le x\le a_0 n^{1/6}$. Both the order of the relative error and the range of $x$ are optimal in general.

However, in practice, the true variance of $X_i$ is unknown and exponential moment conditions may fail to hold. It is therefore natural to ask whether a data-driven normalizer can replace the unknown standard deviation while preserving the same relative error bound under weaker moment conditions. Self-normalized sums address both issues simultaneously, and indeed require only finite-moment assumptions. For independent centered random variables $X_1,\ldots,X_n$ with finite third absolute moments, write $S_n=\sum_{i=1}^n X_i$ and $V_n=\sqrt{\sum_{i=1}^n X_i^2}$, and define the self-normalized sum as $S_n/V_n$ when $V_n>0$, setting $S_n/V_n=0$ when $V_n=0$. A classical motivation for studying this ratio comes from the one-sample $t$-test. For $n\ge2$, Student's $t$-statistic is given by $t_n = S_n/(\sqrt{n}\,\hat{\sigma}_n)$, where $\hat{\sigma}_n^2 = (n-1)^{-1}\sum_{i=1}^n (X_i-S_n/n)^2$, and its upper tail probability is related to that of $S_n/V_n$ by the exact identity
\[
 \mathbb{P}(t_n \ge x)
 =
 \mathbb{P}\!\left(
    \frac{S_n}{V_n} \ge x
    \left(\frac{n}{n+x^2-1}\right)^{1/2}
 \right),
 \qquad x\ge 0.
\]

Limit theorems for self-normalized sums have been widely studied in the literature. A major breakthrough in this area was achieved by \citet{Shao1997}, who established a self-normalized large deviation theorem for i.i.d.\ sums without any moment assumptions. In the moderate deviation regime for i.i.d.\ random variables, \citet{shao1999cramer} established a Cram\'er-type moderate deviation theorem for $t_n$ under a finite third absolute moment. Extending this result to independent, non-identically distributed random variables with finite third absolute moments, \citet{Shao-and-Jing2003} proved that
\[
 \frac{\mathbb{P}(S_n/V_n\ge x)}{1-\Phi(x)}
 =1+O\bigl((1+x)^3 L_{3,n}\bigr),\qquad 0\le x\le L_{3,n}^{-1/3},
\]
where $L_{3,n}=(\sum_{i=1}^n\mathbb{E}|X_i|^3)/(\sum_{i=1}^n\mathbb{E}X_i^2)^{3/2}$. In particular, for i.i.d.\ summands, $L_{3,n}=O(n^{-1/2})$, so the tail ratio converges to $1$ uniformly for $0\le x\le a_n$ whenever $a_n>0$ satisfies $a_n=o(n^{1/6})$. \citet{Shao-and-Zhou2016} further extended this theory to self-normalized nonlinear statistics of independent observations, including Studentized $U$-statistics. For comprehensive treatments of self-normalized limit theory and its statistical applications, we refer to \citet{pena2009self} and the survey of \citet{shao-and-wang2013survey}.

For dependent sequences, constructing an appropriate self-normalizer is substantially more subtle because $\operatorname{Var}(S_n)$ involves cross-covariances between distinct summands and may therefore differ from $\mathbb{E}V_n^2$. For instance, in time series inference, \citet{ShaoX2010} introduced a self-normalization approach based on recursive partial sums that avoids specifying a dependence neighborhood or consistently estimating the long-run variance, yielding an asymptotically pivotal but non-Gaussian limit distribution suited to fixed-level confidence intervals rather than Gaussian moderate deviations. To preserve the standard normal limit and obtain Cram\'er-type moderate deviations, \citet{Chen-Shao-Wu-Xu2016} constructed self-normalizers from block sums and established relative tail bounds for geometrically $\beta$-mixing sequences and for processes satisfying geometric moment contraction. \citet{Lan-Gao} developed refined Cram\'er-type moderate deviation theorems for general self-normalized sums based on independent bivariate random vectors to sharpen the bounds for these two classes of processes and to treat $1$-dependent sequences. For square-integrable martingale differences, cross-covariances vanish and $V_n^2$ coincides with the quadratic variation of the partial-sum martingale. \citet{Fan-Shao2025} established Cram\'er-type moderate deviation bounds for martingales self-normalized by $V_n$.

In this paper, we consider the local dependence setting. Local dependence provides another natural framework for studying sums of dependent random variables, originating in normal approximation via Stein's method \citep{stein1972bound,chen2010normal} and the dependency graph formulations of \citet{Baldi-and-Rinott1989} and \citet{BARBOUR1989125}. Under general local dependence assumptions, \citet{ChenandShao} obtained uniform and nonuniform Berry--Esseen bounds by combining Stein's method with concentration inequalities. In the moderate deviation regime for standardized sums, \citet{Raic2007} derived Cram\'er-type tail bounds for dependency graphs via a Cram\'er-tilted modification of Stein's equation, and \citet{Chen-Fang-Shao2013} developed general Cram\'er-type moderate deviations from Stein identities. Subsequently, \citet{Fang-Luo-Shao2020} established refined Cram\'er-type moderate deviations with skewness corrections for sums of local statistics, while \citet{Liu-and-zhang-Cramer-type} obtained Cram\'er-type moderate deviation bounds under general local dependence and exponential-moment conditions using Stein's method and a recursive argument. For self-normalized sums under local dependence, \citet{zhang2021berryesseen} obtained Berry--Esseen bounds using a normalizer based on local covariance terms, and further refinements for both self-normalized and standardized sums were developed by \citet{Cai-Shao-Zhang2026}. While these Berry--Esseen bounds control the absolute distributional error, establishing relative-error bounds for tail probabilities in the moderate deviation regime requires substantially more refined techniques.

Under local dependence, the choice of self-normalizer poses a fundamental difficulty. Let $\{X_i : i\in\mathcal{J}\}$ be centered random variables indexed by a finite set $\mathcal{J}$, and set
\[
 S=\sum_{i\in\mathcal{J}}X_i,\qquad
 Y_i=\sum_{j\in\mathcal{A}_i}X_j,
\]
where each $\mathcal{A}_i\subseteq\mathcal{J}$ is a dependence neighborhood containing $i$ such that $X_i$ is independent of $\{X_j : j\in\mathcal{J}\setminus\mathcal{A}_i\}$. Then
\[
 \mathbb{E}\sum_{i\in\mathcal{J}}X_iY_i
 =\operatorname{Var}(S),
\]
so $\sum_{i\in\mathcal{J}}X_iY_i$ is a natural replacement for the usual sum of squares $\sum_{i\in\mathcal{J}}X_i^2$, yielding the untruncated self-normalizer $V=\bigl(\sum_{i\in\mathcal{J}}X_iY_i\bigr)_+^{1/2}$ used in \citet{zhang2021berryesseen}. However, $\sum_{i\in\mathcal{J}}X_iY_i$ contains signed cross-product terms and may suffer from severe cancellation. With $T=S/V$ when $V>0$ and $T=0$ when $V=0$, the untruncated statistic $T$ can fail to satisfy the normal tail approximation even for a $1$-dependent sequence with finite moments of order higher than four, see Example~\ref{ex:s4-heavy-ma}.

In this paper, we overcome this difficulty by truncating the local covariance corrections. Put
\[
 r_i=X_iY_i-X_i^2,\qquad
 \chi_t(u)=\operatorname{sgn}(u)\min\{|u|,t\}\quad (t\ge0),
\]
and define
\[
 \widetilde{V}^2
 =\left(
    \sum_{i\in\mathcal{J}}\bigl\{X_i^2+\chi_\tau(r_i)\bigr\}
   \right)_+
 =\left(
    \sum_{i\in\mathcal{J}}X_iY_i
    +\sum_{i\in\mathcal{J}}\{\chi_\tau(r_i)-r_i\}
   \right)_+,
\]
with $\widetilde{V}=(\widetilde{V}^2)^{1/2}$. Set $\widetilde{T}=S/\widetilde{V}$ when $\widetilde{V}>0$ and $\widetilde{T}=0$ when $\widetilde{V}=0$. Here the data-driven cutoff $\tau$ is given by
\[
 \tau=|\mathcal{J}|^{-1/2}\sum_{j\in\mathcal{I}}X_j^2,
\]
where $\mathcal{I}\subseteq\mathcal{J}$ denotes the index set corresponding to the $\lfloor|\mathcal{J}|-\sqrt{|\mathcal{J}|}\rfloor$ smallest values of $\{X_j^2 : j\in\mathcal{J}\}$.

Our main result provides explicit moderate deviation bounds for centered random variables with finite fourth moments and $B^2=\operatorname{Var}(S)>0$ satisfying the two-layer local dependence conditions \textup{(LD1)} and \textup{(LD2)} formulated in Section~\ref{sec:coro}. Writing $L=\sum_{i\in\mathcal{J}}\mathbb{E}|X_i|^4$ and letting $\kappa$ denote an upper bound on the maximum number of outer dependence neighborhoods intersecting any single outer neighborhood, we introduce an explicit error parameter $\delta$ depending on $\kappa$, $|\mathcal{J}|$, and the normalized fourth-moment sum $L/B^4$. Theorem~\ref{thm:s3-main} establishes an absolute constant $C_1>0$ such that
\[
 \left|\frac{\mathbb{P}(\widetilde{T}\ge x)}{1-\Phi(x)}-1\right|
 \le C_1(1+x^3)\delta
\]
for every $x>0$ satisfying $(1+x^3)\delta\le 1/C_1$, and the same bound holds with $\mathbb{P}(\widetilde{T}\ge x)$ replaced by $\mathbb{P}(\widetilde{T}\le -x)$. In particular, if $L/B^4=O(|\mathcal{J}|^{-1})$ and $\kappa=O(1)$, then $\delta=O(|\mathcal{J}|^{-1/2})$, so for $|\mathcal{J}|$ sufficiently large the relative error is $O\bigl((1+x^3)/\sqrt{|\mathcal{J}|}\bigr)$ uniformly for $0<x\le c|\mathcal{J}|^{1/6}$ with a sufficiently small constant $c>0$. Consequently, both tail ratios converge to $1$ uniformly for $0<x\le a_{|\mathcal{J}|}$ whenever $a_{|\mathcal{J}|}>0$ satisfies $a_{|\mathcal{J}|}=o(|\mathcal{J}|^{1/6})$. Corollary~\ref{cor:s3-trimmed} makes the dependence of both the error bound and the range of $x$ on $\kappa$ and the uniform fourth-moment parameter explicit. We further demonstrate via explicit counterexamples that neither the exponential dependence on $\kappa$ nor the fourth-moment condition can be relaxed in general, see Remarks~\ref{rem:exponential-neighborhood} and~\ref{rem:fourth-moment-sharpness}.

The proof simultaneously accounts for local dependence among the summands and the global dependence introduced by the random cutoff $\tau$. We first bracket the random truncation function $\chi_\tau$ between two deterministic truncation functions on an event controlled by concentration inequalities for the trimmed sum of squares $\sum_{j\in\mathcal{I}}X_j^2$, thereby restoring the local dependence structure in the subsequent analysis. For each resulting deterministic normalizer, we reduce the tail probabilities of the self-normalized statistic to those of an associated linearized statistic. Exponential-moment bounds for the resulting quadratic transforms provide the exponential tilting estimates required in the proof without imposing exponential-moment assumptions on the original random variables. A smoothed Stein equation then decomposes the approximation error into local kernel fluctuations, displacement terms, and covariance-correction terms, which are estimated separately. For $x\ge 1$, the relative error is controlled via a recursive argument. For $0<x<1$, the bound is obtained by comparing the linearized statistic with two self-normalized sums and applying the Berry--Esseen bound of \citet[Theorem~2.1]{zhang2021berryesseen} to each. Finally, the exceptional events on which the denominator is small or the random cutoff falls outside its deterministic bounds are estimated separately and absorbed into the main error bound over the range of $x$ in Theorem~\ref{thm:s3-main}.

As applications, we first treat $m$-dependent sequences, including the heavy-tailed MA(1) model in Example~\ref{ex:s4-heavy-ma}, which illustrates why truncating the local covariance corrections can be indispensable. We next apply our bound to simultaneous inference for a high-dimensional mean vector, allowing arbitrary dependence across coordinates. For sums of random variables admitting a dependency graph, we derive a Cram\'er-type moderate deviation bound with explicit dependence on the maximum degree. In particular, when the observation pairs in an incomplete $U$-statistic are chosen according to the edges of a graph of bounded maximum degree, its line graph serves as a dependency graph for the kernel evaluations. If the number of selected pairs scales linearly with the sample size $N$, then the relative error for both tails is $O\bigl((1+x^3)/\sqrt{N}\bigr)$ uniformly for $0<x\le cN^{1/6}$ with a sufficiently small constant $c>0$.

Throughout the paper, $C$ denotes a positive absolute constant, independent of the distribution and all structural parameters, whose value may change from line to line, whereas $C_1,\ldots,C_8$ denote fixed positive absolute constants, not necessarily equal to one another, that remain unchanged throughout the paper. Moreover, $u_+=\max\{u,0\}$ for $u\in\mathbb{R}$, $|H|$ denotes the cardinality of a finite set $H$, and for $x\in\mathbb{R}$, $\lfloor x\rfloor$ and $\lceil x\rceil$ denote the greatest integer not exceeding $x$ and the least integer not less than $x$, respectively.

The rest of the paper is organized as follows. Section~\ref{sec:coro} presents the main results, and Section~\ref{sec:examples} gives the applications. Sections~\ref{sec:main-proofs} and~\ref{sec:application-proofs} contain the proofs of the main results and of the applications, respectively.

\Needspace{6\baselineskip}

\section{Main results}
\label{sec:coro}

Let $\mathcal J$ be a finite nonempty index set and assume that
$\{X_i,i\in\mathcal J\}$ are real random variables with $\e X_i=0$ and $\e X_i^4<\infty$ for all $i\in\mathcal J$.
Write
\begin{equation}\label{eq:s3-original-scale}
 S=\sum_{i\in\mathcal J}X_i,\qquad
 L=\sum_{i\in\mathcal J}\e X_i^4,\qquad
 B=\sqrt{\va(S)}.
\end{equation}
Assume that $B>0$. For $H\subseteq\mathcal J$, write
\[
 X_H=\{X_i,i\in H\},\qquad S_H=\sum_{i\in H}X_i,\qquad H^c=\mathcal J\setminus H .
\]
In particular, $S_{\mathcal J}=S$ and $S_\varnothing=0$.
Assume the following local dependence conditions with deterministic neighborhoods:
\begin{itemize}
\item[(LD1)] For each $i\in\mathcal J$, there exists $\mathcal A_i\subseteq\mathcal J$ containing $i$ such that $X_i$ is independent of $X_{\mathcal A_i^c}$.
\item[(LD2)] For each $i\in\mathcal J$, there exists $\mathcal B_i\subseteq\mathcal J$ such that $\mathcal B_i\supseteq\mathcal A_i$ and $X_{\mathcal A_i}$ is independent of $X_{\mathcal B_i^c}$.
\end{itemize}
Define
\begin{equation}\label{eq:s3-local-covariance}
 Y_i=S_{\mathcal A_i}=\sum_{j\in\mathcal A_i}X_j,\qquad
 r_i=X_iY_i-X_i^2,\qquad V^2=\Bigl(\sum_{i\in\mathcal J}X_iY_i\Bigr)_+.
\end{equation}
For $t\ge0$, let $\chi_t(u)=\operatorname{sgn}(u)\min\{|u|,t\}$.
Let $(X^2)_{(1)} \leq \cdots \leq (X^2)_{(|\mathcal J|)}$
denote the order statistics of $\{X_j^2, j\in\mathcal J\}$.
Define
\begin{equation}\label{eq:s3-retained-indices}
\mathcal I
=
\left\{
i\in\mathcal J :
i \text{ is the index of one of the first }
\bigl\lfloor|\mathcal J|-\sqrt{|\mathcal J|}\bigr\rfloor
\text{ order statistics}
\right\}.
\end{equation}
Here and below, ties in the order statistics are broken by a fixed deterministic ordering of the index set, so that $|\mathcal I|=\bigl\lfloor|\mathcal J|-\sqrt{|\mathcal J|}\bigr\rfloor$ and $\sum_{i\in\mathcal I}X_i^2=\sum_{r=1}^{\lfloor|\mathcal J|-\sqrt{|\mathcal J|}\rfloor}(X^2)_{(r)}$.
Set
\begin{equation}\label{eq:s3-trimmed-cutoff}
 \begin{aligned}
 \tau&=|\mathcal J|^{-1/2}\sum_{i\in\mathcal I}X_i^2,\\
 R&=\sum_{i\in\mathcal J}\chi_\tau(r_i),\\
 \widetilde V&=\sqrt{\Bigl(\sum_{i\in\mathcal J} X_i^2+R\Bigr)_+}
 =\sqrt{\Bigl(\sum_{i\in\mathcal J} X_iY_i+\sum_{i\in\mathcal J}\{\chi_\tau(r_i)-r_i\}\Bigr)_+}.
 \end{aligned}
\end{equation}
Define
\begin{equation}\label{eq:s3-statistic}
 \widetilde T=
 \begin{cases}S/\widetilde V,&\widetilde V>0,\\0,&\widetilde V=0.\end{cases}
\end{equation}

We truncate the local covariance corrections $X_iY_i-X_i^2$ at $\tau$
because the untruncated statistic $T$ can fail to satisfy
the Cram\'er-type moderate deviation theorem even for a $1$-dependent
sequence, such as Example~\ref{ex:s4-heavy-ma}.
For that model, take $\mathcal J=\{1,\ldots,n\}$ and $x_n=n^{1/8}$.
Then $x_n=o(n^{1/6})$, but
\begin{equation}\label{eq:s4-heavy-failure}
 \frac{\p(T\ge x_n)}{1-\Phi(x_n)}
 \longrightarrow\infty,\qquad n\to\infty.
\end{equation}
The proof of \eqref{eq:s4-heavy-failure} is given in Section~\ref{subsec:proof-heavy-ma}.

We now state a Cram\'er-type moderate deviation bound for $\widetilde T$.
\begin{theorem}\label{thm:s3-main}
Assume \textup{(LD1)} and \textup{(LD2)}. For each $i\in\mathcal J$, let
\[
 \mathcal N_i=\{j\in\mathcal J:\mathcal B_i\cap\mathcal B_j\ne\varnothing\}.
\]
Suppose that there exists a positive integer $\kappa$ such that $\max_{i\in\mathcal J}|\mathcal N_i|\le\kappa$.
Then there exists an absolute constant $C_1>0$ such that, for every $x>0$ satisfying
\begin{equation}\label{en:general-range}
 (1+x^3)\delta\le\frac1{C_1},
\end{equation}
we have
\begin{equation}\label{eq:s3-main-cmd}
 \left|\frac{\p(\widetilde T\ge x)}{1-\Phi(x)}-1\right|
 \le C_1(1+x^3)\delta,
\end{equation}
where
\begin{equation}\label{en:theta}
 \delta=\kappa^4e^{3\kappa}
 \left(1+\frac{\sqrt{|\mathcal J|L}}{B^2}\right)^{3/2}
       \frac{\sqrt L}{B^2}.
\end{equation}
The same bound holds with $\p(\widetilde T\ge x)$ replaced by
$\p(\widetilde T\le-x)$.
\end{theorem}

\begin{remark}
As $|\mathcal J|\to\infty$, when
$L/B^4=O(|\mathcal J|^{-1})$ and $\kappa=O(1)$, we have
$\delta=O(|\mathcal J|^{-1/2})$ by \eqref{en:theta}.
On the range \eqref{en:general-range}, \eqref{eq:s3-main-cmd} thus gives
\[
 \left|\frac{\p(\widetilde T\ge x)}{1-\Phi(x)}-1\right|
 \le C_1(1+x^3)\delta
 =O\!\left(\frac{1+x^3}{\sqrt{|\mathcal J|}}\right).
\]
In particular, the tail ratio tends to one for $x>0$ with
$x=o(|\mathcal J|^{1/6})$. The same conclusions hold for the left tail.
\end{remark}

Under a uniform fourth-moment bound, the relative error can be expressed in terms of the sample size.
\begin{corollary}\label{cor:s3-trimmed}
Let $n=|\mathcal J|$. Assume \textup{(LD1)} and \textup{(LD2)}, and let
$\mathcal N_i$ be as defined in Theorem~\ref{thm:s3-main}.
Suppose that there exists a positive integer $\kappa$ such that $\max_{i\in\mathcal J}|\mathcal N_i|\le\kappa$.
Assume further that, for some $a>0$,
\begin{equation}\label{eq:s3-scaled-moments}
 \max_{i\in\mathcal J}\e|X_i|^4\le\frac{aB^4}{n^2}.
\end{equation}
Use $\mathcal I$, $\tau$ and $\widetilde T$ as defined in
\eqref{eq:s3-retained-indices}, \eqref{eq:s3-trimmed-cutoff} and
\eqref{eq:s3-statistic}, respectively.
Then there exists an absolute constant $C_2>0$ such that, for every integer $n\ge1$,
\begin{equation}\label{eq:s3-trimmed-cmd}
 \left|\frac{\p(\widetilde T\ge x)}{1-\Phi(x)}-1\right|
 \le C_2\theta\frac{1+x^3}{\sqrt n},\qquad
 0<x\le\frac{n^{1/6}}{C_2\theta^{1/3}},
\end{equation}
where
\begin{equation}\label{en:cor-constants}
 \theta=\kappa^4e^{3\kappa}\sqrt a(1+\sqrt a)^{3/2}.
\end{equation}
The same bound holds for $\p(\widetilde T\le-x)/(1-\Phi(x))$.
\end{corollary}

\begin{remark}
On the event $\{\max_i|r_i|\le\tau\}$, we have
$\chi_\tau(r_i)=r_i$ for every $i$. By \eqref{eq:s3-local-covariance} and \eqref{eq:s3-trimmed-cutoff},
$\sum_i\{X_i^2+\chi_\tau(r_i)\}=\sum_i X_iY_i$, and $\widetilde V=V$.
Whenever the two sums agree, $\widetilde T$ reduces to the untruncated statistic $T$.
If the $X_i$ are i.i.d., we may take
$\mathcal A_i=\mathcal B_i=\{i\}$.
Then $Y_i=X_i$ and $r_i=0$ for every $i$, so for any choice of $\tau$,
$\widetilde V^2=V^2=\sum_{i\in\mathcal J}X_i^2$.
Thus $\widetilde T$ reduces to the classical self-normalized sum.
Under our fourth-moment assumption, \eqref{eq:s3-trimmed-cmd} of Corollary~\ref{cor:s3-trimmed}
gives the i.i.d.\ relative error rate $O((1+x^3)/\sqrt n)$ of \citet{Shao-and-Jing2003}
for $0<x\le n^{1/6}/(C_2\theta^{1/3})$.
\end{remark}

\begin{remark}\label{rem:exponential-neighborhood}
Exponential dependence on $\kappa$ of $\delta$ in
Theorem~\ref{thm:s3-main} and $\theta$ in
Corollary~\ref{cor:s3-trimmed} is necessary.
Fix an integer $n>10^{25}$ and set $x_n=n^{1/8}=o(n^{1/6})$.
Let $X_1,\ldots,X_{\lfloor(n+1)/2\rfloor}$ be independent Rademacher variables.
For the remaining indices, choose any integer block size $\kappa$ with
$\log n\le\kappa\le n^{1/12}$. For
$b=1,\ldots,\lfloor n/(2\kappa)\rfloor$ we set
\[
 X_i=
 \begin{cases}
 \xi_b, & \text{if } \lfloor(n+1)/2\rfloor+(b-1)\kappa<i\le\lfloor(n+1)/2\rfloor+b\kappa,\\
 0,     & \text{if } \lfloor(n+1)/2\rfloor+\lfloor n/(2\kappa)\rfloor\kappa<i\le n.
 \end{cases}
\]
The block variables are
independent of one another and of the Rademacher variables, with
\begin{equation}\label{eq:rare-block-law}
\begin{aligned}
 &\p\!\left(\xi_b=\frac{\sqrt{\lfloor(n+1)/2\rfloor}}{x_n}\right)
 =\p\!\left(\xi_b=-\frac{\sqrt{\lfloor(n+1)/2\rfloor}}{x_n}\right)
 =\frac{x_n^4}{2\lfloor(n+1)/2\rfloor^2},\\
 &\p(\xi_b=0)=1-\frac{x_n^4}{\lfloor(n+1)/2\rfloor^2}.
\end{aligned}
\end{equation}
For $1\le i\le\lfloor(n+1)/2\rfloor$ or $\lfloor(n+1)/2\rfloor+\lfloor n/(2\kappa)\rfloor\kappa<i\le n$,
set $\mathcal A_i=\mathcal B_i=\{i\}$.
For $\lfloor(n+1)/2\rfloor<i\le\lfloor(n+1)/2\rfloor+\lfloor n/(2\kappa)\rfloor\kappa$,
take $\mathcal A_i$ and $\mathcal B_i$ to be the block containing $i$. Then
\textup{(LD1)} and \textup{(LD2)} hold with $\max_i|\mathcal N_i|=\kappa$,
and \eqref{eq:s3-scaled-moments} holds with $a=4$.
For the statistic in \eqref{eq:s3-statistic},
\begin{equation}\label{eq:rare-block-relative-lower}
 \frac{\p(\widetilde T\ge x_n)}{1-\Phi(x_n)}-1
 \ge \frac12\,\frac{1+x_n^3}{\sqrt n}\,
             \frac{e^{\kappa/8}}{\kappa}.
\end{equation}
The proof is given in
Section~\ref{subsec:proof-exponential-neighborhood}.
\end{remark}

\begin{remark}\label{rem:fourth-moment-sharpness}
The fourth-moment condition \eqref{eq:s3-scaled-moments} cannot be weakened to moments of order less than $4$ for the $O(n^{-1/2})$ relative error bound in \eqref{eq:s3-trimmed-cmd}, even at $x=1$. Let $\mathcal J=\{1,\ldots,n\}$ with $n=2m$, and set $X_{2k-1}=X_{2k}=\varepsilon_k A_k$ for $1\le k\le m$, where $\varepsilon_1,\ldots,\varepsilon_m$ are independent Rademacher variables, independent of the i.i.d.\ random variables $A_1,\ldots,A_m$ with $\p(A_k>u)=u^{-4}(1+\log u)$ for $u\ge1$. Take $\mathcal A_i=\mathcal B_i=\{2k-1,2k\}$ for $i\in\{2k-1,2k\}$ and $1\le k\le m$. Then \textup{(LD1)} and \textup{(LD2)} hold with $\kappa=2$, and for every fixed $0<p<4$, $\max_{1\le i\le n}\e|X_i|^p\le a_p B^p/n^{p/2}$ for a constant $a_p>0$ independent of $n$. Moreover, $\e|X_i|^4=\infty$ for every $1\le i\le n$. For every even $n\ge e^{10^5}$,
\[
 \frac{\p(\widetilde T\ge1)}{1-\Phi(1)}-1
 \ge 10^{-4}\frac{\log n}{\sqrt n}.
\]
The proof is given in Section~\ref{subsec:proof-fourth-moment-sharpness}.
\end{remark}

\Needspace{6\baselineskip}
\section{Applications}\label{sec:examples}

\subsection{Moderate deviations for \texorpdfstring{$m$}{m}-dependent sequences}

We first apply Corollary~\ref{cor:s3-trimmed} to finitely dependent
sequences, and then give a heavy-tailed MA(1) application.
Throughout this subsection, we take $\mathcal J=\{1,\ldots,n\}$, and $n=|\mathcal J|$. Fix a nonnegative integer $m$, independent of
$n$. We call $\{X_i, i\in\mathcal J\}$ $m$-dependent if the families
$X_I$ and $X_J$ are independent whenever $I,J\subseteq\mathcal J$ are nonempty and
$\min_{i\in I,j\in J}|i-j|>m$.
Use the definitions in \eqref{eq:s3-original-scale}
--\eqref{eq:s3-statistic}, with
$\mathcal A_i=\{j\in\mathcal J:|j-i|\le m\}$. In particular,
\begin{equation}\label{eq:s4-local-sums}
 \begin{split}
 Y_i&=\sum_{\substack{j\in\mathcal J\\|j-i|\le m}}X_j,\qquad
 r_i=X_i\sum_{\substack{j\in\mathcal J\\0<|j-i|\le m}}X_j,\\
 \sum_{i\in\mathcal J}X_iY_i
 &=\sum_{i\in\mathcal J}X_i^2
   +2\sum_{h=1}^m\sum_{\substack{i\in\mathcal J\\i+h\in\mathcal J}}X_iX_{i+h},\\
 \widetilde V^2&=\Bigl(\sum_{i\in\mathcal J}\{X_i^2+\chi_\tau(r_i)\}\Bigr)_+=\Bigl(\sum_{i\in\mathcal J}X_iY_i+\sum_{i\in\mathcal J}\{\chi_\tau(r_i)-r_i\}\Bigr)_+.
 \end{split}
\end{equation}
Use $\mathcal I$ from \eqref{eq:s3-retained-indices}, with
\[
 \tau=\frac1{\sqrt n}
       \sum_{j\in\mathcal I}X_j^2.
\]
By \eqref{eq:s3-local-covariance}, $V^2=(\sum_i X_iY_i)_+$.

\Needspace{6\baselineskip}
With these definitions, Corollary~\ref{cor:s3-trimmed} yields the following result for $m$-dependent sequences.

\begin{theorem}
\label{cor:s4-m-dependent}
Let $\{X_i:i\in\mathcal J\}$ be centered $m$-dependent random variables
such that $0<B^2=\va(S)<\infty$. Suppose that a constant
$a>0$, independent of $n$, satisfies
\begin{equation}\label{eq:s4-moment}
 \max_{i\in\mathcal J}\e|X_i|^4\le aB^4n^{-2}.
\end{equation}
Let $C_2$ be the absolute constant in Corollary~\ref{cor:s3-trimmed}. Then, for every
$n\ge1$,
\begin{equation}\label{eq:s4-clipped-cmd}
 \begin{gathered}
 \left|\frac{\p(\widetilde T\ge x)}{1-\Phi(x)}-1\right|
 \le C_2(8m+1)^4e^{3(8m+1)}\sqrt a(1+\sqrt a)^{3/2}
     \frac{1+x^3}{\sqrt n},\\
 0<x\le\frac{n^{1/6}}
 {C_2(8m+1)^{4/3}e^{8m+1}a^{1/6}(1+\sqrt a)^{1/2}}.
 \end{gathered}
\end{equation}
The same bound holds for $\p(\widetilde T\le-x)/(1-\Phi(x))$.
\end{theorem}

\begin{remark}
For $m=1$, write $S_n=\sum_{i=1}^n X_i$ and
$\rho_n=\sum_{i=1}^{n-1}\e(X_iX_{i+1})/\sum_{i=1}^n\e X_i^2$.
Under their respective assumptions, \citet[Theorem~3.1]{Lan-Gao} and
\eqref{eq:s4-clipped-cmd} of Theorem~\ref{cor:s4-m-dependent} give, respectively,
\begin{align*}
 \frac{\p\!\left(S_n>x\sqrt{\sum_{i=1}^n X_i^2}\right)}
      {1-\Phi\!\left(x/\sqrt{1+2\rho_n}\right)}
 &=1+O\!\left((1+x)^2 n^{-1/4}\right),
 & 0&<x<cn^{1/8},\\[4pt]
 \frac{\p(\widetilde T\ge x)}{1-\Phi(x)}
 &=1+O\!\left((1+x^3)n^{-1/2}\right),
 & 0&<x\le cn^{1/6}.
\end{align*}
The constants in each row depend only on the fixed parameters of the corresponding
theorem. In the first row, adjacent covariances enter the Gaussian scale
$\sqrt{1+2\rho_n}$. In the second, the denominator $\widetilde V$ includes the
truncated local cross terms $\chi_\tau(r_i)$, and the reference tail is $1-\Phi(x)$.
\end{remark}

In the following example, $m=1$, so that
\[
 \sum_i X_iY_i=\sum_i X_i^2
   +2\sum_{\substack{i\in\mathcal J\\i+1\in\mathcal J}}X_iX_{i+1},\qquad
 r_i=X_i(X_{i-1}+X_{i+1}),
\]
where $X_0=X_{n+1}=0$ is used only as an endpoint convention.

\Needspace{6\baselineskip}
The following example applies the corrected denominator to a heavy-tailed MA(1) sequence.

\begin{example}
\label{ex:s4-heavy-ma}
Let $\{\eta_i,i\in\mathbb Z\}$ be independent and identically
distributed with
\begin{equation}\label{eq:s4-heavy-law}
 \p(\eta_i=0)=\frac12,\qquad
 \p(\eta_i=k)=\p(\eta_i=-k)=\frac{k^{-6}}{4\zeta(6)},
 \quad k\ge1,
\end{equation}
where $\zeta(s)=\sum_{k\ge1}k^{-s}$. Set
\begin{equation}\label{eq:s4-heavy-model}
 X_i=\eta_{i-1}+\eta_i,\qquad i\in\mathcal J,\qquad
 \sigma^2=\e\eta_0^2=\frac{\zeta(4)}{2\zeta(6)}.
\end{equation}
Therefore, the sequence $\{X_i,i\in\mathcal J\}$ is $m$-dependent with $m=1$. The observations $X_i$ have finite fourth moments and infinite fifth moments.
There exists an absolute constant $C_3>0$ such that
\[
 \left|\frac{\p(\widetilde T\ge x)}{1-\Phi(x)}-1\right|
 \le C_3\frac{1+x^3}{\sqrt n},\qquad
 0<x\le\frac{n^{1/6}}{C_3}.
\]
The same bound holds for $\p(\widetilde T\le-x)/(1-\Phi(x))$.

With
$x_n=n^{1/8}=o(n^{1/6})$, the
untruncated statistic $T$ satisfies
\[
 \frac{\p(T\ge x_n)}{1-\Phi(x_n)}
 \longrightarrow\infty,\qquad n\to\infty.
\]
\end{example}

\subsection{Simultaneous inference for a high-dimensional mean vector}

For $1\le i\le n$, let $Z_i=(Z_{i1},\ldots,Z_{ip})^\top$ be the observed
vectors, where $p=p_n$ may grow with $n$. Write $\e Z_{ij}=\mu_j$ for every
$i$ and let $\mu=(\mu_1,\ldots,\mu_p)^\top$. We allow arbitrary dependence
between coordinates. For each $j$, assume that the centered observations
$\{Z_{ij}-\mu_j:1\le i\le n\}$ satisfy \textup{(LD1)} and \textup{(LD2)} with
deterministic neighborhoods $\mathcal A_{ij}\subseteq\mathcal B_{ij}
\subseteq\{1,\ldots,n\}$. The sets $\mathcal A_{ij}$ used to
compute the statistic are specified in advance. Put
$\mathcal N_{ij}=\{t:\mathcal B_{ij}\cap\mathcal B_{tj}\ne\varnothing\}$
and assume $\max_{i,j}|\mathcal N_{ij}|\le\kappa$
for a constant $\kappa\ge1$ independent of $n,p$. Suppose that there are
constants $M,b>0$, also independent of $n,p$, such that
\begin{equation}\label{eq:bonf-uniform}
 \max_{\substack{1\le i\le n\\1\le j\le p}}\e|Z_{ij}-\mu_j|^4\le M,
 \qquad
 \min_{1\le j\le p}\va\!\left(\sum_{i=1}^n(Z_{ij}-\mu_j)\right)\ge bn.
\end{equation}

For a candidate mean $u\in\mathbb R$ in coordinate $j$, put
$X_{ij}(u)=Z_{ij}-u$ and define
\[
 Y_{ij}(u)=\sum_{t\in\mathcal A_{ij}}X_{tj}(u),\qquad
 S_{nj}(u)=\sum_{i=1}^n X_{ij}(u).
\]
Let $(X^2)_{(1)j}(u)\le\cdots\le(X^2)_{(n)j}(u)$ denote the order
statistics of $\{X_{ij}^2(u):1\le i\le n\}$.
Define
\[
 \mathcal I_j(u)=\left\{i\in\{1,\ldots,n\}:
 i\text{ is the index of one of the first }
 \lfloor n-\sqrt n\rfloor\text{ order statistics}\right\}.
\]
Set
\begin{equation}\label{eq:bonf-stat}
 \begin{aligned}
 r_{ij}(u)&=X_{ij}(u)Y_{ij}(u)-X_{ij}^2(u),
 &\tau_{nj}(u)&=\frac1{\sqrt n}
       \sum_{i\in\mathcal I_j(u)}X_{ij}^2(u),\\
 \widetilde V_{nj}^2(u)&=
 \left(\sum_{i=1}^n\{X_{ij}^2(u)+\chi_{\tau_{nj}(u)}(r_{ij}(u))\}\right)_+,
 &\widetilde T_{nj}(u)&=\frac{S_{nj}(u)}{\widetilde V_{nj}(u)} .
 \end{aligned}
\end{equation}
Here $\widetilde V_{nj}(u)$ is the nonnegative square root, and we set
$\widetilde T_{nj}(u)=0$ if $\widetilde V_{nj}(u)=0$.
Let $\bar{Z}_j=n^{-1}\sum_{i=1}^n Z_{ij}$ be the sample mean in coordinate $j$.

\begin{theorem}
\label{cor:bonf-mean}
Assume the local dependence conditions above and \eqref{eq:bonf-uniform}.
Fix $0<\alpha<1$ and suppose that $p=p_n\to\infty$ with $\log p=o(n^{1/3})$.
For each $1\le j\le p$, define
\begin{equation}\label{eq:bonf-ci}
 I_{nj}=\left[\bar Z_j-\frac{z}{n}\widetilde V_{nj}(\bar Z_j),\,
              \bar Z_j+\frac{z}{n}\widetilde V_{nj}(\bar Z_j)\right],
 \qquad z=\Phi^{-1}\!\left(1-\frac{\alpha}{2p}\right).
\end{equation}
Then
\[
 \liminf_{n\to\infty}\p\!\left(\bigcap_{j=1}^{p_n}\{\mu_j\in I_{nj}\}\right)
 \ge 1-\alpha .
\]
\end{theorem}

The intervals in \eqref{eq:bonf-ci} use all $n$ observations and apply to nonidentically distributed observations with the prescribed local dependence neighborhoods.

\begin{remark}
Under uniform geometric moment contraction of order three and a uniform positive
lower bound on the long-run variances, \citet[Corollary~5.1]{Chen-Shao-Wu-Xu2016}
use interlaced blocks to obtain simultaneous intervals for $\log p=o(n^{1/4})$.
Under local dependence with fixed $\kappa$ and the moment and variance bounds
in \eqref{eq:bonf-uniform}, the intervals in \eqref{eq:bonf-ci} use all $n$
observations and allow $\log p=o(n^{1/3})$.
\end{remark}

\begin{remark}
In high-dimensional simultaneous inference for means, the Gaussian approximation
and multiplier bootstrap framework of \citet{Chernozhukov-Chetverikov-Kato2013,MR3693963}
approximates the distribution of the maximum of
sums of i.i.d.\ high-dimensional random vectors, typically under exponential-tail
or higher-order moment assumptions on the coordinatewise maxima.
For i.i.d.\ observation vectors with uncorrelated coordinates,
\citet[Theorem~2.1]{Qiu-Chen-Shao2025} give a relative Gaussian tail approximation
for the maximum of the absolute self-normalized sums.
Theorem~\ref{cor:bonf-mean} instead establishes a simultaneous coverage lower bound
under local dependence within each coordinate using only uniform fourth-moment
bounds. The observations need not be identically distributed, and dependence
across coordinates is unrestricted.
\end{remark}

\subsection{Dependency graphs}

Let $G=(\mathcal J,\mathcal E)$ be a deterministic simple undirected graph.
It is a dependency graph for $(X_i)_{i\in\mathcal J}$ if, whenever two
disjoint vertex sets have no edge between them, the corresponding random
vectors are independent \citep{Baldi-and-Rinott1989,BARBOUR1989125}. This is an unconditional independence condition.
Write $n=|\mathcal J|$ and let $d$ be an upper bound on the maximum degree.
Take the closed neighborhoods
\begin{equation}\label{eq:graph-neighborhoods}
 \mathcal A_i=\{i\}\cup\{j:\{i,j\}\in\mathcal E\},\qquad
 Y_i=\sum_{j\in\mathcal A_i}X_j,\qquad r_i=X_iY_i-X_i^2.
\end{equation}
Use the retained index set $\mathcal I$ from
\eqref{eq:s3-retained-indices} and set
\begin{equation}\label{eq:graph-normalizer}
 \tau=\frac1{\sqrt n}\sum_{i\in\mathcal I}X_i^2,\qquad
 \widetilde V^2=
 \left(\sum_{i\in\mathcal J}X_i^2+
       \sum_{i\in\mathcal J}\chi_\tau(r_i)\right)_+.
\end{equation}
As in \eqref{eq:s3-statistic}, $\widetilde T=S/\widetilde V$ when
$\widetilde V>0$, and $\widetilde T=0$ otherwise.

\begin{theorem}\label{cor:dependency-graph-cmd}
Suppose that $G$ is a dependency graph for centered random variables
$(X_i)_{i\in\mathcal J}$, that its maximum degree is at most $d$, and that
$B^2=\va(\sum_iX_i)>0$. Assume, for some $a>0$, that
\begin{equation}\label{eq:graph-fourth-moment}
 \max_{i\in\mathcal J}\e|X_i|^4\le aB^4/n^2.
\end{equation}
Let $C_2$ be the absolute constant in Corollary~\ref{cor:s3-trimmed}.
For every $x$ satisfying
\begin{equation}\label{eq:graph-deviation-range}
 0<x\le
 \frac{n^{1/6}}{C_2(d+1)^{16/3}e^{(d+1)^4}a^{1/6}(1+\sqrt a)^{1/2}},
\end{equation}
we have
\begin{equation}\label{eq:graph-cmd}
 \left|\frac{\p(\widetilde T\ge x)}{1-\Phi(x)}-1\right|
 \le C_2(d+1)^{16}e^{3(d+1)^4}\sqrt a(1+\sqrt a)^{3/2}
      \frac{1+x^3}{\sqrt n}.
\end{equation}
The same bound holds with $\p(\widetilde T\ge x)$ replaced by
$\p(\widetilde T\le -x)$.
In particular, if $d$ and $a$ are fixed, both tail ratios tend to one
uniformly for $0<x\le b_n$ whenever $b_n>0$ and $b_n=o(n^{1/6})$.
\end{theorem}

\begin{remark}
Normal approximation bounds for sums of random variables admitting a dependency
graph have been extensively studied via Stein's method, including Berry--Esseen
bounds for standardized sums \citep{Baldi-and-Rinott1989,BARBOUR1989125,ChenandShao,chen2010normal}
and for self-normalized sums \citep{zhang2021berryesseen,Cai-Shao-Zhang2026}.
Cram\'er-type moderate deviation bounds for standardized sums on dependency
graphs and sums of local statistics were established by \citet{Raic2007},
\citet{Fang-Luo-Shao2020}, and \citet{Liu-and-zhang-Cramer-type}, using the
population variance together with boundedness or exponential-moment conditions.
Theorem~\ref{cor:dependency-graph-cmd} instead controls relative tail errors
for the self-normalized statistic $\widetilde T$ using only the fourth-moment
condition \eqref{eq:graph-fourth-moment}.
\end{remark}

\subsection{Graph-designed incomplete \texorpdfstring{$U$}{U}-statistics}

Let $Z_1,\ldots,Z_N$ be i.i.d.\ observations, and let $h$ be a fixed
symmetric measurable kernel of two arguments. Let $H_N$ be a deterministic simple graph on $\{1,\ldots,N\}$
with edge set $E(H_N)$ and at least one edge. Write $d_u$ for the degree
of vertex $u$ and assume $d_u\le d$ for all $u$, where $d\ge1$ is fixed.
The number of selected pairs is $n=|E(H_N)|=2^{-1}\sum_{u=1}^N d_u$.
The incomplete $U$-statistic is
\begin{equation}\label{eq:graph-incomplete-u}
 U_{N,H}=\frac1n\sum_{\{u,v\}\in E(H_N)}h(Z_u,Z_v),\qquad
 \mu_h=\e h(Z_1,Z_2).
\end{equation}
Incomplete $U$-statistics were introduced by \citet{Blom1976} to reduce the
computational cost of complete $U$-statistics, and their asymptotic distributions
under random sampling designs were characterized by \citet{Janson1984}. In high
dimensions, \citet{Chen-Kato2019} developed Gaussian approximations and
multiplier bootstrap methods for randomized incomplete $U$-statistics. More
recently, \citet{Miglioli-Awan2026} established Berry--Esseen bounds for
incomplete $U$-statistics based on deterministic designs. For the deterministic
graph design above, each observation $Z_u$ appears in $d_u$ kernel evaluations,
so the design uses at most $Nd/2$ evaluations, and we prove a Cram\'er-type
moderate deviation bound for the corresponding self-normalized statistic.

\begin{theorem}\label{cor:graph-incomplete-u}
Assume that
\begin{equation}\label{eq:graph-u-moments}
 v=\va\{h(Z_1,Z_2)\}>0,\qquad
 a=\frac{\e|h(Z_1,Z_2)-\mu_h|^4}{v^2}<\infty.
\end{equation}
For $e=\{u,v\}\in E(H_N)$ put
$X_e=h(Z_u,Z_v)-\mu_h$. Let $\mathcal A_e$ consist of the edges
intersecting $e$, including $e$ itself, and construct $\widetilde V$
using \eqref{eq:graph-neighborhoods}--\eqref{eq:graph-normalizer}.
Set
\[
 \widetilde T=\frac{n(U_{N,H}-\mu_h)}{\widetilde V},
\]
with the zero-denominator
convention in \eqref{eq:s3-statistic}, and let $C_2$ be the absolute constant
in Corollary~\ref{cor:s3-trimmed}. For every $x$ satisfying
\begin{equation}\label{eq:graph-u-range}
 0<x\le
 \frac{n^{1/6}}{C_2(2d-1)^{16/3}e^{(2d-1)^4}a^{1/6}(1+\sqrt a)^{1/2}},
\end{equation}
we have
\begin{equation}\label{eq:graph-u-cmd}
 \left|\frac{\p(\widetilde T\ge x)}{1-\Phi(x)}-1\right|
 \le C_2(2d-1)^{16}e^{3(2d-1)^4}
      \sqrt a(1+\sqrt a)^{3/2}\frac{1+x^3}{\sqrt n}.
\end{equation}
The same bound holds with $\p(\widetilde T\ge x)$ replaced by
$\p(\widetilde T\le -x)$. If the average degree $2n/N$ is bounded away
from zero as $N\to\infty$, then $n\asymp N$. In that case the relative
error is $O((1+x^3)/\sqrt N)$ on the stated range, and both tail ratios tend
to one uniformly for $0<x\le b_N$ whenever $b_N>0$ and $b_N=o(N^{1/6})$.
\end{theorem}

\section{Proofs of the main results}\label{sec:main-proofs}

Throughout this section, we use the neighborhoods $\mathcal N_i$
and the bound $\kappa$ from the hypotheses of Theorem~\ref{thm:s3-main}.
Write $D^2=\sum_{i\in\mathcal J}\e X_i^2$.
Replacing $X_i$ by $X_i/B$ and $\tau$ by $\tau/B^2$ leaves
$\widetilde T$ unchanged. In Sections~\ref{subsec:s3-proof}--\ref{subsec:s3-lemmas} we therefore take $B=1$, retaining
the same notation.

\subsection{Proof of Theorem~\ref{thm:s3-main}}\label{subsec:s3-proof}

We compare the random cutoff $\tau$ with the deterministic cutoffs
\begin{equation}\label{en:proof-endpoints}
 t_-=\frac{D^2}{4\sqrt{|\mathcal J|}},\qquad
 t_+=\frac{D^2+1}{\sqrt{|\mathcal J|}},
\end{equation}
so the cutoffs in \eqref{en:proof-endpoints} satisfy $0<t_-<t_+$.
Since $i\in\mathcal A_i\subseteq\mathcal B_i$ for every $i$, both
$\mathcal A_i$ and $\{j:i\in\mathcal A_j\}$ are contained in $\mathcal N_i$
and hence have at most $\kappa$ elements. Using $B=1$, \textup{(LD1)} and
$Y_i=\sum_{j\in\mathcal A_i}X_j$, we obtain
\begin{equation}\label{en:scale-comparison}
 \begin{aligned}
 \frac{1}{\kappa}=\frac{1}{\kappa}\sum_i\e(X_iY_i)
 =\frac{1}{\kappa}\sum_i\sum_{j\in\mathcal A_i}\e(X_iX_j)
 \le \frac{1}{2\kappa}\sum_i\sum_{j\in\mathcal A_i}
       \bigl(\e X_i^2+\e X_j^2\bigr)
 \le  D^2.
 \end{aligned}
\end{equation}
For $0<t_-\le t_+$, define
\begin{equation}\label{en:envelopes}
 \begin{aligned}
 g_-(u)&=\min\{u_+,t_-\}-\min\{u_-,t_+\},\\
 g_+(u)&=\min\{u_+,t_+\}-\min\{u_-,t_-\},
 \end{aligned}
\end{equation}
where $u_+=\max(u,0)$ and $u_-=\max(-u,0)$. Whenever $t_-\le\tau\le t_+$,
\begin{equation}\label{en:envelope-order}
 g_-(r_i)\le\chi_\tau(r_i)\le g_+(r_i),\qquad i\in\mathcal J.
\end{equation}
For either $g=g_-$ or $g=g_+$, define
\begin{equation}\label{en:deterministic-quantities}
 V_g=\sqrt{\Bigl(\sum_i\{X_i^2+g(r_i)\}\Bigr)_+},\qquad
 T_g=\begin{cases}S/V_g,&V_g>0,\\0,&V_g=0.\end{cases}
\end{equation}

The following proposition gives the tail bounds for the deterministic statistic $T_g$.

\begin{proposition}\label{lm:s3-fixed-cmd}
Let $g\in\{g_-,g_+\}$, with the deterministic cutoffs in
\eqref{en:proof-endpoints}. There is an absolute constant $C_4>0$
such that, for every $x>0$ satisfying
\begin{equation}\label{en:deterministic-range}
 (1+x^3)\delta\le\frac{1}{C_4},
\end{equation}
we have
\begin{equation}\label{en:deterministic-cmd}
\begin{aligned}
 e^{-C_4(1+x^3)\delta}
 -\frac{C_4e^{-1/(C_4\delta)}}{1-\Phi(x)}
 &\le\frac{\p(T_g\ge x)}{1-\Phi(x)}\\
 &\le e^{C_4(1+x^3)\delta}
       +\frac{C_4e^{-1/(C_4\delta)}}{1-\Phi(x)}.
\end{aligned}
\end{equation}
The same inequalities hold with $\p(T_g\ge x)$ replaced by
$\p(T_g\le-x)$.
\end{proposition}

To control the random cutoff $\tau$, we also need bounds for the retained square sum.

\begin{proposition}\label{lm:s3-coarse}
Let $\mathcal I$ be the retained index set defined in \eqref{eq:s3-retained-indices}.
For every $t\ge0$,
\begin{align}
 \p\left\{\sum_{j\in\mathcal I}X_j^2<t\right\}
 &\le\exp\left\{-\frac{
 (D^2-t-\sqrt{L\lceil\sqrt{|\mathcal J|}\rceil})_+^2}
 {2\kappa L}\right\},\label{en:retained-lower-general}\\
 \p\left\{\sum_{j\in\mathcal I}X_j^2>D^2+t\right\}
 &\le\exp\left\{-\frac{t^2}
 {2\kappa\{L+\sqrt{L/\lceil\sqrt{|\mathcal J|}\rceil}\,t\}}\right\}
 \notag\\
 &\quad+\exp\left\{-\frac{\lceil\sqrt{|\mathcal J|}\rceil}{2\kappa}\right\}.
 \label{en:retained-upper-general}
\end{align}
\end{proposition}

To control the event $V_{g_-}=0$, we bound the lower tail of $V_{g_-}$.

\begin{proposition}\label{prop:s3-small-denominator}
For the deterministic cutoffs $0<t_-<t_+$ in
\eqref{en:proof-endpoints}, let $g_-$ be the lower envelope in \eqref{en:envelopes}.
If $0<L\le1$ and $\kappa^3D^2L\le t_-$, then
\begin{equation}\label{en:small-denominator}
 \p(V_{g_-}<1/2)
 \le 2\exp\left\{-\frac1{32\kappa^3\sqrt L}\right\}.
\end{equation}
\end{proposition}

The proofs of these three propositions are given in Section~\ref{subsec:s3-propositions}.

\begin{proof}
The choice of $t_-$ in \eqref{en:proof-endpoints} and the definition of $\delta$
in \eqref{en:theta} give
\[
 \frac{\kappa^3D^2L}{t_-}
 =4\kappa^3\sqrt{|\mathcal J|L}\sqrt L\le 4\delta.
\]
Fix $x>0$ satisfying \eqref{en:general-range}. We take $C_1\ge\max\{32,C_4\}$, so
$0<\sqrt L\le\delta\le(1+x^3)\delta\le1/C_1\le1/32$. Hence
\begin{equation}\label{en:proof-range}
 C_4(1+x^3)\delta\le1,\qquad
 0<L\le1,\qquad \kappa^3D^2L\le t_-.
\end{equation}
Thus the hypotheses of Propositions~\ref{lm:s3-fixed-cmd}--\ref{prop:s3-small-denominator}
are satisfied.

On $\{t_-\le\tau\le t_+,\,V_{g_-}>0\}$, \eqref{en:envelope-order} gives
$0<V_{g_-}\le\widetilde V\le V_{g_+}$. Since $x>0$,
\begin{equation}\label{en:random-tail-lower-transfer}
 \begin{aligned}
 \p(\widetilde T\ge x)
 &\ge\p(\widetilde T\ge x,\ t_-\le\tau\le t_+,\ V_{g_-}>0)\\
 &\ge\p(T_{g_+}\ge x,\ t_-\le\tau\le t_+,\ V_{g_-}>0)\\
 &\ge\p(T_{g_+}\ge x)-\p(\tau<t_-)-\p(\tau>t_+)-\p(V_{g_-}=0)\\
 &=I_1-I_3-I_4-I_5,
 \end{aligned}
\end{equation}
and
\begin{equation}\label{en:random-tail-transfer}
 \begin{aligned}
 \p(\widetilde T\ge x)
 &\le\p(\widetilde T\ge x,\ t_-\le\tau\le t_+,\ V_{g_-}>0)\\
 &\quad+\p(\tau<t_-)+\p(\tau>t_+)+\p(V_{g_-}=0)\\
 &\le\p(T_{g_-}\ge x)+\p(\tau<t_-)+\p(\tau>t_+)+\p(V_{g_-}=0)\\
 &=I_2+I_3+I_4+I_5,
 \end{aligned}
\end{equation}
where
\[
 \begin{aligned}
 I_1&=\p(T_{g_+}\ge x),\\
 I_2&=\p(T_{g_-}\ge x),\\
 I_3&=\p(\tau<t_-),\\
 I_4&=\p(\tau>t_+),\\
 I_5&=\p(V_{g_-}=0).
 \end{aligned}
\]
We estimate these five terms separately.

\emph{For $I_1$.} The lower bound in \eqref{en:deterministic-cmd} of Proposition~\ref{lm:s3-fixed-cmd} with $g=g_+$ gives
\begin{equation}\label{en:fixed-tail-lower-use}
 \frac{I_1}{1-\Phi(x)}
 \ge e^{-C_4(1+x^3)\delta}
       -\frac{C_4 e^{-1/(C_4\delta)}}{1-\Phi(x)}.
\end{equation}

\emph{For $I_2$.} The upper bound in \eqref{en:deterministic-cmd} of Proposition~\ref{lm:s3-fixed-cmd}, now with
$g=g_-$, gives
\begin{equation}\label{en:fixed-tail-use}
 \frac{I_2}{1-\Phi(x)}
 \le e^{C_4(1+x^3)\delta}
       +\frac{C_4 e^{-1/(C_4\delta)}}{1-\Phi(x)}.
\end{equation}

\emph{For $I_3$.} By \eqref{en:scale-comparison} and the Cauchy--Schwarz inequality,
\begin{equation}\label{en:diagonal-moment-comparison}
 \frac1\kappa\le D^2
 \le\sum_i(\e X_i^4)^{1/2}\le\sqrt{|\mathcal J|L}.
\end{equation}
We have $\lceil\sqrt{|\mathcal J|}\rceil\le 2\sqrt{|\mathcal J|}$.
With $B=1$ and $\kappa\ge1$, applying $u\le(1+u)^{3/2}$ at
$u=\sqrt{|\mathcal J|L}$ in \eqref{en:theta} gives $\kappa^2 L\sqrt{|\mathcal J|}\le\delta$.
Since $\delta\le1/C_1\le1/32$, \eqref{en:diagonal-moment-comparison} gives
\begin{equation}\label{en:retained-margin}
 \begin{aligned}
 \sqrt{L\lceil\sqrt{|\mathcal J|}\rceil}
 &\le \sqrt{2L\sqrt{|\mathcal J|}}\le\frac{\sqrt{2\delta}}{\kappa}\\
 &\le\frac{1}{4\kappa}\le\frac{D^2}{4}.
 \end{aligned}
\end{equation}
Since $\tau=|\mathcal J|^{-1/2}\sum_{j\in\mathcal I}X_j^2$,
the lower-tail bound \eqref{en:retained-lower-general} in Proposition~\ref{lm:s3-coarse}
with $t=D^2/4$, together with \eqref{en:retained-margin}, gives
\begin{equation}\label{en:cutoff-lower-probability}
 I_3=\p\left(\sum_{j\in\mathcal I}X_j^2<\frac{D^2}{4}\right)
 \le \exp\left\{-\frac{D^4}{8\kappa L}\right\}
 \le \exp\left\{-\frac1{8\delta}\right\}.
\end{equation}
For the last inequality, $D^2\ge1/\kappa$, $L\le1$ and
\eqref{en:theta} imply
\[
 \frac{D^4}{\kappa L}
 \ge\frac1{\kappa^3L}\ge\frac1\delta.
\]

\emph{For $I_4$.} Apply the upper-tail bound \eqref{en:retained-upper-general}
in Proposition~\ref{lm:s3-coarse} with $t=1$ to obtain
\begin{equation}\label{en:cutoff-probability}
 \begin{aligned}
 I_4&=\p\left(\sum_{j\in\mathcal I}X_j^2>D^2+1\right)\\
 &\le \exp\left\{-\frac1{2\kappa\{L+
             \sqrt{L/\lceil\sqrt{|\mathcal J|}\rceil}\}}\right\}
   +\exp\left\{-\frac{\lceil\sqrt{|\mathcal J|}\rceil}{2\kappa}\right\}\\
 &\le 2\exp\left\{-\frac1{4\delta}\right\}.
 \end{aligned}
\end{equation}
Indeed, $\lceil\sqrt{|\mathcal J|}\rceil\ge\sqrt{|\mathcal J|}$ and
\eqref{en:diagonal-moment-comparison} give
$\lceil\sqrt{|\mathcal J|}\rceil\sqrt L\ge\sqrt{|\mathcal J|L}\ge1/\kappa$.
Together with $L\le1$ and \eqref{en:theta}, this yields
\[
 \kappa\left\{L+\sqrt{\frac L{\lceil\sqrt{|\mathcal J|}\rceil}}\right\}
 \le 2\kappa\sqrt L\le 2\delta,
 \qquad
 \frac{\lceil\sqrt{|\mathcal J|}\rceil}{\kappa}
 \ge\frac1{\kappa^2\sqrt L}\ge\frac1{\delta}.
\]

\emph{For $I_5$.} Since $B=1$ and $\kappa\ge1$, the definition of $\delta$
in \eqref{en:theta} gives
\[
 \delta=\kappa^4 e^{3\kappa}\bigl(1+\sqrt{|\mathcal J|L}\bigr)^{3/2}\sqrt L
 \ge\kappa^4\sqrt L\ge\kappa^3\sqrt L.
\]
Under \eqref{en:proof-range}, \eqref{en:small-denominator} of Proposition~\ref{prop:s3-small-denominator} gives
\begin{equation}\label{en:zero-denominator-use}
 I_5\le\p(V_{g_-}<1/2)
 \le 2\exp\left\{-\frac1{32\kappa^3\sqrt L}\right\}
 \le 2\exp\left\{-\frac1{32\delta}\right\}.
\end{equation}

To combine these estimates, use $x^2\le1+x^3$ for $x>0$ and $C_1\ge\max\{32,C_4\}$ to obtain
\[
 \frac{x^2}{2}\le\frac{1+x^3}{2}
 \le\frac{1}{2\delta\max\{32,C_4\}} .
\]
Using $1-\Phi(x)\ge e^{-x^2/2}/\{\sqrt{2\pi}(1+x)\}$ and
$(1+x)/(1+x^3)\le2$ for $x>0$ gives
\begin{equation}\label{en:theta-error-absorption}
 \begin{aligned}
 \frac{\max\{32,C_4\}\exp\{-1/(\delta\max\{32,C_4\})\}}
      {\{1-\Phi(x)\}(1+x^3)\delta}
 &\le\frac C\delta
       \exp\left\{-\frac{1}{\delta\max\{32,C_4\}}+\frac{x^2}{2}\right\}\\
 &\le\frac C\delta\exp\left\{-\frac{1}{2\delta\max\{32,C_4\}}\right\}
 \le C .
 \end{aligned}
\end{equation}
The last inequality uses
$\delta^{-1}\exp\{-1/(2\delta\max\{32,C_4\})\}\le2\max\{32,C_4\}/e$.
Substituting \eqref{en:fixed-tail-lower-use}, \eqref{en:fixed-tail-use},
\eqref{en:cutoff-lower-probability}, \eqref{en:cutoff-probability} and \eqref{en:zero-denominator-use}
for $I_1,\ldots,I_5$, respectively, into
\eqref{en:random-tail-lower-transfer} and \eqref{en:random-tail-transfer},
and using \eqref{en:theta-error-absorption}, we obtain, for every $x>0$ with
$(1+x^3)\delta\le\min\{1/32,1/C_4\}$,
\begin{equation}\label{en:main-sharper-bound}
 \begin{aligned}
 \left|\frac{\p(\widetilde T\ge x)}{1-\Phi(x)}-1\right|
 &\le \exp\{C(1+x^3)\delta\}-1+C(1+x^3)\delta\\
 &\le C(1+x^3)\delta .
 \end{aligned}
\end{equation}
Set $C_1=\max\{32,C_4,C\}$, where $C$ is the absolute constant
in the last inequality of \eqref{en:main-sharper-bound}. Under \eqref{en:general-range},
$(1+x^3)\delta\le 1/C_1\le\min\{1/32,1/C_4\}$, and $C\le C_1$.
Thus \eqref{en:main-sharper-bound} proves \eqref{eq:s3-main-cmd}.
Replacing every $X_i$ by $-X_i$ leaves $r_i$, $\tau$ and
$\widetilde V$ unchanged and replaces $\widetilde T$ by $-\widetilde T$.
This proves the left-tail bound.
\end{proof}

\subsection{Proof of Corollary~\ref{cor:s3-trimmed}}

\begin{proof}
With $B=1$, the fourth-moment hypothesis \eqref{eq:s3-scaled-moments} and
the bounds in \eqref{en:diagonal-moment-comparison} give
\begin{equation}\label{en:cor-moment-comparison}
 \frac1\kappa\le D^2\le\sqrt{nL}\le\sqrt a,
 \qquad \frac1{\kappa^2n}\le L\le\frac an.
\end{equation}
Using $\sqrt{nL}\le\sqrt a$ and $\sqrt L\le\sqrt a/\sqrt n$,
\eqref{en:theta} and \eqref{en:cor-constants} give
\begin{equation}\label{en:cor-theta-bound}
 \begin{aligned}
 \delta
 &=\kappa^4e^{3\kappa}(1+\sqrt{nL})^{3/2}\sqrt L\\
 &\le\frac{\kappa^4\sqrt a}{\sqrt n}
       (1+\sqrt a)^{3/2}e^{3\kappa}
 =\frac{\theta}{\sqrt n}.
 \end{aligned}
\end{equation}
Take
\[
 C_2=\max\!\left\{(2C_1)^{1/3},\,\frac{C_1}{1-\Phi(1)}\right\},
 \qquad 0<x\le\frac{n^{1/6}}{C_2\theta^{1/3}}.
\]
If $(1+x^3)\delta\le1/C_1$, \eqref{eq:s3-main-cmd}, its left-tail counterpart in
Theorem~\ref{thm:s3-main} and \eqref{en:cor-theta-bound} give, for either sign,
\[
 \left|\frac{\p(\pm\widetilde T\ge x)}{1-\Phi(x)}-1\right|
 \le C_1(1+x^3)\delta
 \le C_2\theta\frac{1+x^3}{\sqrt n}.
\]
If $(1+x^3)\delta>1/C_1$, then $x<1$, since otherwise
\[
 \frac1{C_1}<(1+x^3)\delta
 \le\frac{2x^3\theta}{\sqrt n}
 \le\frac{2}{C_2^3}\le\frac1{C_1}.
\]
Thus $1-\Phi(x)\ge1-\Phi(1)$, and $0\le\p(\pm\widetilde T\ge x)\le1$ gives
\[
\begin{aligned}[b]
 \left|\frac{\p(\pm\widetilde T\ge x)}{1-\Phi(x)}-1\right|
 &\le\frac{1}{1-\Phi(x)}
 \le\frac{1}{1-\Phi(1)}\le\frac{C_2}{C_1}\\
 &<C_2(1+x^3)\delta
 \le C_2\theta\frac{1+x^3}{\sqrt n}.
\end{aligned}\qedhere
\]
\end{proof}

\subsection{Proofs of Propositions~\ref{lm:s3-fixed-cmd}--\ref{prop:s3-small-denominator}}
\label{subsec:s3-propositions}

For each $g\in\{g_-,g_+\}$, the sum $\sum_{i\in\mathcal J}\{X_i^2+g(r_i)\}$
has mean $1+\mu_g$. Denote its centered version by $\Delta_g$. In this notation,
\begin{equation}\label{en:envelope-centered-quantities}
 \begin{aligned}
 \zeta_{g,i}&=g(r_i)-\e g(r_i),\qquad
 \mu_g=\sum_i \e\{X_i^2+g(r_i)\}-1,\\
 \Delta_g&=\sum_i(X_i^2-\e X_i^2+\zeta_{g,i}),\\
 H_g&=\sum_i\{X_i^2+g(r_i)\}-1=\Delta_g+\mu_g.
 \end{aligned}
\end{equation}
Write $Z_{\lambda,g}=S-(\lambda/2)\Delta_g$ for $\lambda>0$. For $x>0$,
the tail estimates use $\lambda$ in the range
\begin{equation}\label{en:tilt-domain}
 0<\lambda\le\min\left\{\frac{8x}{3},
              \frac{e^{-17\kappa/32}}{32\kappa L^{1/4}}\right\}.
\end{equation}

\begin{proof}[Proof of Proposition~\ref{lm:s3-fixed-cmd}]
Fix $x>0$ satisfying \eqref{en:deterministic-range}, and write $\overline\Phi=1-\Phi$ and $\phi=\Phi'$.

To bound $\p(T_g\ge x)$ from below, we first use $Z_{x,g}$. For $0<\lambda\le8x/3$,
\eqref{en:theta} and $x^2\le1+x^3$ give
\begin{equation}\label{en:prop-tilt-check}
 1024\kappa^2e^{17\kappa/16}\lambda^2\sqrt L
 \le 1024\lambda^2\delta\le7282(1+x^3)\delta\le1
\end{equation}
whenever $7282(1+x^3)\delta\le1$. Thus \eqref{en:tilt-domain} holds at $\lambda=x$.
Put $z_+=x(1+\mu_g/2)$.
On $\{V_g>0\}$, $V_g^2=1+H_g$ and $H_g=\Delta_g+\mu_g$, so
\begin{equation}\label{en:linearized-square-identity}
 Z_{x,g}-z_+=S-x(1+H_g/2)=S-xV_g-\frac{x}{2}(V_g-1)^2.
\end{equation}
Hence
\begin{equation}\label{en:tail-lower-inclusion}
 \{Z_{x,g}>z_+,\,V_g>0\}\subseteq\{T_g>x\}.
\end{equation}
Thus $\p(T_g\ge x)\ge\p(Z_{x,g}>z_+)-\p(V_g=0)$.

For the upper bound, split the probability according to $\mathcal G_g=\{H_g^2\le\delta\}$, giving
\[
 \p(T_g\ge x)=\p(T_g\ge x,\mathcal G_g)+\p(T_g\ge x,\mathcal G_g^c).
\]
For the first term, \eqref{en:linearized-square-identity} reduces the comparison
to bounding $(V_g-1)^2$. Taking $C_4\ge7282$ in \eqref{en:deterministic-range} gives
\begin{equation}\label{en:tail-smallness}
 \delta\le(1+x^3)\delta\le\frac1{C_4}\le\frac1{16}.
\end{equation}
On $\mathcal G_g$, $|H_g|\le\sqrt\delta<1/2$ and
$V_g=\sqrt{1+H_g}>1/\sqrt2$. With the thresholds
\begin{equation}\label{en:linearized-tail-thresholds}
 z_+=x(1+\mu_g/2),\qquad z_-=z_+-x\delta/5,
\end{equation}
we obtain
\[
 \frac{x}{2}(V_g-1)^2
 =\frac{xH_g^2}{2(1+V_g)^2}
 \le\frac{x\delta}{2(1+1/\sqrt2)^2}
 <\frac{x\delta}{5}=z_+-z_-.
\]
On $\{T_g\ge x\}\cap\mathcal G_g$, $S-xV_g\ge0$, so
$Z_{x,g}-z_-=(S-xV_g)+(z_+-z_-)-x(V_g-1)^2/2>0$. Thus
\begin{equation}\label{en:tail-upper-inclusion}
 \{T_g\ge x\}\cap\mathcal G_g\subseteq\{Z_{x,g}>z_-\}.
\end{equation}
For the upper tail on $\mathcal G_g^c$, partition $[1/2,\infty)$ into the
nonempty intervals $\mathcal E_j$ given by
\begin{equation}\label{en:tail-interval-partition}
 y_j=1+\frac{j}{2(1+x)},\qquad
 \mathcal E_j=\left[y_j-\frac1{4(1+x)},y_j+\frac1{4(1+x)}\right)
              \cap[1/2,\infty),\quad j\in\mathbb Z.
\end{equation}
Using \eqref{en:tail-lower-inclusion} for the lower bound and
\eqref{en:tail-upper-inclusion} and \eqref{en:tail-interval-partition} for the upper bound gives
\begin{equation}\label{en:tail-sandwich}
\begin{aligned}
 \p(Z_{x,g}>z_+)-\p(V_g=0)
 &\le \p(Z_{x,g}>z_+,\,V_g>0)\\
 &\le \p(T_g\ge x)\\
 &=\p(T_g\ge x,\mathcal G_g)+\p(T_g\ge x,\mathcal G_g^c)\\
 &\le\p(Z_{x,g}>z_-)+\p(T_g\ge x,\mathcal G_g^c)\\
 &=\p(Z_{x,g}>z_-)+\p(T_g\ge x,\mathcal G_g^c,V_g<1/2)\\
 &\quad+\p(T_g\ge x,\mathcal G_g^c,V_g\in\mathcal E_0)\\
 &\quad+\sum_{j\ne0}\p(T_g\ge x,\mathcal G_g^c,V_g\in\mathcal E_j)\\
 &=:\p(Z_{x,g}>z_-)+J+I_0+\sum_{j\ne0}I_j.
\end{aligned}
\end{equation}
Here $J=\p(T_g\ge x,\mathcal G_g^c,V_g<1/2)$ and
$I_j=\p(T_g\ge x,\mathcal G_g^c,V_g\in\mathcal E_j)$ for $j\in\mathbb Z$.

\emph{For the two linearized tails.} For $z\in\{z_-,z_+\}$, write
\[
 \frac{\p(Z_{x,g}>z)}{\overline\Phi(x)}
 =\frac{\p(Z_{x,g}>z)}{\overline\Phi(z)}
  \frac{\overline\Phi(z)}{\overline\Phi(x)}.
\]
For the first factor, suppose that $(1+x^3)\delta\le1/(2C_8)$,
where $C_8$ is the constant in Lemma~\ref{lm:s3-direct-original}.
Applying \eqref{en:direct-relative} at $z=z_+$ and $z=z_-$ gives
\[
 \left|\frac{\p(Z_{x,g}>z)}{\overline\Phi(z)}-1\right|
 \le C_8(1+x^3)\delta\le\frac12.
\]
Using $1+u\le e^u$ and $1-u\ge e^{-2u}$ for $0\le u\le1/2$,
\begin{equation}\label{en:linearized-relative-factors}
 e^{-2C_8(1+x^3)\delta}
 \le\frac{\p(Z_{x,g}>z)}{\overline\Phi(z)}
 \le e^{C_8(1+x^3)\delta}.
\end{equation}
For the second factor, use $\overline\Phi'=-\phi$ to write
\[
 \frac{\overline\Phi(z_\pm)}{\overline\Phi(x)}
 =\exp\left\{-\int_x^{z_\pm}\frac{\phi(u)}{\overline\Phi(u)}\,du\right\}.
\]
To bound the length of the integration interval, use \eqref{en:moment-inputs} of
Lemma~\ref{lm:s3-moments}, the value of $t_-$ in \eqref{en:proof-endpoints},
and \eqref{en:theta}. They give
\begin{equation}\label{en:envelope-bias-delta}
 |\mu_g|\le\frac{\kappa^3D^2L}{4t_-}
 =\kappa^3\sqrt{|\mathcal J|}\,L\le\delta.
\end{equation}
By \eqref{en:linearized-tail-thresholds}, \eqref{en:tail-smallness} and
\eqref{en:envelope-bias-delta},
\begin{equation}\label{en:linearized-threshold-distance}
 |z_\pm-x|\le\frac{x}{2}|\mu_g|+\frac{x\delta}{5}
 \le\frac{7}{10}x\delta\le\frac{x}{16},
 \qquad \frac{15x}{16}\le z_-\le z_+\le\frac{17x}{16}.
\end{equation}
For $u\ge0$,
\begin{equation}\label{en:normal-tail-bound}
 \overline\Phi(u)\ge\frac{\phi(u)}{1+u},\qquad
 \frac{\phi(u)}{\overline\Phi(u)}\le1+u.
\end{equation}
The difference $\overline\Phi(u)-\phi(u)/(1+u)$ has derivative
$-u\phi(u)/(1+u)^2$ and tends to zero at infinity.
By \eqref{en:linearized-threshold-distance} and \eqref{en:normal-tail-bound},
$\left|\int_x^{z_\pm}\phi(u)/\overline\Phi(u)\,du\right|$ is at most
$|z_\pm-x|(1+17x/16)\le C(1+x^3)\delta$, which gives
\begin{equation}\label{en:normal-threshold-shift}
 e^{-C(1+x^3)\delta}
 \le\frac{\overline\Phi(z_\pm)}{\overline\Phi(x)}
 \le e^{C(1+x^3)\delta}.
\end{equation}
For the two principal tails in \eqref{en:tail-sandwich}, multiplying
\eqref{en:linearized-relative-factors} and \eqref{en:normal-threshold-shift}
and using $z_-\le z_+$ gives, for an absolute constant $C>0$,
\begin{equation}\label{en:linearized-principal-tails}
 \overline\Phi(x)e^{-C(1+x^3)\delta}
 \le \p(Z_{x,g}>z_+)
 \le \p(Z_{x,g}>z_-)
 \le \overline\Phi(x)e^{C(1+x^3)\delta}.
\end{equation}

\emph{For $J$.} Since $x>0$ and $T_g=0$ when $V_g=0$, the event defining $J$
requires $0<V_g<1/2$. For either envelope, $g_-\le g$ and hence
$0\le V_{g_-}\le V_g$ by \eqref{en:deterministic-quantities}. Thus
\[
 J=\p(T_g\ge x,\mathcal G_g^c,V_g<1/2)
 \le\p(0<V_g<1/2)\le\p(V_{g_-}<1/2).
\]
To apply Proposition~\ref{prop:s3-small-denominator}, observe that
\eqref{en:proof-endpoints}, \eqref{en:theta} and \eqref{en:tail-smallness} give
\[
 0<\sqrt L\le\delta\le1/16,\qquad
 \frac{\kappa^3D^2L}{t_-}\le4\delta\le1,\qquad
 \kappa^3\sqrt L\le\delta .
\]
Therefore \eqref{en:small-denominator} of Proposition~\ref{prop:s3-small-denominator} yields
\begin{equation}\label{en:bad-small-denominator-tail}
 J\le 2\exp\left\{-\frac1{32\kappa^3\sqrt L}\right\}
   \le 2\exp\left\{-\frac1{32\delta}\right\}.
\end{equation}

\emph{For $\p(V_g=0)$.} Since $0\le V_{g_-}\le V_g$, the event $\{V_g=0\}$
implies $V_{g_-}=0$. Applying \eqref{en:small-denominator} of Proposition~\ref{prop:s3-small-denominator} gives
\begin{equation}\label{en:fixed-zero-tail}
\begin{aligned}
 \p(V_g=0)&\le\p(V_{g_-}=0)\le\p(V_{g_-}<1/2)\\
 &\le 2\exp\left\{-\frac1{32\kappa^3\sqrt L}\right\}
  \le 2\exp\left\{-\frac1{32\delta}\right\}.
\end{aligned}
\end{equation}

\emph{For $I_0$ and $I_j$ with $j\ne0$.} We first bound each probability by a
weighted moment of $H_g$. For $\mathcal E_j\ne\varnothing$, take
\[
 b_j=\frac{x}{\max\{y_j,1/2\}},\qquad
 F_b=bS-\frac{b^2}{2}\sum_i\{X_i^2+g(r_i)\}.
\]
On $\{T_g\ge x,V_g\in\mathcal E_j\}$, $S\ge xV_g$ and $V_g\ge1/2$.
By \eqref{en:tail-interval-partition}, $0<b_j\le2x$ and
\[
\begin{aligned}
 |b_jV_g-x|
 &=b_j\big|V_g-\max\{y_j,1/2\}\big|
 \le b_j|V_g-y_j|
 \le\frac{2x}{4(1+x)}<\frac12,\\
 F_{b_j}
 &=b_jS-\frac{b_j^2}{2}V_g^2
 \ge b_jxV_g-\frac{b_j^2}{2}V_g^2
 =\frac{x^2}{2}-\frac{(b_jV_g-x)^2}{2}
 \ge\frac{x^2}{2}-\frac18 .
\end{aligned}
\]
For $I_0$, we have $b_0=x$, and $H_g^2>\delta$ on $\mathcal G_g^c$. Thus
\begin{equation}\label{en:central-interval-reduction}
 I_0\le\frac{e^{-x^2/2+1/8}}{\delta}\,
                     \e(H_g^2e^{F_x}).
\end{equation}
For $j\ne0$, $I_j=0$ if $\mathcal E_j$ is empty. On $\{V_g\in\mathcal E_j\}$
for any other $j\ne0$,
\[
 |H_g|=|V_g-1|(V_g+1)
 \ge\frac{3(|j|-1/2)}{4(1+x)}.
\]
It follows that
\begin{equation}\label{en:outer-interval-reduction}
 I_j\le Ce^{-x^2/2}\frac{(1+x)^2}{(|j|-1/2)^2}
                    \e(H_g^2e^{F_{b_j}}).
\end{equation}

It remains to bound the weighted moments at $b=x$ and $b=b_j$.
Both choices satisfy $0<b\le2x\le8x/3$. Write
\[
 \e(H_g^2e^{F_b})\le2\e(\Delta_g^2e^{F_b})+2\mu_g^2\e e^{F_b}.
\]
To estimate the two expectations, we use \eqref{en:weighted-delta} of Lemma~\ref{lm:s3-tilt-inputs}
and \eqref{en:subset-gaussian} of Lemma~\ref{lm:s3-mgf} with $(\lambda,t)=(b,b)$.
Here $0<t=b<17b/16$. Since $0<b\le8x/3$, \eqref{en:prop-tilt-check}
verifies \eqref{en:tilt-domain} at $\lambda=b$.
For the smallness condition \eqref{en:subset-mgf-smallness} of Lemma~\ref{lm:s3-mgf}, $b\le 8x/3$ gives
\[
 (2e^4+4)(1+b^3)\delta
 \le (8/3)^3(2e^4+4)(1+x^3)\delta
 \le 7282(1+x^3)\delta\le 1
\]
under the same condition, since $2e^4+4<384$.
Since $D^2\le\sqrt{|\mathcal J|L}$, \eqref{en:theta} gives
$\kappa^2(D+1)\sqrt L\le\delta$. The variance comparison \eqref{en:subset-variance-comparison} in the proof of
Lemma~\ref{lm:s3-mgf}, with $H=\mathcal J$, $\gamma=1$ and $\lambda=b$, therefore gives
\[
 |\va(Z_{b,g})-1|\le Cb\kappa^2(D+1)\sqrt L\le Cb\delta.
\]
Using \eqref{en:envelope-bias-delta} and $F_b=bZ_{b,g}-b^2(1+\mu_g)/2$, the full-set case of
\eqref{en:subset-gaussian} in Lemma~\ref{lm:s3-mgf}, with $\gamma=1$ and $s=b$, yields
\[
 \begin{aligned}
 \e e^{F_b}
 &=e^{-b^2(1+\mu_g)/2}\e e^{bZ_{b,g}}\\
 &\le 2\exp\!\left\{\frac{b^2}{2}
                  [\va(Z_{b,g})-1-\mu_g]\right\}\\
 &\le C\exp\{C(b^3+b^2)\delta\}.
 \end{aligned}
\]
For the centered term, \eqref{en:weighted-delta} of Lemma~\ref{lm:s3-tilt-inputs} gives
\[
 \begin{aligned}
 \e(\Delta_g^2e^{F_b})
 &=e^{-b^2(1+\mu_g)/2}\e(\Delta_g^2e^{bZ_{b,g}})\\
 &\le C_5\kappa^4(1+D)^2e^{17\kappa/8}L(1+b^2)\e e^{F_b}.
\end{aligned}
\]
Since $(1+D)^2\le2(1+D^2)$ and $D^2\le\sqrt{|\mathcal J|L}$, \eqref{en:theta} gives
\[
 \kappa^4(1+D)^2e^{17\kappa/8}L
 \le 2\kappa^4(1+\sqrt{|\mathcal J|L})e^{17\kappa/8}L
 \le 2\delta^2 .
\]
Using these bounds for $\e e^{F_b}$ and $\e(\Delta_g^2e^{F_b})$, together with
$\mu_g^2\le\delta^2$ from \eqref{en:envelope-bias-delta}, gives
\begin{equation}\label{en:joint-weighted-moments}
 \begin{aligned}
 \e(H_g^2e^{F_b})
 &\le2\e(\Delta_g^2e^{F_b})+2\mu_g^2\e e^{F_b}\\
 &\le C\delta^2(1+b^2)\exp\{C(b^3+b^2)\delta\}.
 \end{aligned}
\end{equation}
To insert this estimate in the interval bounds, use $b\le8x/3$ to obtain
\begin{equation}\label{en:joint-exponent}
 (b^3+b^2)\delta\le C(1+x^3)\delta.
\end{equation}
For $I_0$, substitute \eqref{en:joint-weighted-moments} at $b=x$ and
\eqref{en:joint-exponent} into \eqref{en:central-interval-reduction}. By \eqref{en:normal-tail-bound},
$e^{-x^2/2}\le\sqrt{2\pi}(1+x)\overline\Phi(x)$, so
\begin{equation}\label{en:central-interval-tail}
 \begin{aligned}
 I_0&\le C(1+x)(1+x^2)\delta\,e^{C(1+x^3)\delta}\,\overline\Phi(x)\\
    &\le C(1+x^3)\delta\,e^{C(1+x^3)\delta}\,\overline\Phi(x).
 \end{aligned}
\end{equation}
For $j\ne0$ with $\mathcal E_j\ne\varnothing$, substitute \eqref{en:joint-weighted-moments}
at $b=b_j$ and \eqref{en:joint-exponent} into \eqref{en:outer-interval-reduction}.
Using \eqref{en:normal-tail-bound} and $1+b_j^2\le C(1+x^2)$ gives
\begin{equation}\label{en:outer-interval-tail}
 \begin{aligned}
 I_j&\le C(|j|-1/2)^{-2}(1+x)^3(1+x^2)\delta^2
              e^{C(1+x^3)\delta}\,\overline\Phi(x)\\
    &\le C(|j|-1/2)^{-2}(1+x^3)^2\delta^2
              e^{C(1+x^3)\delta}\,\overline\Phi(x).
 \end{aligned}
\end{equation}
This bound also holds for the empty intervals, for which $I_j=0$.

\emph{Combination of the estimates.}
For the lower bound in \eqref{en:tail-sandwich}, insert
\eqref{en:linearized-principal-tails} for $\p(Z_{x,g}>z_+)$ and
\eqref{en:fixed-zero-tail} for $\p(V_g=0)$. This gives
\begin{equation}\label{en:fixed-tail-lower-combined}
\begin{aligned}
 \frac{\p(T_g\ge x)}{\overline\Phi(x)}
 &\ge \frac{\p(Z_{x,g}>z_+)-\p(V_g=0)}{\overline\Phi(x)}\\
 &\ge e^{-C(1+x^3)\delta}-\frac{2e^{-1/(32\delta)}}{\overline\Phi(x)}.
\end{aligned}
\end{equation}
For the upper bound in \eqref{en:tail-sandwich}, use
\eqref{en:linearized-principal-tails} for $\p(Z_{x,g}>z_-)$, \eqref{en:bad-small-denominator-tail}
for $J$, and \eqref{en:central-interval-tail} and \eqref{en:outer-interval-tail} for $I_0$ and $I_j$, using
$\sum_{j\ne0}(|j|-1/2)^{-2}<\infty$ to sum over $j$. We obtain
\begin{equation}\label{en:fixed-tail-upper-combined}
\begin{aligned}
 \frac{\p(T_g\ge x)}{\overline\Phi(x)}
 &\le \frac{\p(Z_{x,g}>z_-)+J+I_0+\sum_{j\ne0}I_j}{\overline\Phi(x)}\\
 &\le e^{C(1+x^3)\delta}
       \bigl\{1+C(1+x^3)\delta+C(1+x^3)^2\delta^2\bigr\}
       +\frac{2e^{-1/(32\delta)}}{\overline\Phi(x)}\\
 &\le e^{C(1+x^3)\delta}+\frac{2e^{-1/(32\delta)}}{\overline\Phi(x)}.
\end{aligned}
\end{equation}
The last inequality
uses $(1+x^3)\delta\le 1/8$ to bound $(1+x^3)^2\delta^2$ by $(1+x^3)\delta$,
and then $1+C(1+x^3)\delta\le e^{C(1+x^3)\delta}$.
Take $C_4$ to be the maximum of $2C_8$, $7282$, and the absolute coefficients in
\eqref{en:fixed-tail-lower-combined} and \eqref{en:fixed-tail-upper-combined}. Under \eqref{en:deterministic-range},
\eqref{en:fixed-tail-lower-combined} and \eqref{en:fixed-tail-upper-combined}
then give \eqref{en:deterministic-cmd}.
Replacing every $X_i$ by $-X_i$ leaves $r_i$ and $V_g$
unchanged and replaces $T_g$ by $-T_g$, which proves the left-tail bound.
\end{proof}

\begin{proof}[Proof of Proposition~\ref{lm:s3-coarse}]
For the lower tail, put
\[
 U_i=\min\!\left\{X_i^2,\frac12\sqrt{\frac{L}{\lceil\sqrt{|\mathcal J|}\rceil}}\right\},
 \qquad W_1=\sum_i U_i .
\]
Removing the $|\mathcal J|-\lfloor|\mathcal J|-\sqrt{|\mathcal J|}\rfloor=\lceil\sqrt{|\mathcal J|}\rceil$ largest squares subtracts at most
\[
 \lceil\sqrt{|\mathcal J|}\rceil\,\frac12
 \sqrt{\frac{L}{\lceil\sqrt{|\mathcal J|}\rceil}}
 =\frac12\sqrt{L\lceil\sqrt{|\mathcal J|}\rceil}
\]
from $W_1$. Since $U_j\le X_j^2$ for every retained index,
\[
 \p\left\{\sum_{j\in\mathcal I}X_j^2<t\right\}
 \le\p\left\{W_1<t+\tfrac12\sqrt{L\lceil\sqrt{|\mathcal J|}\rceil}\right\}.
\]
To center $W_1$, completing the square gives
$X_i^2-U_i\le \tfrac12 X_i^4\sqrt{\lceil\sqrt{|\mathcal J|}\rceil/L}$.
Summing expectations gives
$D^2-\e W_1\le\tfrac12\sqrt{L\lceil\sqrt{|\mathcal J|}\rceil}$.
Combining the two bounds yields
\begin{equation}\label{en:retained-centered-reduction}
 \p\left\{\sum_{j\in\mathcal I}X_j^2<t\right\}
 \le\p\left\{\e W_1-W_1>D^2-t-\sqrt{L\lceil\sqrt{|\mathcal J|}\rceil}\right\}.
\end{equation}
If $D^2-t\le\sqrt{L\lceil\sqrt{|\mathcal J|}\rceil}$, the bound in
\eqref{en:retained-lower-general} is $1$. Otherwise, for every $s\ge0$,
applying $e^{-y}\le1-y+y^2/2$ at $y=\kappa sU_i$ gives
\[
 \e e^{-\kappa s(U_i-\e U_i)}
 \le \exp\!\left\{\frac{\kappa^2s^2}{2}\e U_i^2\right\}.
\]
Applying the product bound \eqref{en:neighborhood-product} in Lemma~\ref{lm:s3-bernstein}
with $H_i=-s(U_i-\e U_i)$
and using $\sum_i\e U_i^2\le L$, we obtain
\[
 \e e^{s(\e W_1-W_1)}
 \le \prod_i\bigl(\e e^{-\kappa s(U_i-\e U_i)}\bigr)^{1/\kappa}
 \le e^{\kappa s^2 L/2}.
\]
For each $s>0$, Markov's inequality applied to $e^{s(\e W_1-W_1)}$ gives
\[
 \begin{aligned}
 &\p\left\{\e W_1-W_1>D^2-t-\sqrt{L\lceil\sqrt{|\mathcal J|}\rceil}\right\}\\
 &\quad=\p\left\{e^{s(\e W_1-W_1)}>
   \exp\!\left[s\left(D^2-t-\sqrt{L\lceil\sqrt{|\mathcal J|}\rceil}\right)\right]\right\}\\
 &\quad\le\exp\!\left\{-s\left(D^2-t-\sqrt{L\lceil\sqrt{|\mathcal J|}\rceil}\right)\right\}
   \,\e e^{s(\e W_1-W_1)}\\
 &\quad\le\exp\!\left\{-s\left(D^2-t-\sqrt{L\lceil\sqrt{|\mathcal J|}\rceil}\right)
   +\frac{\kappa s^2L}{2}\right\},
 \end{aligned}
\]
where the last step uses $\e e^{s(\e W_1-W_1)}\le e^{\kappa s^2L/2}$.
Taking the infimum over $s>0$ yields
\[
 \begin{aligned}
 &\p\left\{\e W_1-W_1>D^2-t-\sqrt{L\lceil\sqrt{|\mathcal J|}\rceil}\right\}\\
 &\quad\le\inf_{s>0}\exp\!\left\{
   -s\left(D^2-t-\sqrt{L\lceil\sqrt{|\mathcal J|}\rceil}\right)
   +\frac{\kappa s^2L}{2}\right\}\\
 &\quad=\exp\!\left\{-\frac{\left(D^2-t-\sqrt{L\lceil\sqrt{|\mathcal J|}\rceil}\right)^2}{2\kappa L}\right\}.
 \end{aligned}
\]
Substitution in \eqref{en:retained-centered-reduction} proves \eqref{en:retained-lower-general}.

For the upper tail, put
\[
 W_2=\sum_i\min\!\left\{X_i^2,2\sqrt{\frac{L}{\lceil\sqrt{|\mathcal J|}\rceil}}\right\}.
\]
If at most $\lceil\sqrt{|\mathcal J|}\rceil$ squares exceed this truncation level,
all of them are removed, so the retained sum is at most $W_2$. Hence
\begin{equation}\label{en:retained-upper-split}
 \begin{aligned}
 \p\left\{\sum_{j\in\mathcal I}X_j^2>D^2+t\right\}
 &\le\p(W_2>D^2+t)\\
 &\quad+\p\left\{\sum_i\ind_{\{X_i^2>2\sqrt{L/\lceil\sqrt{|\mathcal J|}\rceil}\}}
                 >\lceil\sqrt{|\mathcal J|}\rceil\right\}.
 \end{aligned}
\end{equation}
For the first term, $\e W_2\le D^2$. Each centered summand of $W_2$
is bounded in absolute value by $2\sqrt{L/\lceil\sqrt{|\mathcal J|}\rceil}$,
and the sum of the variances is at most $\sum_i\e X_i^4=L$.
For $s\ge0$ such that the denominator below is positive, exponential Markov's
inequality and \eqref{en:neighborhood-mgf} of Lemma~\ref{lm:s3-bernstein} give
\[
 \begin{aligned}
 \p(W_2>D^2+t)
 &\le e^{-st}\,\e e^{s(W_2-\e W_2)}\\
 &\le\exp\!\left\{-st+
 \frac{\kappa s^2L}{2\bigl(1-(2\kappa s/3)\sqrt{L/\lceil\sqrt{|\mathcal J|}\rceil}\bigr)}
 \right\}.
 \end{aligned}
\]
Now take
\[
 s=\frac{t}{\kappa\bigl(L+(2t/3)\sqrt{L/\lceil\sqrt{|\mathcal J|}\rceil}\bigr)}.
\]
Then
\[
 1-\frac{2\kappa s}{3}\sqrt{\frac{L}{\lceil\sqrt{|\mathcal J|}\rceil}}
 =\frac{L}{L+(2t/3)\sqrt{L/\lceil\sqrt{|\mathcal J|}\rceil}}>0,
\]
so the exponent reduces to
\[
 \begin{aligned}
 -st+\frac{\kappa s^2L}{2\bigl(1-(2\kappa s/3)\sqrt{L/\lceil\sqrt{|\mathcal J|}\rceil}\bigr)}
 &=-st+\frac{\kappa s^2}{2}
 \left(L+\frac{2t}{3}\sqrt{\frac{L}{\lceil\sqrt{|\mathcal J|}\rceil}}\right)\\
 &=-st+\frac{st}{2}=-\frac{st}{2}.
 \end{aligned}
\]
Substituting the chosen value of $s$ in $e^{-st/2}$ and using $2t/3\le t$ gives
\begin{equation}\label{en:upper-truncated-square-tail}
 \begin{aligned}
 \p(W_2>D^2+t)
 &\le\exp\!\left\{-\frac{t^2}{2\kappa\bigl(L+(2t/3)\sqrt{L/\lceil\sqrt{|\mathcal J|}\rceil}\bigr)}\right\}\\
 &\le\exp\!\left\{-\frac{t^2}{2\kappa\bigl(L+t\sqrt{L/\lceil\sqrt{|\mathcal J|}\rceil}\bigr)}\right\}.
 \end{aligned}
\end{equation}
For the second term, Markov's inequality gives
\[
 \sum_i\p\!\left(X_i^2>2\sqrt{\frac{L}{\lceil\sqrt{|\mathcal J|}\rceil}}\right)
 \le\frac{\lceil\sqrt{|\mathcal J|}\rceil}{4L}\sum_i\e X_i^4
 =\frac{\lceil\sqrt{|\mathcal J|}\rceil}4 .
\]
Applying exponential Markov's inequality and then the indicator bound
\eqref{en:neighborhood-indicators} in Lemma~\ref{lm:s3-bernstein} with $s=1/\kappa$, we obtain
\[
 \begin{aligned}
 &\p\left\{\sum_i\ind_{\{X_i^2>2\sqrt{L/\lceil\sqrt{|\mathcal J|}\rceil}\}}
                 >\lceil\sqrt{|\mathcal J|}\rceil\right\}\\
 &\quad\le\exp\!\left\{-\frac{\lceil\sqrt{|\mathcal J|}\rceil}{\kappa}\right\}
   \e\exp\!\left\{\frac1\kappa\sum_i
      \ind_{\{X_i^2>2\sqrt{L/\lceil\sqrt{|\mathcal J|}\rceil}\}}\right\}\\
 &\quad\le\exp\!\left\{-\frac{\lceil\sqrt{|\mathcal J|}\rceil}{\kappa}
     +\frac{e-1}{\kappa}\sum_i
       \p\!\left(X_i^2>2\sqrt{\frac{L}{\lceil\sqrt{|\mathcal J|}\rceil}}\right)\right\}.
 \end{aligned}
\]
Bounding the sum of probabilities in the exponent by $\lceil\sqrt{|\mathcal J|}\rceil/4$ gives
\[
 \begin{aligned}
 &\p\left\{\sum_i\ind_{\{X_i^2>2\sqrt{L/\lceil\sqrt{|\mathcal J|}\rceil}\}}
                 >\lceil\sqrt{|\mathcal J|}\rceil\right\}\\
 &\quad\le\exp\!\left\{-\frac{\lceil\sqrt{|\mathcal J|}\rceil}{\kappa}
                         \left(1-\frac{e-1}{4}\right)\right\}
 \le\exp\!\left\{-\frac{\lceil\sqrt{|\mathcal J|}\rceil}{2\kappa}\right\},
 \end{aligned}
\]
where the last inequality follows from $e<3$.
Adding this bound to \eqref{en:upper-truncated-square-tail} in
\eqref{en:retained-upper-split} proves \eqref{en:retained-upper-general}.
\end{proof}

\begin{proof}[Proof of Proposition~\ref{prop:s3-small-denominator}]
By \eqref{en:deterministic-quantities},
\[
 V_{g_-}<1/2\quad\Longleftrightarrow\quad
 1+\mu_{g_-}+\sum_i(X_i^2-\e X_i^2)+\sum_i\zeta_{g_-,i}<1/4.
\]
By \eqref{en:moment-inputs} of Lemma~\ref{lm:s3-moments} and the hypothesis $\kappa^3D^2L\le t_-$,
we have $|\mu_{g_-}|\le\kappa^3D^2L/(4t_-)\le1/4$. Thus
\begin{equation}\label{en:denominator-two-tails}
 \p(V_{g_-}<1/2)\le
 \p\Bigl(\sum_i\zeta_{g_-,i}<-1/4\Bigr)
 +\p\Bigl(\sum_i X_i^2-D^2<-1/4\Bigr).
\end{equation}
For the first term, \eqref{en:moment-inputs} of Lemma~\ref{lm:s3-moments} gives
$|\zeta_{g_-,i}|\le2t_+$. For $s>0$ with $2\kappa s t_+<3$,
exponential Markov's inequality and \eqref{en:neighborhood-mgf} of
Lemma~\ref{lm:s3-bernstein} at $-s$ give
\begin{equation}\label{en:neighborhood-tail}
 \begin{aligned}
 &\p\Bigl(\sum_i\zeta_{g_-,i}<-1/4\Bigr)\\
 &\quad\le\p\Bigl(-\sum_i\zeta_{g_-,i}\ge1/4\Bigr)\\
 &\quad\le e^{-s/4}\,\e\exp\!\Bigl\{-s\sum_i\zeta_{g_-,i}\Bigr\}\\
 &\quad\le\exp\!\left\{-\frac{s}{4}+
     \frac{\kappa s^2\sum_i\va(\zeta_{g_-,i})}{2(1-2\kappa s t_+/3)}\right\}.
 \end{aligned}
\end{equation}
If $\sum_i\va(\zeta_{g_-,i})=0$, every centered summand vanishes almost surely,
so the probability is zero. Otherwise, take
\[
 s=\frac{1}{4\kappa\{\sum_i\va(\zeta_{g_-,i})+t_+/6\}}.
\]
Then
\[
 1-\frac{2\kappa s t_+}{3}
 =\frac{\sum_i\va(\zeta_{g_-,i})}{\sum_i\va(\zeta_{g_-,i})+t_+/6}>0,
\]
and the exponent in \eqref{en:neighborhood-tail} becomes
\[
 \begin{aligned}
 -\frac{s}{4}+
 \frac{\kappa s^2\sum_i\va(\zeta_{g_-,i})}{2(1-2\kappa s t_+/3)}
 &=-\frac{s}{4}+\frac{\kappa s^2}{2}
       \left\{\sum_i\va(\zeta_{g_-,i})+\frac{t_+}{6}\right\}\\
 &=-\frac{s}{4}+\frac{s}{8}=-\frac{s}{8}.
 \end{aligned}
\]
Substituting $s$ and using $\sum_i\va(\zeta_{g_-,i})\le\kappa^2L$ from
\eqref{en:moment-inputs} of Lemma~\ref{lm:s3-moments}, we obtain
\begin{equation}\label{en:denominator-centered-correction-tail}
 \begin{aligned}
 \p\Bigl(\sum_i\zeta_{g_-,i}<-1/4\Bigr)
 &\le\exp\!\left\{-\frac{1}{32\kappa\{\sum_i\va(\zeta_{g_-,i})+t_+/6\}}\right\}\\
 &\le\exp\!\left\{-\frac{1}{32\kappa(\kappa^2L+t_+/6)}\right\}.
 \end{aligned}
\end{equation}

For the second term, $D^2=\sum_i\e X_i^2$. Thus, for every $s>0$,
exponential Markov's inequality gives
\[
 \begin{aligned}
 \p\Bigl(\sum_i X_i^2-D^2<-1/4\Bigr)
 &=\p\left\{\exp\!\Bigl[-s\sum_i(X_i^2-\e X_i^2)\Bigr]>e^{s/4}\right\}\\
 &\le e^{-s/4}\,\e\exp\!\Bigl\{-s\sum_i(X_i^2-\e X_i^2)\Bigr\}.
 \end{aligned}
\]
For each $i$, the exponential moment of the centered square satisfies
\[
 \begin{aligned}
 \e e^{-\kappa s(X_i^2-\e X_i^2)}
 &=e^{\kappa s\e X_i^2}\,\e e^{-\kappa sX_i^2}\\
 &\le e^{\kappa s\e X_i^2}
       \left(1-\kappa s\e X_i^2+\frac{\kappa^2s^2}{2}\e X_i^4\right)\\
 &\le e^{\kappa s\e X_i^2}
       \exp\!\left\{-\kappa s\e X_i^2+\frac{\kappa^2s^2}{2}\e X_i^4\right\}
 =\exp\!\left\{\frac{\kappa^2s^2}{2}\e X_i^4\right\}.
 \end{aligned}
\]
The first inequality uses $e^{-y}\le1-y+y^2/2$ at $y=\kappa s X_i^2\ge0$.
The second uses $1+y\le e^y$. Applying the product bound
\eqref{en:neighborhood-product} of Lemma~\ref{lm:s3-bernstein} to the summands
$-s(X_i^2-\e X_i^2)$ and using the preceding estimate for each factor, we obtain
\begin{equation}\label{en:nonnegative-lower}
 \begin{aligned}
 \e\exp\!\Bigl\{-s\sum_i(X_i^2-\e X_i^2)\Bigr\}
 &\le\prod_i\bigl(\e e^{-\kappa s(X_i^2-\e X_i^2)}\bigr)^{1/\kappa}\\
 &\le\prod_i\exp\!\left\{\frac{\kappa s^2}{2}\e X_i^4\right\}
 =\exp\!\left\{\frac{\kappa s^2}{2}\sum_i\e X_i^4\right\}.
 \end{aligned}
\end{equation}
Multiplying \eqref{en:nonnegative-lower} by the Markov factor $e^{-s/4}$
and using $\sum_i\e X_i^4=L$ gives
\[
 \p\Bigl(\sum_i X_i^2-D^2<-1/4\Bigr)
 \le e^{-s/4}\exp\!\left\{\frac{\kappa s^2L}{2}\right\}
 =\exp\!\left\{-\frac{s}{4}+\frac{\kappa s^2L}{2}\right\}.
\]
The exponent has derivative $-1/4+\kappa Ls$ and second derivative $\kappa L>0$.
Taking its minimizer $s=1/(4\kappa L)$ therefore gives
\[
 \p\Bigl(\sum_i X_i^2-D^2<-1/4\Bigr)
 \le\exp\!\left\{-\frac{1}{16\kappa L}+\frac{1}{32\kappa L}\right\}
 =\exp\!\left\{-\frac{1}{32\kappa L}\right\}.
\]
Adding this bound to \eqref{en:denominator-centered-correction-tail} in
\eqref{en:denominator-two-tails} gives
\[
 \p(V_{g_-}<1/2)\le
 \exp\left\{-\frac1{32\kappa L}\right\}
 +\exp\left\{-\frac1{32\kappa(\kappa^2L+t_+/6)}\right\}.
\]
By \eqref{en:proof-endpoints}, the hypothesis $\kappa^3D^2L\le t_-$ gives
$L\le 1/(4\kappa^3\sqrt{|\mathcal J|})\le1/4$, so $L\le\sqrt L/2$.
Also, \eqref{en:diagonal-moment-comparison} gives
$t_+=(D^2+1)/\sqrt{|\mathcal J|}\le(1+\kappa)\sqrt L$. Hence
\[
 \kappa^2 L+\frac{t_+}{6}
 \le\left(\frac{\kappa^2}{2}+\frac{1+\kappa}{6}\right)\sqrt L
 \le\kappa^2\sqrt L.
\]
Since $\kappa L\le\kappa^3\sqrt L$ as well, the two bounds give
\[
\begin{aligned}[b]
 \p(V_{g_-}<1/2)
 &\le \exp\!\left\{-\frac{1}{32\kappa L}\right\}
     +\exp\!\left\{-\frac{1}{32\kappa(\kappa^2 L+t_+/6)}\right\}\\
 &\le 2\exp\!\left\{-\frac{1}{32\kappa^3\sqrt L}\right\}.
\end{aligned}\qedhere
\]
\end{proof}

\subsection{Proofs of the auxiliary lemmas}\label{subsec:s3-lemmas}

Throughout this subsection, $B=1$, $D^2=\sum_i\e X_i^2$, and $\delta$ is given by
\eqref{en:theta}. All sums are over $\mathcal J$ unless otherwise indicated,
and $C$ denotes an absolute constant. Recall the deterministic cutoffs $t_-,t_+$
from \eqref{en:proof-endpoints}, the envelopes $g\in\{g_-,g_+\}$ from
\eqref{en:envelopes}, and the quantities $\zeta_{g,i}$, $\mu_g$, and $\Delta_g$
from \eqref{en:envelope-centered-quantities}, together with
$Z_{\lambda,g}=S-(\lambda/2)\Delta_g$ for $\lambda$ in the range
\eqref{en:tilt-domain}.

We first collect the moment estimates.

\begin{lemma}\label{lm:s3-moments}
Suppose that the local dependence assumptions hold and $L<\infty$.
Then
\begin{equation}\label{en:basic-moments}
 \begin{gathered}
 \sum_i\e|X_i|^p\le D^{4-p}L^{(p-2)/2},\quad 2\le p\le4,\\
 \sum_i\e|r_i|^q\le\kappa^qD^{4-2q}L^{q-1},\quad1\le q\le2.
 \end{gathered}
\end{equation}
For each $i\in\mathcal J$, define
\[
 q_i=(\e|X_i|^4)^{1/4}
              \sum_{j\in\mathcal A_i}(\e|X_j|^4)^{1/4}.
\]
For both $g=g_-$ and $g=g_+$, we have
\begin{equation}\label{en:moment-inputs}
 \begin{gathered}
 |\mu_g|\le \frac{\kappa^3D^2L}{4t_-},\qquad
 |\zeta_{g,i}|\le2t_+,\qquad
 \sum_i\e\zeta_{g,i}^2\le\kappa^2L,\qquad
 \sum_iq_i^2\le\kappa^2L,\\
 \|(X_i^2-\e X_i^2)+\zeta_{g,i}\|_2\le q_i,\qquad
 \|X_iY_i-\e X_iY_i\|_2\le q_i,\\
 \va\Bigl(\sum_i X_i^2\Bigr)\le\kappa L,\qquad
 \va\Big(\sum_i\zeta_{g,i}\Big)\le\kappa^3L,
 \qquad \e\Delta_g^2\le\kappa^3L.
 \end{gathered}
\end{equation}
\end{lemma}

\begin{proof}
For the first bound in \eqref{en:basic-moments}, H\"older's inequality,
first for each coordinate and then for the sum, gives
\[
 \sum_i\e|X_i|^p
 \le\sum_i(\e X_i^2)^{(4-p)/2}
                 (\e|X_i|^4)^{(p-2)/2}
 \le D^{4-p}L^{(p-2)/2}.
\]
For $r_i=X_i\sum_{j\in\mathcal A_i\setminus\{i\}}X_j$, each index occurs at
most $\kappa$ times in each position among the pairs $(i,j)$ in the sum.
Using this count and the first bound in \eqref{en:basic-moments} at $p=2q$, we obtain, for $1\le q\le2$,
\[
 \sum_i\e|r_i|^q
 \le\frac{\kappa^{q-1}}2
   \sum_i\sum_{j\in\mathcal A_i\setminus\{i\}}
           (\e|X_i|^{2q}+\e|X_j|^{2q})
 \le\kappa^qD^{4-2q}L^{q-1}.
\]
For the bias in \eqref{en:moment-inputs}, write
$\mu_g=\sum_i\e\{g(r_i)-r_i\}$, using $\sum_i\e(X_iY_i)=1$ from \eqref{en:scale-comparison}.
Both clipping levels are at least $t_-$, so
$|g(r_i)-r_i|\le(|r_i|-t_-)_+\le r_i^2/(4t_-)$. Hence
\[
 |\mu_g|\le\frac{1}{4t_-}\sum_i\e r_i^2
 \le\frac{\kappa^2L}{4t_-}\le\frac{\kappa^3D^2L}{4t_-}.
\]
The last two inequalities follow from \eqref{en:basic-moments} at $q=2$ and
from \eqref{en:scale-comparison}, respectively. Also $|g(r_i)|\le\min\{|r_i|,t_+\}$ gives
$|\zeta_{g,i}|\le2t_+$ and $\sum_i\e\zeta_{g,i}^2\le\sum_i\e r_i^2\le\kappa^2 L$.

To bound $\e\Delta_g^2$, expand the square of the sum of its centered
summands. For any centered $F_i$ measurable with respect to
$\sigma(X_{\mathcal A_i})$, (LD2) removes the terms with
$j\notin\mathcal N_i$. Since $|\mathcal N_i|\le\kappa$ and
$j\in\mathcal N_i$ if and only if $i\in\mathcal N_j$, we obtain
\begin{equation}\label{en:local-centered-sum-variance}
 \e\Big(\sum_iF_i\Big)^2
 =\sum_i\sum_{j\in \mathcal N_i}\e(F_iF_j)
 \le\kappa\sum_i\e F_i^2.
\end{equation}
Taking $F_i=X_i^2-\e X_i^2$ and $F_i=\zeta_{g,i}$ gives, respectively,
$\va(\sum_iX_i^2)\le\kappa L$ and $\va(\sum_i\zeta_{g,i})\le\kappa^3 L$.
For $F_i=(X_i^2-\e X_i^2)+\zeta_{g,i}$, put $a_i=(\e|X_i|^4)^{1/4}$.
The independent-copy identity for variance and the $1$-Lipschitz property
of $g$ give $\va(g(r_i))\le\va(r_i)$. Hence
\[
 \|(X_i^2-\e X_i^2)+\zeta_{g,i}\|_2
 \le a_i^2+\|r_i\|_2
 \le a_i\sum_{j\in\mathcal A_i}a_j=q_i.
\]
The same upper bound applies to $\|X_iY_i-\e X_iY_i\|_2$.
It remains to sum these squared norms. By Cauchy--Schwarz and the same
row and column counts,
\[
 \sum_iq_i^2
 \le\kappa\sum_i\sum_{j\in\mathcal A_i}a_i^2a_j^2
 \le\frac\kappa2\sum_i\sum_{j\in\mathcal A_i}(a_i^4+a_j^4)
 \le\kappa^2L.
\]
Applying \eqref{en:local-centered-sum-variance} gives $\e\Delta_g^2\le\kappa\sum_iq_i^2\le\kappa^3L$, as asserted.
\end{proof}

We use the neighborhoods $\mathcal A_i\subseteq\mathcal B_i$ to
bound exponential moments of locally measurable sums.

\begin{lemma}\label{lm:s3-bernstein}
If each $H_i$ is $\sigma(X_{\mathcal A_i})$-measurable
and $\e e^{\kappa H_i}<\infty$ for every $i\in\JJ$, then
\begin{equation}\label{en:neighborhood-product}
 \e\exp\!\left\{\sum_{i\in\JJ}H_i\right\}
 \le \prod_{i\in\JJ}\left(\e e^{\kappa H_i}\right)^{1/\kappa}.
\end{equation}
Let $U_i$ be $\sigma(X_{\mathcal A_i})$-measurable. If
$|U_i-\e U_i|\le u$ for some $u>0$, then, for $\kappa|s|u<3$,
\begin{equation}\label{en:neighborhood-mgf}
 \e\exp\Big\{s\sum_i(U_i-\e U_i)\Big\}
 \le\exp\left\{\frac{\kappa s^2\sum_i\va(U_i)}
                         {2(1-\kappa|s|u/3)}\right\}.
\end{equation}
For $\sigma(X_{\mathcal A_i})$-measurable indicators $\mathbf{I}_i$ and $s\ge0$,
\begin{equation}\label{en:neighborhood-indicators}
 \e\exp\Big\{s\sum_i \mathbf{I}_i\Big\}
 \le\exp\left\{\frac{e^{\kappa s}-1}{\kappa}\sum_i\e \mathbf{I}_i\right\}.
\end{equation}
\end{lemma}

\begin{proof}
\emph{For \eqref{en:neighborhood-product}.}
Start with $\kappa$ empty sets $G_1,\ldots,G_\kappa$ and insert the indices
of $\JJ$ one at a time. When inserting $i$, choose a set containing no
member of $\mathcal N_i$. Such a set exists since $i\in\mathcal N_i$ and
\[
 \#\{\ell:G_\ell\cap\mathcal N_i\ne\varnothing\}
 \le |\mathcal N_i\setminus\{i\}|\le\kappa-1.
\]
Since each index is placed in exactly one set,
\[
 \JJ=\bigcup_{\ell=1}^{\kappa}G_\ell,\qquad
 G_\ell\cap G_m=\varnothing\quad(\ell\ne m).
\]
By the choice of the sets and the definition of $\mathcal N_i$,
\[
 i,j\in G_\ell,\ i\ne j
 \ \Longrightarrow\ \mathcal B_i\cap\mathcal B_j=\varnothing.
\]
For each $i\in G_\ell$ we therefore have
\[
 \bigcup_{j\in G_\ell\setminus\{i\}}\mathcal A_j
 \subseteq\bigcup_{j\in G_\ell\setminus\{i\}}\mathcal B_j
 \subseteq\mathcal B_i^c .
\]
Since $H_i$ is $\sigma(X_{\mathcal A_i})$-measurable, (LD2) makes it
independent of $(H_j)_{j\in G_\ell\setminus\{i\}}$. Factoring the
expectation one index at a time gives
\[
 \e\exp\!\left\{\kappa\sum_{i\in G_\ell}H_i\right\}
 =\prod_{i\in G_\ell}\e e^{\kappa H_i}.
\]
Applying H\"older's inequality to the product over $\ell$ and then using
this factorization, we obtain
\[
 \begin{aligned}
 \e\exp\!\left\{\sum_{i\in\JJ}H_i\right\}
 &=\e\prod_{\ell=1}^{\kappa}\exp\!\left\{\sum_{i\in G_\ell}H_i\right\}\\
 &\le\prod_{\ell=1}^{\kappa}
     \left(\e\exp\!\left\{\kappa\sum_{i\in G_\ell}H_i\right\}\right)^{1/\kappa}\\
 &=\prod_{\ell=1}^{\kappa}\prod_{i\in G_\ell}
       (\e e^{\kappa H_i})^{1/\kappa}
 =\prod_{i\in\JJ}(\e e^{\kappa H_i})^{1/\kappa}.
 \end{aligned}
\]

\emph{For \eqref{en:neighborhood-mgf}.}
Since $|U_i-\e U_i|\le u$, for every integer $k\ge2$,
\[
 \e|U_i-\e U_i|^k
 \le u^{k-2}\e(U_i-\e U_i)^2=u^{k-2}\va(U_i),
 \qquad k!\ge 2\cdot 3^{k-2}.
\]
Boundedness permits termwise expectation in the exponential series.
The linear term vanishes since $\e(U_i-\e U_i)=0$. For $\kappa|s|u<3$,
\[
 \begin{aligned}
 \e e^{\kappa s(U_i-\e U_i)}
 &=1+\sum_{k=2}^{\infty}\frac{(\kappa s)^k}{k!}\,\e[(U_i-\e U_i)^k]\\
 &\le 1+\va(U_i)\sum_{k=2}^{\infty}
                    \frac{(\kappa|s|)^k u^{k-2}}{k!}\\
 &\le 1+\frac{\kappa^2s^2\va(U_i)}{2}
             \sum_{k=2}^{\infty}\left(\frac{\kappa|s|u}{3}\right)^{k-2}\\
 &=1+\frac{\kappa^2s^2\va(U_i)}{2(1-\kappa|s|u/3)}
 \le\exp\!\left\{\frac{\kappa^2s^2\va(U_i)}{2(1-\kappa|s|u/3)}\right\}.
 \end{aligned}
\]
Taking $H_i=s(U_i-\e U_i)$ in \eqref{en:neighborhood-product} gives
\[
 \begin{aligned}
 \e\exp\!\left\{s\sum_i(U_i-\e U_i)\right\}
 &\le\prod_i\left(\e e^{\kappa s(U_i-\e U_i)}\right)^{1/\kappa}\\
 &\le\prod_i\exp\!\left\{\frac{\kappa s^2\va(U_i)}{2(1-\kappa|s|u/3)}\right\}
 =\exp\!\left\{\frac{\kappa s^2\sum_i\va(U_i)}{2(1-\kappa|s|u/3)}\right\}.
 \end{aligned}
\]

\emph{For \eqref{en:neighborhood-indicators}.}
Since $\mathbf{I}_i\in\{0,1\}$,
\[
 \e e^{\kappa s\mathbf{I}_i}
 =\p(\mathbf{I}_i=0)+e^{\kappa s}\p(\mathbf{I}_i=1)
 =1+(e^{\kappa s}-1)\e \mathbf{I}_i.
\]
Taking $H_i=s\mathbf{I}_i$ in \eqref{en:neighborhood-product} and using $1+y\le e^y$, we obtain
\[
\begin{aligned}[b]
 \e\exp\!\left\{s\sum_i \mathbf{I}_i\right\}
 &\le\prod_i(\e e^{\kappa s\mathbf{I}_i})^{1/\kappa}
 =\prod_i\{1+(e^{\kappa s}-1)\e \mathbf{I}_i\}^{1/\kappa}\\
 &\le\prod_i\exp\!\left\{\frac{e^{\kappa s}-1}{\kappa}\,\e \mathbf{I}_i\right\}
 =\exp\!\left\{\frac{e^{\kappa s}-1}{\kappa}\sum_i\e \mathbf{I}_i\right\}.
\end{aligned}\qedhere
\]
\end{proof}

We next establish a Stein identity.
For $w,u\in\mathbb R$, let
$\mathbf{1}(w,u)=\ind_{\{-w\le u\le0\}}-\ind_{\{0\le u\le-w\}}$. Put
\[
 \begin{aligned}
 K_i(u)&=X_i \mathbf{1}(Y_i,u),\\
 \widetilde K_i(u)&=X_i\bigg[
 \mathbf{1}\bigg(Y_i-\frac{\lambda}{2}\bigg\{
     \sum_{j\in\mathcal A_i}(X_j^2-\e X_j^2)
     +\sum_{j:\,\mathcal A_j\cap\mathcal A_i\ne\varnothing}\zeta_{g,j}
                 \bigg\},u\bigg)-\mathbf{1}(Y_i,u)\bigg].
 \end{aligned}
\]
Write $K(u)=\sum_i K_i(u)$ and $\widetilde K(u)=\sum_i \widetilde K_i(u)$.

\begin{lemma}\label{lm:s3-stein-identity}
Let $\lambda>0$. For every locally absolutely continuous $f$ for which the expectations
and integrals exist, we have
\begin{equation}\label{en:stein-identity}
 \begin{aligned}
 \e[Z_{\lambda,g}f(Z_{\lambda,g})]
 &=\e\int f'(Z_{\lambda,g}+u)K(u)\,du
     -\frac{\lambda}{2}\e[\Delta_g f(Z_{\lambda,g})]\\
 &\quad+\e\int f'(Z_{\lambda,g}+u)\widetilde K(u)\,du .
 \end{aligned}
\end{equation}
\end{lemma}

\begin{proof}
Since $Z_{\lambda,g}=S-(\lambda/2)\Delta_g$,
\begin{equation}\label{en:stein-linear-expectation}
 \e[Z_{\lambda,g}f(Z_{\lambda,g})]
 =\sum_i\e[X_i f(Z_{\lambda,g})]
  -\frac{\lambda}{2}\e[\Delta_g f(Z_{\lambda,g})].
\end{equation}
To evaluate the $i$th summand, define the sum of the terms supported outside
$\mathcal A_i$ by
\[
 Z_{\lambda,g}^{(i)}
 = S_{\mathcal A_i^c}
 -\frac{\lambda}{2}\left\{
    \sum_{j\notin\mathcal A_i}(X_j^2-\e X_j^2)
    +\sum_{j:\,\mathcal A_j\cap\mathcal A_i=\varnothing}\zeta_{g,j}
   \right\}.
\]
Each $\zeta_{g,j}$ in this sum depends only on $X_{\mathcal A_j}$ with
$\mathcal A_j\subseteq\mathcal A_i^c$. Thus (LD1) gives
\[
 \begin{aligned}
 \e[X_i\mid X_{\mathcal A_i^c}]&=\e X_i=0,\\
 \e[X_i f(Z_{\lambda,g}^{(i)})]
 &=\e\!\left[f(Z_{\lambda,g}^{(i)})\,\e[X_i\mid X_{\mathcal A_i^c}]\right]=0 .
 \end{aligned}
\]
Subtracting $Z_{\lambda,g}^{(i)}$ from $Z_{\lambda,g}$ and using the
definitions of $K_i$ and $\widetilde K_i$, we obtain
\[
 \begin{aligned}
 Z_{\lambda,g}-Z_{\lambda,g}^{(i)}
 &=Y_i-\frac{\lambda}{2}\left\{
     \sum_{j\in\mathcal A_i}(X_j^2-\e X_j^2)
    +\sum_{j:\,\mathcal A_j\cap\mathcal A_i\ne\varnothing}\zeta_{g,j}\right\},\\
 X_i \mathbf{1}(Z_{\lambda,g}-Z_{\lambda,g}^{(i)},u)&=K_i(u)+\widetilde K_i(u).
 \end{aligned}
\]
For any locally integrable $h$, the definition of $\mathbf{1}(w,u)$ gives
\[
 \int_{\mathbb R}h(u)\mathbf{1}(w,u)\,du
 =\begin{cases}
   \displaystyle\int_{-w}^{0}h(u)\,du,&w\ge0,\\[3pt]
   \displaystyle-\int_{0}^{-w}h(u)\,du,&w<0 .
  \end{cases}
\]
By absolute continuity of $f$ on the interval between the two arguments,
\[
 \begin{aligned}
 \e[X_i f(Z_{\lambda,g})]
 &=\e\!\left[X_i\{f(Z_{\lambda,g})-f(Z_{\lambda,g}^{(i)})\}\right]\\
 &=\e\!\left[X_i\int_{Z_{\lambda,g}^{(i)}}^{Z_{\lambda,g}}f'(v)\,dv\right]\\
 &=\e\!\left[X_i\int_{Z_{\lambda,g}^{(i)}-Z_{\lambda,g}}^0
                     f'(Z_{\lambda,g}+u)\,du\right]\\
 &=\e\int_{\mathbb R} f'(Z_{\lambda,g}+u)\{K_i(u)+\widetilde K_i(u)\}\,du .
 \end{aligned}
\]
Summing over $i$ and substituting into \eqref{en:stein-linear-expectation} yields
\[
 \begin{aligned}
 \e[Z_{\lambda,g}f(Z_{\lambda,g})]
 &=\e\int_{\mathbb R} f'(Z_{\lambda,g}+u)K(u)\,du
     -\frac{\lambda}{2}\e[\Delta_g f(Z_{\lambda,g})]\\
 &\quad+\e\int_{\mathbb R} f'(Z_{\lambda,g}+u)\widetilde K(u)\,du ,
 \end{aligned}
\]
which proves \eqref{en:stein-identity}.
\end{proof}

Lemma~\ref{lm:s3-tilt-inputs} bounds weighted second moments of sums of centered local functions,
and Lemma~\ref{lm:s3-kernel-bounds} gives weighted integral bounds for the kernels in the Stein identity.

\begin{lemma}\label{lm:s3-tilt-inputs}
Suppose $0<L\le1$ and \eqref{en:tilt-domain} holds. For each $i\in\mathcal J$,
let $F_i$ be $\sigma(X_{\mathcal A_i})$-measurable with $\e F_i=0$ and
$\e F_i^2<\infty$, and let $F=\sum_i F_i$. For deterministic functions
$a,b,r:\mathcal J\to[0,1]$ satisfying $a(i)^2\le b(i)$ for every $i$, set
\begin{equation}\label{en:admissible-tilt}
 W=W_{a,b,r,\lambda,g}
 =\sum_i\left[a(i)X_i-\frac{\lambda}{2}
       \{b(i)(X_i^2-\e X_i^2)+r(i)\zeta_{g,i}\}\right].
\end{equation}
There is an absolute constant $C_5$ such that, for every $0\le t\le17\lambda/16$,
\begin{equation}\label{en:weighted-second}
 \e[F^2e^{tW}]
 \le C_5\kappa^2(1+D)^2e^{17\kappa/8}(1+t^2)
       \Big(\sum_i\e F_i^2\Big)\,\e e^{tW}.
\end{equation}
In particular, when $a=b=r\equiv1$, we have $W=Z_{\lambda,g}$.
Taking $F=\Delta_g$ gives
\begin{equation}\label{en:weighted-delta}
 \e[\Delta_g^2e^{tZ_{\lambda,g}}]
 \le C_5\kappa^4(1+D)^2e^{17\kappa/8}L(1+t^2)\,\e e^{tZ_{\lambda,g}}.
\end{equation}
Taking $F=\sum_i X_iY_i-1$ gives
\begin{equation}\label{en:weighted-covariance}
 \e\!\left[\Big(\sum_i X_iY_i-1\Big)^2e^{tZ_{\lambda,g}}\right]
 \le C_5\kappa^4(1+D)^2e^{17\kappa/8}L(1+t^2)\,\e e^{tZ_{\lambda,g}}.
\end{equation}
We also have
\begin{equation}\label{en:weighted-centered-kernels}
\begin{aligned}
 &\e\!\left[e^{tZ_{\lambda,g}}\int\!\Bigl(\sum_i(K_i(u)-\e K_i(u))\Bigr)^2\,du\right]\\
 &\qquad\le C_5\kappa^3D(1+D)^2e^{17\kappa/8}\sqrt L(1+t^2)\,\e e^{tZ_{\lambda,g}},\\
 &\e\!\left[e^{tZ_{\lambda,g}}\int\!|u|\Bigl(\sum_i(K_i(u)-\e K_i(u))\Bigr)^2\,du\right]\\
 &\qquad\le C_5\kappa^4(1+D)^2e^{17\kappa/8}L(1+t^2)\,\e e^{tZ_{\lambda,g}}.
\end{aligned}
\end{equation}
Both bounds hold with $K_i^*(u)-\e K_i^*(u)$ in place of $K_i(u)-\e K_i(u)$, where
\[
 M_i=\max_{j\in\mathcal A_i}|X_j|,\qquad
 K_i^*(u)=K_i(u)\ind_{\{M_i\le L^{1/4}\}},\qquad K^*(u)=\sum_i K_i^*(u).
\]
In fact, one may take $C_5=18000$.
\end{lemma}

\begin{proof}
Fix $0\le t\le17\lambda/16$. For
\eqref{en:weighted-second}, let $\ell^2=\sum_i\e F_i^2$. If $\ell=0$, then
$F=0$ almost surely. Otherwise, with
\[
 \chi_\ell(w)=\operatorname{sgn}(w)\min\{|w|,\ell\},\qquad
 \widetilde F_i=\chi_\ell(F_i)-\e\chi_\ell(F_i),
\]
we have
\begin{equation}\label{en:weighted-truncation-split}
\begin{aligned}
 \e[F^2e^{tW}]
 &=\e\!\left[\left\{\sum_i\widetilde F_i+
                \sum_i(F_i-\widetilde F_i)\right\}^{\!2}e^{tW}\right]\\
 &\le 2\e\!\left[\Big(\sum_i\widetilde F_i\Big)^2e^{tW}\right]
      +2\e\!\left[\Big(\sum_i(F_i-\widetilde F_i)\Big)^2e^{tW}\right].
\end{aligned}
\end{equation}

\emph{For the first term in \eqref{en:weighted-truncation-split}.}
Write $u_*=e^{-17\kappa/32}/(32\kappa)$ and
$m(s)=\e e^{tW+s\sum_i\widetilde F_i}/\e e^{tW}$ for $|s|\ell\le u_*$.
For any $A\ge0$, integrating the tail and applying exponential Markov at
$s=\pm u_*/\ell$ give
\[
\begin{aligned}
 \frac{\e[(\sum_i\widetilde F_i)^2e^{tW}]}{\ell^2\,\e e^{tW}}
 &\le 2A^2+4\int_0^\infty y\,
    \frac{\e[e^{tW}\ind_{\{|\sum_i\widetilde F_i|>(A+y)\ell\}}]}
         {\e e^{tW}}\,dy\\
 &\le 2A^2+4\{m(u_*/\ell)+m(-u_*/\ell)\}
              \int_0^\infty y e^{-u_*(A+y)}\,dy\\
 &=2A^2+4u_*^{-2}e^{-u_*A}\{m(u_*/\ell)+m(-u_*/\ell)\}.
\end{aligned}
\]
The first inequality uses $w^2\le2A^2+2(w-A)_+^2$ for $w\ge0$.
To estimate $m(\pm u_*/\ell)$, write the individual exponents as
\[
 z_i(s)=t\left[a(i)X_i-\frac{\lambda}{2}
       \{b(i)(X_i^2-\e X_i^2)+r(i)\zeta_{g,i}\}\right]
       +s\eta_i\widetilde F_i .
\]
Here $\eta_i=1$ in $m(s)$ and $\eta_i\in[0,1]$ in the interpolated weights below.
Since $a(i)^2\le b(i)$, completing the square gives
\[
 t a(i)X_i-\frac{t\lambda b(i)}2 X_i^2
 \le\frac{t}{2\lambda},\qquad
 z_i(s)\le\frac{t}{2\lambda}
           +t\lambda(\sqrt L+t_+)+2|s|\ell .
\]
For $b(i)=0$ the linear and quadratic terms both vanish. The bound
$|\zeta_{g,i}|\le2t_+$ is from \eqref{en:moment-inputs} of
Lemma~\ref{lm:s3-moments}. Thus the exponentials are bounded and
$|\widetilde F_i|\le2\ell$ permits differentiation. For $\eta_i=1$,
\[
 \log m(s)=\int_0^s\frac{m'(w)}{m(w)}\,dw,\qquad
 \frac{m'(s)}{m(s)}
  =\frac{\sum_i\e[\widetilde F_i e^{\sum_j z_j(s)}]}{\e e^{\sum_j z_j(s)}}.
\]
For each numerator, (LD2) gives
$\e[\widetilde F_i e^{\sum_{j\notin\mathcal N_i}z_j(s)}]=0$. Hence
\begin{equation}\label{en:local-tilt-interpolation}
\begin{aligned}
 \e[\widetilde F_i e^{\sum_j z_j(s)}]
 &=\e\!\left[\widetilde F_i
        \left(e^{\sum_j z_j(s)}-e^{\sum_{j\notin\mathcal N_i}z_j(s)}\right)\right]\\
 &=\int_0^1\sum_{j\in\mathcal N_i}\e[\widetilde F_i z_j(s)E_{i,v}]\,dv,\\
 E_{i,v}&=\exp\!\left\{\sum_{j\notin\mathcal N_i}z_j(s)
                    +v\sum_{j\in\mathcal N_i}z_j(s)\right\}.
\end{aligned}
\end{equation}
In each integrand, Cauchy--Schwarz gives
\[
 \frac{|\e[\widetilde F_i z_j(s)E_{i,v}]|}{\e e^{\sum_k z_k(s)}}
 \le
 \left\{\frac{\e[\widetilde F_i^2 E_{i,v}]}{\e E_{i,v}}\,
        \frac{\e[z_j(s)^2 E_{i,v}]}{\e E_{i,v}}\right\}^{1/2}
 \frac{\e E_{i,v}}{\e e^{\sum_k z_k(s)}}.
\]
To bound the two weighted moments and the ratio, we delete local summands.
The exponents in $E_{i,v}$ are admissible since
$(va(j))^2\le vb(j)$ and $0\le v\eta_j\le1$.
For any such array, H\"older's inequality and $|g(r_i)|\le|r_i|$ give
\[
\begin{aligned}
 \|b(i)(X_i^2-\e X_i^2)+r(i)\zeta_{g,i}\|_2
 &\le\|X_i\|_4^2+\|X_i\|_4
             \sum_{j\in\mathcal A_i\setminus\{i\}}\|X_j\|_4=q_i,\\
 \|z_i(0)\|_2
 &\le t\{\|X_i\|_2+\lambda q_i/2\}.
\end{aligned}
\]
For the deterministic upper bound on $z_i(0)$, use
$t_+\le(1+\kappa)\sqrt L$ from \eqref{en:proof-endpoints} and
\eqref{en:diagonal-moment-comparison}. By \eqref{en:tilt-domain},
\begin{equation}\label{en:tilt-cutoff-bound}
 32\kappa(\sqrt L+t_+)\lambda^2
 \le 32\kappa(\kappa+2)\lambda^2\sqrt L
 \le\frac{\kappa+2}{32\kappa}e^{-17\kappa/16}\le\frac3{32}<1 .
\end{equation}
Applying \eqref{en:tilt-cutoff-bound} with $t\le17\lambda/16$, and using
$\lambda L^{1/4}\le u_*$ and $q_i\le\kappa\sqrt L$, we obtain
\begin{equation}\label{en:coordinate-upper}
\begin{aligned}
 z_i(0)&\le\frac{t}{2\lambda}+t\lambda(\sqrt L+t_+)
       \le\frac{17}{32}+\frac{17}{512\kappa}\le\frac{17}{32}+\frac1{2\kappa},\\
 \e|z_i(0)|&\le t(L^{1/4}+\lambda\kappa\sqrt L/2)
       \le\tfrac{17}{16}u_*(1+\kappa u_*/2)\le3u_* .
\end{aligned}
\end{equation}
Now $|\widetilde F_i|\le2\ell$ and
$\|\widetilde F_i\|_2^2\le\e\chi_\ell(F_i)^2\le\e F_i^2\le\ell^2$ give
\[
 z_i(s)\le\frac{17}{32}+\frac1{2\kappa}+2u_*
       \le\frac{17}{32}+\frac1\kappa,\qquad
 \e|z_i(s)|\le3u_*+|s|\ell\le4u_*.
\]

For a deletion, write $z_i=z_i(s)$,
$h_H(\omega)=\e e^{\omega\sum_{j\in H}z_j}$, and
\[
 K(\omega)=\max\left\{1,\max_{i\in H\subseteq\mathcal J}
          \frac{h_{H\setminus\{i\}}(\omega)}{h_H(\omega)}\right\},
 \qquad 0\le\omega\le1.
\]
For $i\in H$, $(1-e^{\omega z_i})_+\le\omega |z_i|$ and (LD2) give
\[
\begin{aligned}
 h_{H\setminus\{i\}}(\omega)-h_H(\omega)
 &=\e\!\left[e^{\omega\sum_{j\in H\setminus\{i\}}z_j}(1-e^{\omega z_i})\right]\\
 &\le\omega e^{1+17\kappa/32}
             \e\!\left[|z_i|e^{\omega\sum_{j\in H\setminus\mathcal N_i}z_j}\right]\\
 &=\omega e^{1+17\kappa/32}\e|z_i|\,h_{H\setminus\mathcal N_i}(\omega)
 \le\frac{e}{8\kappa}h_{H\setminus\mathcal N_i}(\omega).
\end{aligned}
\]
Removing the $|H\cap\mathcal N_i|\le\kappa$ indices successively gives
\[
 \frac{h_{H\setminus\mathcal N_i}(\omega)}{h_H(\omega)}
 \le K(\omega)^\kappa,\qquad
 K(\omega)\le1+\frac{e}{8\kappa}K(\omega)^\kappa.
\]
At $K(\omega)=1+1/\kappa$ the last right-hand side is at most
$1+e^2/(8\kappa)<1+1/\kappa$. By continuity and $K(0)=1$,
\begin{equation}\label{en:single-deletion-ratio}
 K(\omega)\le1+1/\kappa,\qquad 0\le\omega\le1.
\end{equation}
For arrays $(z_i)$ and $(z'_i)$ agreeing outside $A$, $|A|\le\kappa$,
\[
 \frac{\e e^{\sum_i z_i}}{\e e^{\sum_i z'_i}}
 \le e^{1+17\kappa/32}
    \frac{\e e^{\sum_{i\notin A}z'_i}}{\e e^{\sum_i z'_i}}
 \le e^{1+17\kappa/32}(1+1/\kappa)^\kappa .
\]
Interchanging the two admissible arrays yields
\begin{equation}\label{en:local-ratio}
 e^{-2-17\kappa/32}\,\e e^{\sum_i z'_i}
 \le\e e^{\sum_i z_i}\le e^{2+17\kappa/32}\,\e e^{\sum_i z'_i}.
\end{equation}
For $G_i\ge0$ measurable with respect to $\sigma(X_{\mathcal A_i})$, (LD2) gives
\begin{equation}\label{en:local-domination}
\begin{aligned}
 \e[G_i e^{\sum_j z_j}]
 &\le e^{1+17\kappa/32}\,\e[G_i e^{\sum_{j\notin\mathcal N_i}z_j}]
  =e^{1+17\kappa/32}\,\e G_i\,\e e^{\sum_{j\notin\mathcal N_i}z_j}\\
 &\le e^{2+17\kappa/32}\,\e G_i\,\e e^{\sum_j z_j}.
\end{aligned}
\end{equation}

Returning to \eqref{en:local-tilt-interpolation}, apply
\eqref{en:local-domination} to $\widetilde F_i^2$ and $z_j(s)^2$ under $E_{i,v}$,
and \eqref{en:local-ratio} to the remaining ratio. This gives
\[
\begin{aligned}
 \frac{|\e[\widetilde F_i z_j(s)E_{i,v}]|}{\e e^{\sum_k z_k(s)}}
 &\le e^{4+17\kappa/16}\|\widetilde F_i\|_2\|z_j(s)\|_2\\
 &\le e^{4+17\kappa/16}\|F_i\|_2
       \{t(\|X_j\|_2+\lambda q_j/2)+|s|\|F_j\|_2\},\\
 \left|\frac{m'(s)}{m(s)}\right|
 &\le e^{4+17\kappa/16}\sum_i\|F_i\|_2
       \sum_{j\in\mathcal N_i}\{t(\|X_j\|_2+\lambda q_j/2)+|s|\|F_j\|_2\}.
\end{aligned}
\]
To sum the two neighborhood terms, use
\[
 \sum_i\left(\sum_{j\in\mathcal N_i}v_j\right)^2
 \le\kappa\sum_i\sum_{j\in\mathcal N_i}v_j^2
 \le\kappa^2\sum_jv_j^2 \qquad(v_j\ge0).
\]
By \eqref{en:moment-inputs} of Lemma~\ref{lm:s3-moments} and
$\lambda\kappa\sqrt L\le1$ from \eqref{en:tilt-domain},
\begin{equation}\label{en:local-l2-counts}
\begin{aligned}
 \left\|\sum_{j\in\mathcal N_i}z_j(0)\right\|_2
 &\le t\sum_{j\in\mathcal N_i}(\|X_j\|_2+\lambda q_j/2),\\
 \left\{\sum_i\left[\sum_{j\in\mathcal N_i}(\|X_j\|_2+\lambda q_j/2)\right]^2\right\}^{1/2}
 &\le\kappa(D+\lambda\kappa\sqrt L/2)\le\kappa(D+1/2).
\end{aligned}
\end{equation}
The same count with $v_j=\|F_j\|_2$ gives $\kappa\ell$ for the second
neighborhood norm. Thus Cauchy--Schwarz in $i$ and $m(0)=1$ give
\[
\begin{aligned}
 |m'(s)/m(s)|&\le e^{4+17\kappa/16}\kappa
                  \{(D+1/2)t\ell+|s|\ell^2\},\\
 \log m(\pm u_*/\ell)
 &\le e^{4+17\kappa/16}\kappa
               \{(D+1/2)tu_*+u_*^2/2\}.
\end{aligned}
\]
In the second-moment bound above take $A=e^{4+17\kappa/16}\kappa(D+1/2)t$.
Since $e^{4+17\kappa/16}\kappa u_*^2=e^4/(32^2\kappa)$, each term
$e^{-u_*A}m(\pm u_*/\ell)$ is at most $e^{e^4/(2048\kappa)}$. Hence
\begin{equation}\label{en:weighted-truncated-part}
\begin{aligned}
 \frac{\e[(\sum_i\widetilde F_i)^2e^{tW}]}{\ell^2\,\e e^{tW}}
 &\le 2A^2+8u_*^{-2}e^{e^4/(2048\kappa)}\\
 &=2e^8\kappa^2(D+1/2)^2e^{17\kappa/8}t^2
     +8\cdot32^2\kappa^2e^{17\kappa/16}e^{e^4/(2048\kappa)}\\
 &\le\kappa^2\left[2e^8(1+D)^2e^{17\kappa/8}t^2
            +8\cdot32^2 e^{e^4/2048}e^{17\kappa/16}\right].
\end{aligned}
\end{equation}

\emph{For the second term in \eqref{en:weighted-truncation-split}.}
With $R_i=|F_i-\chi_\ell(F_i)|$ we have
$|F_i-\widetilde F_i|\le R_i+\e R_i$, since $\e F_i=0$. Hence
\[
\begin{aligned}
 \frac{\e[(\sum_i(F_i-\widetilde F_i))^2 e^{tW}]}{\e e^{tW}}
 &\le 2\frac{\e[(\sum_iR_i)^2 e^{tW}]}{\e e^{tW}}
               +2\Big(\sum_i\e R_i\Big)^2\\
 &=2\sum_i\sum_{j\in\mathcal N_i}\frac{\e[R_iR_j e^{tW}]}{\e e^{tW}}\\
 &\quad+2\sum_i\sum_{j\notin\mathcal N_i}\frac{\e[R_iR_j e^{tW}]}{\e e^{tW}}
  +2\Big(\sum_i\e R_i\Big)^2.
\end{aligned}
\]
For the first sum, $2R_iR_j\le R_i^2+R_j^2$, symmetry of $\mathcal N_i$,
and \eqref{en:local-domination} give
\[
 \sum_i\sum_{j\in\mathcal N_i}\frac{\e[R_iR_j e^{tW}]}{\e e^{tW}}
 \le \kappa\sum_i\frac{\e[R_i^2 e^{tW}]}{\e e^{tW}}
 \le \kappa e^{2+17\kappa/32}\sum_i\e R_i^2.
\]
For $j\notin\mathcal N_i$, delete $\mathcal N_i$ and factor out $\e R_i$ by
(LD2). Applying \eqref{en:local-domination} at $j$ and
\eqref{en:single-deletion-ratio} at $\omega=1$ gives
\[
\begin{aligned}
 \e[R_iR_j e^{tW}]
 &\le e^{1+17\kappa/32}\,\e R_i\,
              \e[R_j e^{\sum_{k\notin\mathcal N_i}z_k(0)}]\\
 &\le e^{3+17\kappa/16}\,\e R_i\,\e R_j\,
              \e e^{\sum_{k\notin\mathcal N_i}z_k(0)}\\
 &\le e^{4+17\kappa/16}\,\e R_i\,\e R_j\,\e e^{tW}.
\end{aligned}
\]
For the resulting sums, $R_i\le |F_i|$ and $R_i\le F_i^2/\ell$ yield
\[
 \sum_i\e R_i^2\le\sum_i\e F_i^2=\ell^2,\qquad
 \Big(\sum_i\e R_i\Big)^2\le\left(\ell^{-1}\sum_i\e F_i^2\right)^2=\ell^2.
\]
Consequently,
\[
 \frac{\e[(\sum_i(F_i-\widetilde F_i))^2 e^{tW}]}{\ell^2\,\e e^{tW}}
 \le 2\{\kappa e^{2+17\kappa/32}+e^{4+17\kappa/16}+1\}
 \le 2(e^2+e^4+1)\kappa^2 e^{17\kappa/16}.
\]

Substituting this bound and \eqref{en:weighted-truncated-part} in
\eqref{en:weighted-truncation-split}, we obtain
\[
\begin{aligned}
 \frac{\e[F^2 e^{tW}]}{\ell^2\,\e e^{tW}}
 &\le 4e^8\kappa^2(1+D)^2 e^{17\kappa/8}t^2\\
 &\quad+\{16\cdot32^2e^{e^4/2048}+4(e^2+e^4+1)\}\kappa^2 e^{17\kappa/16}\\
 &\le C_5\kappa^2(1+D)^2e^{17\kappa/8}(1+t^2),
\end{aligned}
\]
where $\max\{4e^8,16\cdot32^2e^{e^4/2048}+4(e^2+e^4+1)\}<18\,000=C_5$.
This proves \eqref{en:weighted-second}.

For \eqref{en:weighted-delta} and \eqref{en:weighted-covariance},
$a=b=r\equiv1$ gives $W=Z_{\lambda,g}$. By \eqref{en:scale-comparison},
the two sums have centered summands
\[
 \Delta_g=\sum_i(X_i^2-\e X_i^2+\zeta_{g,i}),\qquad
 \sum_i X_iY_i-1=\sum_i\{X_iY_i-\e(X_iY_i)\}.
\]
Applying \eqref{en:weighted-second} to each sum and then
\eqref{en:moment-inputs} of Lemma~\ref{lm:s3-moments} gives
\[
\begin{aligned}
 \frac{\e[\Delta_g^2 e^{tZ_{\lambda,g}}]}{\e e^{tZ_{\lambda,g}}}
 &\le C_5\kappa^2(1+D)^2e^{17\kappa/8}(1+t^2)
             \sum_i\|X_i^2-\e X_i^2+\zeta_{g,i}\|_2^2\\
 &\le C_5\kappa^4(1+D)^2e^{17\kappa/8}L(1+t^2),\\[3pt]
 \frac{\e[(\sum_i X_iY_i-1)^2 e^{tZ_{\lambda,g}}]}{\e e^{tZ_{\lambda,g}}}
 &\le C_5\kappa^2(1+D)^2e^{17\kappa/8}(1+t^2)
             \sum_i\|X_iY_i-\e(X_iY_i)\|_2^2\\
 &\le C_5\kappa^4(1+D)^2e^{17\kappa/8}L(1+t^2),
\end{aligned}
\]
since both sums of squared norms are bounded by $\sum_iq_i^2\le\kappa^2 L$.

For \eqref{en:weighted-centered-kernels}, take $F_i=K_i(u)-\e K_i(u)$
in \eqref{en:weighted-second} and integrate. For $\nu=0,1$,
\[
\begin{aligned}
 &\frac{\e[e^{tZ_{\lambda,g}}\int |u|^\nu
                 \{\sum_i(K_i(u)-\e K_i(u))\}^2\,du]}{\e e^{tZ_{\lambda,g}}}\\
 &\quad\le C_5\kappa^2(1+D)^2e^{17\kappa/8}(1+t^2)
                 \sum_i\int |u|^\nu\va(K_i(u))\,du\\
 &\quad\le C_5\kappa^2(1+D)^2e^{17\kappa/8}(1+t^2)
                 \sum_i\e\frac{X_i^2|Y_i|^{\nu+1}}{\nu+1},
\end{aligned}
\]
since $\int |u|^\nu K_i(u)^2\,du
=X_i^2\int_{\min\{-Y_i,0\}}^{\max\{-Y_i,0\}}|u|^\nu\,du$.
For $\nu=0$ and $\nu=1$, respectively, $\|X_iY_i\|_2\le
\sum_{j\in\mathcal A_i}\|X_i\|_4\|X_j\|_4=q_i$ gives
\[
\begin{aligned}
 \sum_i\e[X_i^2|Y_i|]
 &\le\sum_i\|X_i\|_2\,\|X_iY_i\|_2
 \le D\Big(\sum_i q_i^2\Big)^{1/2}\le\kappa D\sqrt L,\\
 \tfrac12\sum_i\e[X_i^2Y_i^2]
 &\le\tfrac12\sum_iq_i^2\le\tfrac12\kappa^2L\le\kappa^2L.
\end{aligned}
\]
Substitution yields \eqref{en:weighted-centered-kernels}. For
$F_i=K_i^*(u)-\e K_i^*(u)$, the same integral bound follows from
$\va(K_i^*(u))\le\e K_i^*(u)^2\le\e K_i(u)^2$.
\end{proof}

\begin{lemma}\label{lm:s3-kernel-bounds}
Suppose $0<L\le1$ and \eqref{en:tilt-domain} holds. Write $Z=Z_{\lambda,g}$ and let
$C_5$ be the constant in Lemma~\ref{lm:s3-tilt-inputs}. There is an absolute constant $C_6$
such that, for every $0\le t\le17\lambda/16$,
\begin{equation}\label{en:kernel-estimates}
\begin{aligned}
 \e\!\left[e^{tZ}\int |u|\sum_i|K_i(u)|e^{tu_+}\,du\right]
 &\le C_6\kappa^2 D e^{17\kappa/16}\sqrt L\,\e e^{tZ},\\
 \e\!\left[e^{tZ}\int u^2\sum_i|K_i(u)|e^{tu_+}\,du\right]
 &\le C_6\kappa^3e^{17\kappa/16}L\,\e e^{tZ},\\
 \e\!\left[e^{tZ}\int |\widetilde K(u)|e^{tu_+}\,du\right]
 &\le C_6\kappa^2 D e^{17\kappa/16}\lambda\sqrt L\,\e e^{tZ},\\
 \e\!\left[e^{tZ}\int\sum_i|K_i(u)-K_i^*(u)|e^{tu_+}\,du\right]
 &\le C_6\kappa^3e^{17\kappa/16}\sqrt L\,\e e^{tZ},\\
 \e\!\left[e^{tZ}|Z-t|\int |u|\sum_i|K_i^*(u)|e^{tu_+}\,du\right]
 &\le C_6\kappa^3(1+D)^3e^{17\kappa/8}\sqrt L(1+t)\,\e e^{tZ}.
\end{aligned}
\end{equation}
In fact, one may take
$
 C_6=\max\left\{e^2+e^4,\ e^2(2+\sqrt{C_5})\right\}.
$
\end{lemma}

\begin{proof}
Fix $0\le t\le17\lambda/16$. For the first two integrals in \eqref{en:kernel-estimates},
$K_i(u)=X_i \mathbf{1}(Y_i,u)$ gives, on substituting $u=-sY_i$,
\begin{equation}\label{en:kernel-interval-parametrization}
\begin{aligned}
 &e^{tZ_{\lambda,g}}\int |u|^\nu |K_i(u)|e^{tu_+}\,du\\
 &\qquad= |X_i||Y_i|^{\nu+1}\int_0^1 s^\nu
       e^{tZ_{\lambda,g}+t(-sY_i)_+}\,ds\\
 &\qquad\le |X_i||Y_i|^{\nu+1}\int_0^1 s^\nu
       \bigl(e^{tZ_{\lambda,g}}+e^{t(Z_{\lambda,g}-sY_i)}\bigr)\,ds,
 \qquad \nu=0,1,2 .
\end{aligned}
\end{equation}
For the two expectations, take $W=Z_{\lambda,g}$ and $W=Z_{\lambda,g}-sY_i$.
The latter has $a(j)=1-s\ind_{\{j\in\mathcal A_i\}}$ and $b(j)=r(j)=1$
in \eqref{en:admissible-tilt}. For $G\ge0$ measurable with respect to
$\sigma(X_{\mathcal A_j})$, \eqref{en:local-domination} and \eqref{en:local-ratio}
in the proof of Lemma~\ref{lm:s3-tilt-inputs} give
\begin{equation}\label{en:kernel-local-weight-comparison}
\begin{aligned}
 \frac{\e[G e^{tZ_{\lambda,g}}]}{\e e^{tZ_{\lambda,g}}}
 &\le e^{2+17\kappa/32}\e G,\\
 \frac{\e[G e^{tW}]}{\e e^{tZ_{\lambda,g}}}
 &=\frac{\e[G e^{tW}]}{\e e^{tW}}\frac{\e e^{tW}}{\e e^{tZ_{\lambda,g}}}
 \le e^{2+17\kappa/32}\e G\,e^{2+17\kappa/32}
 =e^{4+17\kappa/16}\e G
\end{aligned}
\end{equation}
whenever the coefficients of $W$ differ from those of $Z_{\lambda,g}$ in at most
$\kappa$ indices and satisfy \eqref{en:admissible-tilt}. Here $|\mathcal A_i|\le\kappa$. With
$G=|X_i||Y_i|^{\nu+1}$, \eqref{en:kernel-interval-parametrization} gives
\begin{equation}\label{en:kernel-parametric-moment}
\begin{aligned}
 &\frac{\e[e^{tZ_{\lambda,g}}\int |u|^\nu\sum_i|K_i(u)|e^{tu_+}\,du]}
          {\e e^{tZ_{\lambda,g}}}\\
 &\quad\le\sum_i\int_0^1s^\nu
       (e^{2+17\kappa/32}+e^{4+17\kappa/16})\,\e[|X_i||Y_i|^{\nu+1}]\,ds\\
 &\quad\le\frac{e^2+e^4}{\nu+1}\,e^{17\kappa/16}
               \sum_i\e[|X_i||Y_i|^{\nu+1}].
\end{aligned}
\end{equation}
To bound the last sum, for $p=3,4$ the row and column bounds on $\mathcal A_i$ give
\[
 \sum_i\e|Y_i|^p
 \le \kappa^{p-1}\sum_i\sum_{j\in\mathcal A_i}\e|X_j|^p
 \le\kappa^p\sum_i\e|X_i|^p .
\]
Thus H\"older's inequality and \eqref{en:basic-moments} of Lemma~\ref{lm:s3-moments} give
\begin{equation}\label{en:kernel-raw-moments}
\begin{aligned}
 \sum_i\e[|X_i||Y_i|^2]
 &\le\Big(\sum_i\e|X_i|^3\Big)^{1/3}\Big(\sum_i\e|Y_i|^3\Big)^{2/3}
 \le\kappa^2\sum_i\e|X_i|^3\le\kappa^2D\sqrt L,\\
 \sum_i\e[|X_i||Y_i|^3]
 &\le\Big(\sum_i\e X_i^4\Big)^{1/4}\Big(\sum_i\e Y_i^4\Big)^{3/4}
 \le\kappa^3\sum_i\e X_i^4=\kappa^3L .
\end{aligned}
\end{equation}
Substituting in \eqref{en:kernel-parametric-moment}, for $\nu=1,2$, respectively, gives
\[
 \frac{\e[e^{tZ_{\lambda,g}}\int |u|^\nu\sum_i|K_i(u)|e^{tu_+}\,du]}
      {\e e^{tZ_{\lambda,g}}}
 \le
 \begin{cases}
 \dfrac{e^2+e^4}{2}\,e^{17\kappa/16}\kappa^2D\sqrt L,&\nu=1,\\[5pt]
 \dfrac{e^2+e^4}{3}\,e^{17\kappa/16}\kappa^3L,&\nu=2 .
 \end{cases}
\]

For the third integral, $\widetilde K_i(u)$ is the difference of the two kernels with endpoints
$-Y_i$ and $Z_{\lambda,g}^{(i)}-Z_{\lambda,g}$ from the proof of Lemma~\ref{lm:s3-stein-identity}.
At fraction $s\in[0,1]$ of this interval, $Z_{\lambda,g}+u
=(1-s)(Z_{\lambda,g}-Y_i)+sZ_{\lambda,g}^{(i)}$. Using this as $W$ gives
\[
\begin{aligned}
 &\frac{\e[e^{tZ_{\lambda,g}}\int |\widetilde K(u)|e^{tu_+}\,du]}{\e e^{tZ_{\lambda,g}}}
 \le\sum_i\frac{\e[e^{tZ_{\lambda,g}}\int |\widetilde K_i(u)|e^{tu_+}\,du]}
                    {\e e^{tZ_{\lambda,g}}}\\
 &\quad\le\sum_i\int_0^1
 \frac{\e[|X_i||Z_{\lambda,g}^{(i)}-Z_{\lambda,g}+Y_i|
               (e^{tZ_{\lambda,g}}+e^{tW})]}{\e e^{tZ_{\lambda,g}}}\,ds .
\end{aligned}
\]
For the interval length, the definition of $Z_{\lambda,g}^{(i)}$ gives
\[
\begin{aligned}
 &|Z_{\lambda,g}^{(i)}-Z_{\lambda,g}+Y_i|\\
 &\quad=\frac{\lambda}{2}\left|
       \sum_{j\in\mathcal A_i}(X_j^2-\e X_j^2)
       +\sum_{j:\,\mathcal A_j\cap\mathcal A_i\ne\varnothing}\zeta_{g,j}
       \right|\\
 &\quad\le\frac{\lambda}{2}\left(
       \sum_{j\in\mathcal A_i}|X_j^2-\e X_j^2+\zeta_{g,j}|
       +\sum_{\substack{j\notin\mathcal A_i\\\mathcal A_j\cap\mathcal A_i\ne\varnothing}}
       |\zeta_{g,j}|\right).
\end{aligned}
\]
The coefficients of $W$ in \eqref{en:admissible-tilt} are
\[
 a(j)=1-\ind_{\{j\in\mathcal A_i\}},\quad
 b(j)=1-s\ind_{\{j\in\mathcal A_i\}},\quad
 r(j)=1-s\ind_{\{\mathcal A_j\cap\mathcal A_i\ne\varnothing\}} .
\]
They agree with those of $Z_{\lambda,g}$ off $\mathcal N_i$, and $a(j)^2\le b(j)$.
For the two sums in the interval length, take
$G=X_j^2-\e X_j^2+\zeta_{g,j}$ or $G=\zeta_{g,j}$.
By \eqref{en:moment-inputs} of Lemma~\ref{lm:s3-moments} and the definition of $q_j$,
$\|X_j^2-\e X_j^2+\zeta_{g,j}\|_2\le q_j$ and
$\|\zeta_{g,j}\|_2\le\|r_j\|_2\le q_j$. Cauchy--Schwarz and
\eqref{en:kernel-local-weight-comparison} give
\[
\begin{aligned}
 &\frac{\e[|X_i G|(e^{tZ_{\lambda,g}}+e^{tW})]}{\e e^{tZ_{\lambda,g}}}\\
 &\quad\le
 \left(\frac{\e[X_i^2(e^{tZ_{\lambda,g}}+e^{tW})]}{\e e^{tZ_{\lambda,g}}}
       \frac{\e[G^2(e^{tZ_{\lambda,g}}+e^{tW})]}{\e e^{tZ_{\lambda,g}}}\right)^{1/2}
 \le(e^2+e^4)e^{17\kappa/16}\|X_i\|_2 q_j .
\end{aligned}
\]
Consequently,
\begin{equation}\label{en:kernel-displacement-moment}
\begin{aligned}
 \frac{\e[e^{tZ_{\lambda,g}}\int |\widetilde K(u)|e^{tu_+}\,du]}{\e e^{tZ_{\lambda,g}}}
 &\le \frac{e^2+e^4}{2}\,\lambda e^{17\kappa/16}
           \sum_i\|X_i\|_2\sum_{j\in\mathcal N_i}q_j\\
 &\le \frac{e^2+e^4}{2}\,\lambda e^{17\kappa/16}
           D\Big(\kappa\sum_i\sum_{j\in\mathcal N_i}q_j^2\Big)^{1/2}\\
 &\le \frac{e^2+e^4}{2}\,\lambda e^{17\kappa/16}\kappa^2 D\sqrt L ,
\end{aligned}
\end{equation}
where $|\{i:j\in\mathcal N_i\}|\le\kappa$ and $\sum_jq_j^2\le\kappa^2L$.

For the fourth integral, $|K_i-K_i^*|=|K_i|\ind_{\{M_i>L^{1/4}\}}$.
Using \eqref{en:kernel-interval-parametrization} with $\nu=0$ and
\eqref{en:kernel-local-weight-comparison} with $G=|X_iY_i|\ind_{\{M_i>L^{1/4}\}}$ gives
\[
\begin{aligned}
 &\frac{\e[e^{tZ_{\lambda,g}}\int\sum_i|K_i(u)-K_i^*(u)|e^{tu_+}\,du]}
          {\e e^{tZ_{\lambda,g}}}\\
 &\quad\le (e^2+e^4)e^{17\kappa/16}\sum_i\e[|X_iY_i|\ind_{\{M_i>L^{1/4}\}}]\\
 &\quad\le \frac{(e^2+e^4)e^{17\kappa/16}}{\sqrt L}\sum_i\e[|X_iY_i|M_i^2].
\end{aligned}
\]
For the last sum, the row and column bounds on $\mathcal A_i$ give
\[
\begin{aligned}
 \sum_i\e[|X_iY_i|M_i^2]
 &\le\sum_i\sum_{j,k\in\mathcal A_i}\e[|X_iX_j|X_k^2]\\
 &\le\tfrac14\sum_i\sum_{j,k\in\mathcal A_i}
             \e[X_i^4+X_j^4+2X_k^4]
 \le \kappa^2\sum_i\e X_i^4=\kappa^2 L .
\end{aligned}
\]
Substitution gives the fourth bound,
\[
\begin{aligned}
 \frac{\e[e^{tZ_{\lambda,g}}\int\sum_i|K_i(u)-K_i^*(u)|e^{tu_+}\,du]}
      {\e e^{tZ_{\lambda,g}}}
 &\le (e^2+e^4)e^{17\kappa/16}\kappa^2\sqrt L\\
 &\le (e^2+e^4)e^{17\kappa/16}\kappa^3\sqrt L .
\end{aligned}
\]

For the fifth integral, split $Z_{\lambda,g}-t$ for each $i$ as
\[
 \xi_j=X_j-\tfrac{\lambda}{2}(X_j^2-\e X_j^2+\zeta_{g,j}),\qquad
 Z_{\mathrm{out}}=\sum_{j\notin\mathcal N_i}\xi_j,\qquad
 Z_{\lambda,g}-t=(Z_{\mathrm{out}}-t)+\sum_{j\in\mathcal N_i}\xi_j .
\]
On the support of $K_i^*$, \eqref{en:tilt-domain} gives
$t u_+\le t|Y_i|\le t\kappa L^{1/4}\le(17/512)e^{-17\kappa/32}<\log 2$. Hence
\[
\begin{aligned}
 &\frac{\e[e^{tZ_{\lambda,g}}|Z_{\lambda,g}-t|
                 \int |u||K_i^*(u)|e^{tu_+}\,du]}{\e e^{tZ_{\lambda,g}}}\\
 &\quad\le
 \frac{\e\!\left[e^{tZ_{\lambda,g}}
 \left(|Z_{\mathrm{out}}-t|+\sum_{j\in\mathcal N_i}|\xi_j|\right)
 2|X_i|\ind_{\{M_i\le L^{1/4}\}}\int_0^1s|Y_i|^2\,ds\right]}{\e e^{tZ_{\lambda,g}}}\\
 &\quad=
 \frac{\e[|X_i|Y_i^2\ind_{\{M_i\le L^{1/4}\}}|Z_{\mathrm{out}}-t|e^{tZ_{\lambda,g}}]}
      {\e e^{tZ_{\lambda,g}}}\\
 &\qquad+\sum_{j\in\mathcal N_i}
 \frac{\e[|X_i|Y_i^2\ind_{\{M_i\le L^{1/4}\}}|\xi_j|e^{tZ_{\lambda,g}}]}
      {\e e^{tZ_{\lambda,g}}}.
\end{aligned}
\]
For the first term, \eqref{en:coordinate-upper} and \eqref{en:single-deletion-ratio}
in the proof of Lemma~\ref{lm:s3-tilt-inputs} give
\[
 e^{tZ_{\lambda,g}}\le e^{1+17\kappa/32}e^{tZ_{\mathrm{out}}},\qquad
 \frac{\e e^{tZ_{\mathrm{out}}}}{\e e^{tZ_{\lambda,g}}}
 \le(1+1/\kappa)^{|\mathcal N_i|}\le e .
\]
Since $\mathcal A_j\subseteq\mathcal B_i^c$ for $j\notin\mathcal N_i$,
\textup{(LD2)} makes $Z_{\mathrm{out}}$ independent of $X_{\mathcal A_i}$. Thus
\[
 \frac{\e[|X_i|Y_i^2\ind_{\{M_i\le L^{1/4}\}}|Z_{\mathrm{out}}-t|e^{tZ_{\lambda,g}}]}
      {\e e^{tZ_{\lambda,g}}}
 \le e^{2+17\kappa/32}\e[|X_i|Y_i^2]\,
       \frac{\e[|Z_{\mathrm{out}}-t|e^{tZ_{\mathrm{out}}}]}{\e e^{tZ_{\mathrm{out}}}}.
\]
For this ratio, use \eqref{en:weighted-second} of Lemma~\ref{lm:s3-tilt-inputs}
with $F=W=Z_{\mathrm{out}}$, $F_j=\xi_j\ind_{\{j\notin\mathcal N_i\}}$ and
$a(j)=b(j)=r(j)=\ind_{\{j\notin\mathcal N_i\}}$. By \eqref{en:moment-inputs}
of Lemma~\ref{lm:s3-moments} and \eqref{en:tilt-domain},
\[
 \|\xi_j\|_2\le\|X_j\|_2+\tfrac{\lambda}{2}q_j,\qquad
 \left(\sum_j\|\xi_j\|_2^2\right)^{1/2}
 \le D+\tfrac{\lambda}{2}\kappa\sqrt L\le D+\tfrac12 .
\]
It follows that
\begin{equation}\label{en:outside-second}
\begin{aligned}
 \frac{\e[Z_{\mathrm{out}}^2e^{tZ_{\mathrm{out}}}]}{\e e^{tZ_{\mathrm{out}}}}
 &\le C_5\kappa^2(1+D)^2e^{17\kappa/8}(1+t^2)(D+\tfrac12)^2,\\
 \frac{\e[|Z_{\mathrm{out}}-t|e^{tZ_{\mathrm{out}}}]}{\e e^{tZ_{\mathrm{out}}}}
 &\le \left(\frac{\e[Z_{\mathrm{out}}^2e^{tZ_{\mathrm{out}}}]}{\e e^{tZ_{\mathrm{out}}}}\right)^{1/2}+t\\
 &\le(1+\sqrt{C_5})\kappa(1+D)^2e^{17\kappa/16}(1+t).
\end{aligned}
\end{equation}
Summing the first term and inserting \eqref{en:outside-second} and \eqref{en:kernel-raw-moments} gives
\[
\begin{aligned}
 &\sum_i
 \frac{\e[|X_i|Y_i^2\ind_{\{M_i\le L^{1/4}\}}|Z_{\mathrm{out}}-t|e^{tZ_{\lambda,g}}]}
      {\e e^{tZ_{\lambda,g}}}\\
 &\quad\le e^2(1+\sqrt{C_5})\kappa(1+D)^2e^{51\kappa/32}(1+t)
                         \,\kappa^2D\sqrt L\\
 &\quad\le e^2(1+\sqrt{C_5})\kappa^3(1+D)^3e^{17\kappa/8}\sqrt L(1+t).
\end{aligned}
\]
For the second term, Cauchy--Schwarz and \eqref{en:kernel-local-weight-comparison}
apply to the squared factors on $\mathcal A_i$ and $\mathcal A_j$, respectively.
Since $|Y_i|\ind_{\{M_i\le L^{1/4}\}}\le\kappa L^{1/4}$ and $\|X_iY_i\|_2\le q_i$,
\[
\begin{aligned}
 &\sum_i\sum_{j\in\mathcal N_i}
 \frac{\e[|X_i|Y_i^2\ind_{\{M_i\le L^{1/4}\}}|\xi_j|e^{tZ_{\lambda,g}}]}
      {\e e^{tZ_{\lambda,g}}}\\
 &\quad\le e^{2+17\kappa/32}\sum_i
  \big\|\,|X_i|Y_i^2\ind_{\{M_i\le L^{1/4}\}}\big\|_2
               \sum_{j\in\mathcal N_i}\|\xi_j\|_2\\
 &\quad\le e^{2+17\kappa/32}\kappa L^{1/4}
        \Big(\sum_i q_i^2\Big)^{1/2}
        \left\{\sum_i\left[\sum_{j\in\mathcal N_i}
                    \bigl(\|X_j\|_2+\tfrac{\lambda}{2}q_j\bigr)\right]^2\right\}^{1/2}\\
 &\quad\le e^{2+17\kappa/32}\kappa L^{1/4}\cdot\kappa\sqrt L
                       \cdot\kappa(D+\tfrac12)
 \le e^2\kappa^3(1+D)^3e^{17\kappa/8}\sqrt L(1+t),
\end{aligned}
\]
by \eqref{en:local-l2-counts} in the proof of Lemma~\ref{lm:s3-tilt-inputs}
and $0<L\le1$. Adding the two contributions gives
\[
 \frac{\e[e^{tZ_{\lambda,g}}|Z_{\lambda,g}-t|
            \int |u|\sum_i|K_i^*(u)|e^{tu_+}\,du]}{\e e^{tZ_{\lambda,g}}}
 \le e^2(2+\sqrt{C_5})\kappa^3(1+D)^3e^{17\kappa/8}\sqrt L(1+t).
\]
The first four coefficients, including the one in \eqref{en:kernel-displacement-moment},
are at most $e^2+e^4$. Thus $C_6=\max\{e^2+e^4,e^2(2+\sqrt{C_5})\}$ gives
all five bounds in \eqref{en:kernel-estimates}.
\end{proof}

Lemma~\ref{lm:s3-mgf} bounds the exponential moment of the corrected sum over any subset $H\subseteq\mathcal J$ in terms of its variance.
Here $\zeta_{g,i}=g(r_i)-\e g(r_i)$, as defined in
\eqref{en:envelope-centered-quantities}.

\begin{lemma}\label{lm:s3-mgf}
Suppose $0<L\le1$ and \eqref{en:tilt-domain} holds. If
\begin{equation}\label{en:subset-mgf-smallness}
 (2e^4+4)(1+\lambda^3)\delta\le1,
\end{equation}
then the following bound holds for every $H\subseteq\JJ$, $0\le\gamma\le1$,
$0\le t\le17\lambda/16$ and $0\le s\le t$.
\begin{equation}\label{en:subset-gaussian}
 \begin{aligned}
 &\e\exp\!\left\{sS_H-\frac{s\lambda}{2}
                 \sum_{i\in H}(X_i^2-\e X_i^2+\gamma\zeta_{g,i})\right\}\\
 &\qquad\le 2\exp\!\left\{\frac{s^2}{2}\va\!\left(
           S_H-\frac{\lambda}{2}\sum_{i\in H}(X_i^2-\e X_i^2+\gamma\zeta_{g,i})
                                  \right)\right\}.
 \end{aligned}
\end{equation}
\end{lemma}

\begin{proof}
Fix $0\le t\le17\lambda/16$ and $0\le\gamma\le1$. For $H\subseteq\JJ$ write
\[
 \xi_i=X_i-\frac{\lambda}{2}(X_i^2-\e X_i^2+\gamma\zeta_{g,i}),\qquad
 W_H=\sum_{i\in H}\xi_i,\qquad h_H(s)=\e e^{sW_H}.
\]
By \eqref{en:coordinate-upper} in the proof of Lemma~\ref{lm:s3-tilt-inputs}, for $0\le s\le t$,
\[
 |W_H e^{sW_H}|\le |W_H|\exp\{|H|(17/32+1/(2\kappa))\},\qquad
 \e|W_H|\le\sum_{i\in H}\|\xi_i\|_2<\infty .
\]
Differentiation under the expectation gives
\[
\begin{aligned}
 h'_H(s)
 &=\e[W_H e^{sW_H}]=\sum_{i\in H}\e[\xi_i e^{sW_H}]\\
 &=\sum_{i\in H}\e\!\left[
       \xi_i e^{s(W_{H\setminus\mathcal A_i}+W_{H\cap\mathcal A_i})}\right]\\
 &=\sum_{i\in H}\e\!\left[
     X_i e^{s(W_H-S_{H\cap\mathcal A_i})}e^{sS_{H\cap\mathcal A_i}}\right]
       +\sum_{i\in H}\e[(\xi_i-X_i)e^{sW_H}].
\end{aligned}
\]
In the first sum, Taylor's formula with integral remainder gives
\[
\begin{aligned}
 &e^{s(W_H-S_{H\cap\mathcal A_i})}e^{sS_{H\cap\mathcal A_i}}\\
 &=e^{s(W_H-S_{H\cap\mathcal A_i})}
   \left\{1+sS_{H\cap\mathcal A_i}
      +s^2 S_{H\cap\mathcal A_i}^2\int_0^1(1-v)e^{vsS_{H\cap\mathcal A_i}}\,dv\right\}\\
 &=e^{s(W_H-S_{H\cap\mathcal A_i})}
   +sS_{H\cap\mathcal A_i}e^{s(W_H-S_{H\cap\mathcal A_i})}\\
 &\quad+s^2 S_{H\cap\mathcal A_i}^2\int_0^1(1-v)
           e^{s(W_H-(1-v)S_{H\cap\mathcal A_i})}\,dv .
\end{aligned}
\]
For the constant term in the $i$th summand, take the weight $W$ in \eqref{en:admissible-tilt} of Lemma~\ref{lm:s3-tilt-inputs}
with coefficients
\[
 a(j)=b(j)=\ind_{\{j\in H\setminus\mathcal A_i\}},\qquad
 r(j)=\gamma\ind_{\{j\in H,\,\mathcal A_j\cap\mathcal A_i=\varnothing\}}.
\]
Substitution gives
\begin{equation}\label{en:subset-deleted-weight}
 W=S_{H\setminus\mathcal A_i}
   -\frac{\lambda}{2}\sum_{j\in H\setminus\mathcal A_i}(X_j^2-\e X_j^2)
   -\frac{\lambda\gamma}{2}
      \sum_{\substack{j\in H\\\mathcal A_j\cap\mathcal A_i=\varnothing}}\zeta_{g,j}.
\end{equation}
Every summand is $\sigma(X_{\mathcal A_i^c})$-measurable, so \textup{(LD1)} yields
\[
 \e[X_i e^{sW}]=\e X_i\,\e e^{sW}=0,\qquad
 \e[X_i e^{s(W_H-S_{H\cap\mathcal A_i})}]
   =\e[X_i\{e^{s(W_H-S_{H\cap\mathcal A_i})}-e^{sW}\}].
\]
Substituting into $h'_H(s)$ gives $h'_H(s)=I_1+I_2$, where
\begin{equation}\label{en:subset-derivative-split}
\begin{aligned}
 I_1&=s\sum_{i\in H}\e[X_i S_{H\cap\mathcal A_i}
                          e^{s(W_H-S_{H\cap\mathcal A_i})}],\\
 I_2&=s^2\sum_{i\in H}\int_0^1(1-v)
      \e[X_i S_{H\cap\mathcal A_i}^2
                     e^{s(W_H-(1-v)S_{H\cap\mathcal A_i})}]\,dv\\
 &\quad+\sum_{i\in H}\e[X_i\{e^{s(W_H-S_{H\cap\mathcal A_i})}-e^{sW}\}]
       +\sum_{i\in H}\e[(\xi_i-X_i)e^{sW_H}].
\end{aligned}
\end{equation}

\emph{For $I_1$.} If $j\notin\mathcal N_i$, then
$\mathcal A_j\subseteq\mathcal B_j\subseteq\mathcal B_i^c$.
Thus $W_{H\setminus\mathcal N_i}$ is $\sigma(X_{\mathcal B_i^c})$-measurable.
Expanding about this deleted sum gives
\[
\begin{aligned}
 e^{s(W_H-S_{H\cap\mathcal A_i})}
 &=e^{sW_{H\setminus\mathcal N_i}}\!
   \left\{1+s(W_{H\cap\mathcal N_i}-S_{H\cap\mathcal A_i})
      \int_0^1 e^{vs(W_{H\cap\mathcal N_i}-S_{H\cap\mathcal A_i})}\,dv\right\}.
\end{aligned}
\]
Using \textup{(LD2)} in the constant term gives
\[
\begin{aligned}
 I_1
 &=s\sum_{i\in H}\e[X_i S_{H\cap\mathcal A_i}e^{sW_{H\setminus\mathcal N_i}}]\\
 &\quad+s\sum_{i\in H}\e\!\left[
       X_i S_{H\cap\mathcal A_i}
       \{e^{s(W_H-S_{H\cap\mathcal A_i})}-e^{sW_{H\setminus\mathcal N_i}}\}\right]\\
 &=s\sum_{i\in H}\e[X_i S_{H\cap\mathcal A_i}]\,h_{H\setminus\mathcal N_i}(s)\\
 &\quad+s^2\sum_{i\in H}\int_0^1
       \e\!\left[X_i S_{H\cap\mathcal A_i}(W_{H\cap\mathcal N_i}-S_{H\cap\mathcal A_i})
       e^{s[W_{H\setminus\mathcal N_i}+v(W_{H\cap\mathcal N_i}-S_{H\cap\mathcal A_i})]}
       \right]\,dv .
\end{aligned}
\]
In the first sum, Taylor's formula gives
\[
\begin{aligned}
 h_{H\setminus\mathcal N_i}(s)
 &=\e\!\left[e^{sW_H}e^{-sW_{H\cap\mathcal N_i}}\right]\\
 &=\e\!\left[e^{sW_H}\left\{1-sW_{H\cap\mathcal N_i}
             \int_0^1 e^{-vsW_{H\cap\mathcal N_i}}\,dv\right\}\right]\\
 &=h_H(s)-s\int_0^1\e[W_{H\cap\mathcal N_i}
                       e^{s(W_{H\setminus\mathcal N_i}+vW_{H\cap\mathcal N_i})}]\,dv .
\end{aligned}
\]
By \textup{(LD1)} and centering,
\[
\begin{aligned}
 \e[X_iS_{H\setminus\mathcal A_i}]&=\e X_i\,\e S_{H\setminus\mathcal A_i}=0,\\
 \sum_{i\in H}\e[X_i S_{H\cap\mathcal A_i}]
 &=\sum_{i\in H}\e[X_i(S_H-S_{H\setminus\mathcal A_i})]
 =\e S_H^2=\va(S_H).
\end{aligned}
\]
Consequently,
\[
\begin{aligned}
 &I_1-s\va(S_H)h_H(s)\\
 &=s^2\sum_{i\in H}\int_0^1
 \e\!\left[X_i S_{H\cap\mathcal A_i}
       (W_{H\cap\mathcal N_i}-S_{H\cap\mathcal A_i})
       e^{s[W_{H\setminus\mathcal N_i}+v(W_{H\cap\mathcal N_i}-S_{H\cap\mathcal A_i})]}
       \right]\,dv\\
 &\quad-s^2\sum_{i\in H}\e[X_i S_{H\cap\mathcal A_i}]
     \int_0^1\e[W_{H\cap\mathcal N_i}
                 e^{s(W_{H\setminus\mathcal N_i}+vW_{H\cap\mathcal N_i})}]\,dv .
\end{aligned}
\]

On $H\cap\mathcal N_i$, the triples $(a(j),b(j),r(j))$ for the two
integrals are $(v\ind_{\{j\notin\mathcal A_i\}},v,v\gamma)$ and
$(v,v,v\gamma)$, respectively. Both satisfy $a(j)^2\le b(j)$ and agree
with the deleted weight off $\mathcal N_i$. For either weight $e^{sW}$,
Cauchy--Schwarz, \eqref{en:local-domination} and \eqref{en:local-ratio}
in the proof of Lemma~\ref{lm:s3-tilt-inputs} give
\begin{equation}\label{en:subset-weighted-local-product}
\begin{aligned}
 \e[|F_iF_j|e^{sW}]
 &\le\{\e[F_i^2e^{sW}]\e[F_j^2e^{sW}]\}^{1/2}\\
 &\le e^{2+17\kappa/32}\|F_i\|_2\|F_j\|_2\,\e e^{sW}\\
 &\le e^{4+17\kappa/16}\|F_i\|_2\|F_j\|_2\,h_{H\setminus\mathcal N_i}(s)
\end{aligned}
\end{equation}
for $\sigma(X_{\mathcal A_i})$- and $\sigma(X_{\mathcal A_j})$-measurable
$F_i$ and $F_j$, respectively. For the factors in the first integral,
H\"older's inequality and \eqref{en:moment-inputs} of Lemma~\ref{lm:s3-moments} give
\[
\begin{aligned}
 \|X_i S_{H\cap\mathcal A_i}\|_2
 &\le \|X_i\|_4\sum_{j\in H\cap\mathcal A_i}\|X_j\|_4\le q_i,\\
 \|\xi_j-X_j\|_2
 &\le\tfrac{\lambda}{2}\bigl\{(1-\gamma)\|X_j^2-\e X_j^2\|_2
                  +\gamma\|X_j^2-\e X_j^2+\zeta_{g,j}\|_2\bigr\}
 \le\tfrac{\lambda}{2}q_j,\\
 W_{H\cap\mathcal N_i}-S_{H\cap\mathcal A_i}
 &=\sum_{j\in H\cap\mathcal N_i}
       (\xi_j-\ind_{\{j\in\mathcal A_i\}}X_j).
\end{aligned}
\]
Applying \eqref{en:subset-weighted-local-product} term by term in the two integrals, we obtain
\[
\begin{aligned}
 &|I_1-s\va(S_H)h_H(s)|\\
 &\quad\le s^2 e^{4+17\kappa/16}\sum_{i\in H}
        h_{H\setminus\mathcal N_i}(s)
        \sum_{j\in H\cap\mathcal N_i}
        \Bigl\{\|X_iS_{H\cap\mathcal A_i}\|_2\,
                 \|\xi_j-\ind_{\{j\in\mathcal A_i\}}X_j\|_2\\
 &\hspace{56mm}
                +|\e[X_i S_{H\cap\mathcal A_i}]|\,\|\xi_j\|_2\Bigr\}\\
 &\quad\le 2s^2e^{4+17\kappa/16}
       \max_{i\in H}h_{H\setminus\mathcal N_i}(s)
       \sum_i q_i\sum_{j\in\mathcal N_i}(\|X_j\|_2+\lambda q_j/2).
\end{aligned}
\]
Here $H\ne\varnothing$. Each row and each column of
$(\ind_{\{j\in\mathcal N_i\}})_{i,j}$ has at most $\kappa$ nonzero entries. Thus
\begin{equation}\label{en:subset-neighborhood-sum}
\begin{aligned}
 &\sum_i q_i\sum_{j\in\mathcal N_i}(\|X_j\|_2+\lambda q_j/2)\\
 &\quad\le\Big(\sum_i q_i^2\Big)^{1/2}
       \left\{\kappa\sum_i\sum_{j\in\mathcal N_i}
                         (\|X_j\|_2+\lambda q_j/2)^2\right\}^{1/2}\\
 &\quad\le\kappa\Big(\sum_i q_i^2\Big)^{1/2}
       \left\{D+\tfrac{\lambda}{2}\Big(\sum_j q_j^2\Big)^{1/2}\right\}
 \le\kappa^2(D+1/2)\sqrt L ,
\end{aligned}
\end{equation}
using $\sum_iq_i^2\le\kappa^2L$ from \eqref{en:moment-inputs} of
Lemma~\ref{lm:s3-moments} and $\lambda\kappa\sqrt L\le1$ from \eqref{en:tilt-domain}.
Consequently,
\begin{equation}\label{en:subset-derivative-first-term}
 |I_1-s\va(S_H)h_H(s)|
 \le 2e^{4+17\kappa/16}s^2\kappa^2(D+1/2)\sqrt L\,
             \max_{i\in H}h_{H\setminus\mathcal N_i}(s).
\end{equation}

\emph{For $I_2$.} In the first term of $I_2$ in \eqref{en:subset-derivative-split}, $(a(j),b(j),r(j))=(v,1,\gamma)$
on $H\cap\mathcal A_i$ and $|X_i|S_{H\cap\mathcal A_i}^2$ is
$\sigma(X_{\mathcal A_i})$-measurable. By \eqref{en:local-domination}
and \eqref{en:local-ratio} in the proof of Lemma~\ref{lm:s3-tilt-inputs},
\[
\begin{aligned}
 &s^2\sum_{i\in H}\int_0^1(1-v)
    \e[|X_i|S_{H\cap\mathcal A_i}^2 e^{s(W_H-(1-v)S_{H\cap\mathcal A_i})}]\,dv\\
 &\quad\le s^2e^{4+17\kappa/16}\sum_{i\in H}
    \e[|X_i|S_{H\cap\mathcal A_i}^2]\,h_{H\setminus\mathcal N_i}(s)
          \int_0^1(1-v)\,dv\\
 &\quad\le \tfrac{s^2}{2}e^{4+17\kappa/16}\kappa^2D\sqrt L\,
                       \max_{i\in H}h_{H\setminus\mathcal N_i}(s).
\end{aligned}
\]
Indeed, the row and column counts for $\mathcal A_i$ and
\eqref{en:basic-moments} of Lemma~\ref{lm:s3-moments} give
\[
\begin{aligned}
 \sum_{i\in H}\e[|X_i|S_{H\cap\mathcal A_i}^2]
 &\le \Big(\sum_i\e|X_i|^3\Big)^{1/3}
       \left\{\sum_i\e\Big(\sum_{j\in\mathcal A_i}|X_j|\Big)^3\right\}^{2/3}\\
 &\le \Big(\sum_i\e|X_i|^3\Big)^{1/3}
        \left\{\kappa^2\sum_i\sum_{j\in\mathcal A_i}\e|X_j|^3\right\}^{2/3}
\\&\le \kappa^2\sum_i\e|X_i|^3\le\kappa^2D\sqrt L .
\end{aligned}
\]

For the second term of $I_2$, use the deleted weight $W$ in \eqref{en:subset-deleted-weight}.
Then
\[
\begin{aligned}
 &W_H-S_{H\cap\mathcal A_i}-W\\
 &\quad=-\frac{\lambda}{2}
   \sum_{j\in H\cap\mathcal N_i}
   \left\{\ind_{\{j\in\mathcal A_i\}}(X_j^2-\e X_j^2)
      +\gamma\ind_{\{\mathcal A_j\cap\mathcal A_i\ne\varnothing\}}\zeta_{g,j}\right\},\\
 &\e[X_i\{e^{s(W_H-S_{H\cap\mathcal A_i})}-e^{sW}\}]\\
 &\quad=s\int_0^1\e\!\left[X_i(W_H-S_{H\cap\mathcal A_i}-W)
       e^{s[(1-v)W+v(W_H-S_{H\cap\mathcal A_i})]}\right]\,dv .
\end{aligned}
\]
For $j\in\mathcal A_i$ the $L^2$ norm of the summand in braces is
$2\|\xi_j-X_j\|_2/\lambda\le q_j$. For $j\notin\mathcal A_i$ it is
bounded by
\[
 \gamma\|\zeta_{g,j}\|_2\le\|r_j\|_2
 \le\|X_j\|_4\sum_{k\in\mathcal A_j\setminus\{j\}}\|X_k\|_4\le q_j .
\]
The interpolating weight agrees with the deleted weight
$e^{sW_{H\setminus\mathcal N_i}}$ off $\mathcal N_i$. Its coefficient
pair $(a,b)$ on $H\cap\mathcal A_i$ is $(0,v)$ and elsewhere in $H$ it is
$(1,1)$. Applying \eqref{en:subset-weighted-local-product} gives
\[
\begin{aligned}
 &\left|\sum_{i\in H}\e[X_i\{e^{s(W_H-S_{H\cap\mathcal A_i})}-e^{sW}\}]\right|\\
 &\quad\le \tfrac{s\lambda}{2}e^{4+17\kappa/16}\max_{i\in H}h_{H\setminus\mathcal N_i}(s)
           \sum_i\|X_i\|_2\sum_{j\in\mathcal N_i}q_j\\
 &\quad\le \tfrac{s\lambda}{2}e^{4+17\kappa/16}\max_{i\in H}h_{H\setminus\mathcal N_i}(s)
           \,D\left\{\kappa\sum_i\sum_{j\in\mathcal N_i}q_j^2\right\}^{1/2}\\
 &\quad\le \tfrac{s\lambda}{2}e^{4+17\kappa/16}\kappa^2D\sqrt L\,
                \max_{i\in H}h_{H\setminus\mathcal N_i}(s).
\end{aligned}
\]

For the last term, \textup{(LD2)} and $\e(\xi_i-X_i)=0$ give
\[
 \e[(\xi_i-X_i)e^{sW_{H\setminus\mathcal N_i}}]
   =\e(\xi_i-X_i)\,h_{H\setminus\mathcal N_i}(s)=0 .
\]
Subtract this zero term before expanding the exponential. We obtain
\[
\begin{aligned}
 &\sum_{i\in H}\e[(\xi_i-X_i)e^{sW_H}]\\
 &\quad=\sum_{i\in H}\e[(\xi_i-X_i)\{e^{sW_H}-e^{sW_{H\setminus\mathcal N_i}}\}]\\
 &\quad=s\sum_{i\in H}\sum_{j\in H\cap\mathcal N_i}\int_0^1
     \e[(\xi_i-X_i)\xi_j e^{s(W_{H\setminus\mathcal N_i}+vW_{H\cap\mathcal N_i})}]\,dv ,
\end{aligned}
\]
and hence, by \eqref{en:subset-weighted-local-product} and
\eqref{en:subset-neighborhood-sum},
\[
\begin{aligned}
 &\left|\sum_{i\in H}\e[(\xi_i-X_i)e^{sW_H}]\right|\\
 &\quad\le se^{4+17\kappa/16}\max_{i\in H}h_{H\setminus\mathcal N_i}(s)
     \sum_{i\in H}\|\xi_i-X_i\|_2\sum_{j\in H\cap\mathcal N_i}\|\xi_j\|_2\\
 &\quad\le\tfrac{s\lambda}{2}e^{4+17\kappa/16}\max_{i\in H}h_{H\setminus\mathcal N_i}(s)
     \sum_iq_i\sum_{j\in\mathcal N_i}(\|X_j\|_2+\lambda q_j/2)\\
 &\quad\le\tfrac{s\lambda}{2}e^{4+17\kappa/16}\kappa^2(D+1/2)\sqrt L\,
                 \max_{i\in H}h_{H\setminus\mathcal N_i}(s).
\end{aligned}
\]
Adding the three bounds gives
\[
 |I_2|\le e^{4+17\kappa/16}\kappa^2\sqrt L
 \left\{\tfrac D2s^2+\tfrac D2\lambda s+\tfrac{D+1/2}{2}\lambda s\right\}
 \max_{i\in H}h_{H\setminus\mathcal N_i}(s).
\]

Adding this bound to \eqref{en:subset-derivative-first-term} and using
\eqref{en:subset-derivative-split} gives, for $H\ne\varnothing$,
\begin{equation}\label{en:subset-derivative-remainder}
\begin{aligned}
 &|h'_H(s)-s\va(S_H)h_H(s)|\\
 &\le |I_1-s\va(S_H)h_H(s)|+|I_2|\\
 &\le e^{4+17\kappa/16}\kappa^2\sqrt L\,\max_{i\in H}h_{H\setminus\mathcal N_i}(s)\\
 &\qquad{}\times\left\{
   \big[2(D+1/2)+D/2\big]s^2+
   \big[D/2+(D+1/2)/2\big]\lambda s\right\}\\
 &= e^{4+17\kappa/16}\kappa^2\sqrt L\,
    \big\{(5D/2+1)s^2+(D+1/4)\lambda s\big\}
    \max_{i\in H}h_{H\setminus\mathcal N_i}(s).
\end{aligned}
\end{equation}
Write $\sigma_H^2=\va(W_H)$. Multiplying by the integrating factor gives
\begin{equation}\label{en:subset-integrating-factor}
\begin{aligned}
 \frac{d}{ds}\big\{e^{-s^2\sigma_H^2/2}h_H(s)\big\}
 &=e^{-s^2\sigma_H^2/2}\big\{h'_H(s)-s\sigma_H^2h_H(s)\big\}\\
 &=e^{-s^2\sigma_H^2/2}\big\{h'_H(s)-s\va(S_H)h_H(s)\big\}\\
 &\quad+s\{\va(S_H)-\sigma_H^2\}\,e^{-s^2\sigma_H^2/2}h_H(s).
\end{aligned}
\end{equation}

For the first term we compare the variances before and after deleting
$\mathcal N_i$. By \textup{(LD2)}, $\e(\xi_j\xi_k)=0$ when $k\notin\mathcal N_j$.
Also $q_j\le\kappa\sqrt L$ and $\lambda\kappa L^{1/4}\le1/32$ by
\eqref{en:moment-inputs} and \eqref{en:tilt-domain}, so
\[
 \|\xi_j\|_2\le\|X_j\|_2+\frac{\lambda q_j}{2}
 \le L^{1/4}\big(1+\lambda\kappa L^{1/4}/2\big)
 \le \frac{65}{64}L^{1/4}.
\]
It follows from $W_H=W_{H\setminus\mathcal N_i}+W_{H\cap\mathcal N_i}$ that
\[
\begin{aligned}
 &\sigma_{H\setminus\mathcal N_i}^2-\sigma_H^2\\
 &=-\va(W_{H\cap\mathcal N_i})
             -2\e[W_{H\cap\mathcal N_i}W_{H\setminus\mathcal N_i}]\\
 &=-\va(W_{H\cap\mathcal N_i})
             -2\sum_{j\in H\cap\mathcal N_i}
                \sum_{k\in(H\setminus\mathcal N_i)\cap\mathcal N_j}\e(\xi_j\xi_k)\\
 &\le 2\sum_{j\in H\cap\mathcal N_i}
                \sum_{k\in(H\setminus\mathcal N_i)\cap\mathcal N_j}
                      \|\xi_j\|_2\|\xi_k\|_2
 \le 2\kappa^2(65/64)^2\sqrt L\le3\kappa^2\sqrt L .
\end{aligned}
\]
Since $s\le17\lambda/16$, this yields
\[
 \tfrac{s^2}{2}(\sigma_{H\setminus\mathcal N_i}^2-\sigma_H^2)
 \le \tfrac32(17/16)^2(\lambda\kappa L^{1/4})^2
 \le \tfrac32(17/16)^2\,32^{-2}\le\tfrac1{16}.
\]
Consequently
\begin{equation}\label{en:subset-normalized-deletion}
\begin{aligned}
 e^{-s^2\sigma_H^2/2}h_{H\setminus\mathcal N_i}(s)
 &= e^{(s^2/2)(\sigma_{H\setminus\mathcal N_i}^2-\sigma_H^2)}
       e^{-s^2\sigma_{H\setminus\mathcal N_i}^2/2}
       h_{H\setminus\mathcal N_i}(s)\\
 &\le e^{1/16}\sup_{\substack{H'\subseteq\JJ\\0\le v\le t}}
              e^{-v^2\sigma_{H'}^2/2}h_{H'}(v).
\end{aligned}
\end{equation}

For the second term of \eqref{en:subset-integrating-factor}, use \textup{(LD1)}
for $S_H$ and the variance bound \eqref{en:local-centered-sum-variance} in the proof
of Lemma~\ref{lm:s3-moments} for $W_H-S_H$. This gives
\[
\begin{aligned}
 \va(S_H)&=\sum_{j\in H}\sum_{k\in H\cap\mathcal A_j}\e(X_jX_k)
   \le\kappa\sum_{j\in H}\e X_j^2\le\kappa D^2,\\
 \va(W_H-S_H)
 &=\sum_{j\in H}\sum_{k\in H\cap\mathcal N_j}
                         \e[(\xi_j-X_j)(\xi_k-X_k)]\\
 &\le\kappa\sum_{j\in H}\|\xi_j-X_j\|_2^2
   \le\tfrac{\lambda^2}{4}\kappa\sum_{j\in H}q_j^2
   \le\tfrac{\lambda^2}{4}\kappa^3L .
\end{aligned}
\]
Thus, using $\lambda\kappa\sqrt L\le1$,
\begin{equation}\label{en:subset-variance-comparison}
\begin{aligned}
 |\sigma_H^2-\va(S_H)|
 &=\big|2\e[S_H(W_H-S_H)]+\va(W_H-S_H)\big|\\
 &\le 2\sqrt{\va(S_H)\va(W_H-S_H)}+\va(W_H-S_H)\\
 &\le\lambda\kappa^2D\sqrt L+\tfrac{\lambda^2}{4}\kappa^3L
 \le\lambda\kappa^2(D+1/4)\sqrt L .
\end{aligned}
\end{equation}
By $D^2\le\sqrt{|\JJ|L}$ and $D+1/4\le5D/2+1\le2(1+D^2)$,
\eqref{en:theta} with $B=1$ gives
\begin{equation}\label{en:subset-delta-coefficients}
\begin{aligned}
 e^{1/16+17\kappa/16}\kappa^2(5D/2+1)\sqrt L
 &\le 2e^{1/16+17\kappa/16}\kappa^2(1+D^2)\sqrt L\\
 &\le 2e^{1/16-31\kappa/16}\delta\le\tfrac12\delta,\\
 \kappa^2(D+1/4)\sqrt L&\le\kappa^2(1+D^2)\sqrt L\le\delta .
\end{aligned}
\end{equation}
Substituting \eqref{en:subset-derivative-remainder}, \eqref{en:subset-normalized-deletion}
and \eqref{en:subset-variance-comparison} into \eqref{en:subset-integrating-factor},
and bounding the coefficients by \eqref{en:subset-delta-coefficients}, gives
\[
 \frac{d}{ds}\big\{e^{-s^2\sigma_H^2/2}h_H(s)\big\}
 \le \delta\big\{\tfrac12e^4(s^2+\lambda s)+\lambda s\big\}
       \sup_{\substack{H'\subseteq\JJ\\0\le v\le t}}
               e^{-v^2\sigma_{H'}^2/2}h_{H'}(v).
\]
This holds also for $H=\varnothing$, since $h_{\varnothing}(s)=1$
and $\sigma_{\varnothing}^2=0$. The supremum is finite by
\eqref{en:coordinate-upper} in the proof of Lemma~\ref{lm:s3-tilt-inputs}. For $0<\varepsilon<1$ choose $H,s$ such that
\[
 \sup_{\substack{H'\subseteq\JJ\\0\le v\le t}}
       e^{-v^2\sigma_{H'}^2/2}h_{H'}(v)-\varepsilon
 \le e^{-s^2\sigma_H^2/2}h_H(s).
\]
Integrating from $0$ to $s$, using $h_H(0)=1$, gives
\[
\begin{aligned}
 e^{-s^2\sigma_H^2/2}h_H(s)
 &=1+\int_0^s\frac{d}{dv}\big\{e^{-v^2\sigma_H^2/2}h_H(v)\big\}\,dv\\
 &\le 1+\delta\int_0^s\big\{\tfrac12e^4(v^2+\lambda v)+\lambda v\big\}\,dv
                \sup_{\substack{H'\subseteq\JJ\\0\le v\le t}}
                       e^{-v^2\sigma_{H'}^2/2}h_{H'}(v)\\
 &=1+\delta\left\{\tfrac12 e^4
          \Big(\tfrac{s^3}{3}+\tfrac{\lambda s^2}{2}\Big)
                        +\tfrac{\lambda s^2}{2}\right\}
                \sup_{\substack{H'\subseteq\JJ\\0\le v\le t}}
                       e^{-v^2\sigma_{H'}^2/2}h_{H'}(v).
\end{aligned}
\]
Since $s\le17\lambda/16$ and $(17/16)^2\le(17/16)^3<4/3$,
condition \eqref{en:subset-mgf-smallness} gives
\[
\begin{aligned}
 \delta\left\{\tfrac12 e^4
          \Big(\tfrac{s^3}{3}+\tfrac{\lambda s^2}{2}\Big)
                        +\tfrac{\lambda s^2}{2}\right\}
 &\le \delta\lambda^3\left\{\tfrac12e^4
                    \Big(\tfrac49+\tfrac23\Big)+\tfrac23\right\}\\
 &=\delta\lambda^3(5e^4/9+2/3)
 \le\tfrac12(2e^4+4)(1+\lambda^3)\delta\le\tfrac12 .
\end{aligned}
\]
Combining the last three displays yields
\[
\begin{aligned}
 &\sup_{\substack{H'\subseteq\JJ\\0\le v\le t}}
       e^{-v^2\sigma_{H'}^2/2}h_{H'}(v)-\varepsilon
 \le 1+\tfrac12\sup_{\substack{H'\subseteq\JJ\\0\le v\le t}}
       e^{-v^2\sigma_{H'}^2/2}h_{H'}(v),\\
 &\sup_{\substack{H'\subseteq\JJ\\0\le v\le t}}
       e^{-v^2\sigma_{H'}^2/2}h_{H'}(v)\le 2(1+\varepsilon) .
\end{aligned}
\]
Since $\varepsilon\in(0,1)$ is arbitrary, letting $\varepsilon\downarrow0$ yields \eqref{en:subset-gaussian}.
\end{proof}

Before proving the moderate deviation bound for $Z_{x,g}$ in
Lemma~\ref{lm:s3-direct-original}, we derive bounds for the Stein solution of
the piecewise-linear smoothing functions used in the recursion for $x\ge1$.
Let $N\sim N(0,1)$, $\phi(w)=(2\pi)^{-1/2}e^{-w^2/2}$,
$\Phi(w)=\int_{-\infty}^w\phi(u)\,du$, $\overline\Phi(w)=1-\Phi(w)$,
and $Nh=\e h(N)$. For $z\in\mathbb R$ and $\varepsilon>0$, define
\[
 h_{z,\varepsilon}(w)=
 \begin{cases}
  1,& w\le z,\\
  0,& w>z+\varepsilon,\\
  1+(z-w)/\varepsilon,& z<w\le z+\varepsilon .
 \end{cases}
\]
For a bounded measurable function $h$ on $\mathbb R$, consider the Stein equation
\begin{equation}\label{en:smoothed-stein-equation}
 f'(w)-wf(w)=h(w)-Nh .
\end{equation}
Lemma~\ref{lm:s3-stein-solution-bounds} collects the bounds needed for its
bounded solution $f$ and for $F(w)=wf(w)$ when
$h\in\{h_{z,\varepsilon},h_{z-\varepsilon,\varepsilon}\}$.

\begin{lemma}\label{lm:s3-stein-solution-bounds}
Let $z\in\mathbb R$ and $\varepsilon>0$. For either choice
$h\in\{h_{z,\varepsilon},h_{z-\varepsilon,\varepsilon}\}$, let $f$ be the
bounded solution of \eqref{en:smoothed-stein-equation}, and set $F(w)=wf(w)$.
Then, for every $w\in\mathbb R$,
\begin{equation}\label{en:stein-elementary-bounds}
 |f(w)|\le1,\qquad |f'(w)|\le1,\qquad |F'(w)|\le1+|w|.
\end{equation}
Moreover, there is an absolute constant $C_7>0$ such that, for every $t\ge0$
satisfying $t\le\max(z,0)$ and $(1+t)\varepsilon\le1/8$, and every
$w\in\mathbb R$,
\begin{equation}\label{en:uniform-stein-envelope}
\begin{aligned}
 |f(w)| &\le \frac{C_7e^{-t^2/2}}{1+t}
   \left\{1+e^{tw-t^2/2}+\int_0^t e^{sw-s^2/2}\,ds\right\},\\
 |f'(w)| &\le \frac{C_7e^{-t^2/2}}{1+t}
   \left\{1+(1+t)e^{tw-t^2/2}+\int_0^t(1+s)e^{sw-s^2/2}\,ds\right\},\\
 |F'(w)| &\le \frac{C_7e^{-t^2/2}}{1+t}
   \left\{1+|w|+(1+t)^2e^{tw-t^2/2}+\int_0^t(1+s)^2e^{sw-s^2/2}\,ds\right\}.
\end{aligned}
\end{equation}
\end{lemma}
\begin{proof}
We first consider $h=h_{z,\varepsilon}$ for arbitrary $z\in\mathbb R$ and
$\varepsilon>0$. Set
\[
 v(s)=\int_0^s u\,\phi(z+\varepsilon-\varepsilon u)\,du.
\]
Then
\begin{equation}\label{en:stein-solution-integrals}
\begin{aligned}
 Nh&=\Phi(z)+\int_z^{z+\varepsilon}
                  \left(1+\frac{z-u}{\varepsilon}\right)\phi(u)\,du
     =\Phi(z)+\varepsilon v(1),\\
 \phi(w) f(w)&=\int_{-\infty}^w(h(u)-Nh)\phi(u)\,du
             =\int_w^\infty(Nh-h(u))\phi(u)\,du ,
\end{aligned}
\end{equation}
and hence
\begin{equation}\label{en:stein-solution-branches}
 f(w)=
 \begin{cases}
 \dfrac{\Phi(w)}{\phi(w)}(1-Nh),&w\le z,\\[5pt]
 \dfrac{\overline\Phi(w)}{\phi(w)}Nh
   -\dfrac{\varepsilon}{\phi(w)}v\!\left(\dfrac{z+\varepsilon-w}{\varepsilon}\right),
       &z<w\le z+\varepsilon,\\[6pt]
 \dfrac{\overline\Phi(w)}{\phi(w)}Nh,&w>z+\varepsilon.
 \end{cases}
\end{equation}
Since $F'(w)=f(w)+wf'(w)=(1+w^2)f(w)+w(h(w)-Nh)$, we obtain
\[
 F'(w)=
 \begin{cases}
 \left\{(1+w^2)\dfrac{\Phi(w)}{\phi(w)}+w\right\}(1-Nh),&w\le z,\\[5pt]
 \begin{aligned}
 &\left\{(1+w^2)\dfrac{\overline\Phi(w)}{\phi(w)}-w\right\}Nh\\
 &\quad-\dfrac{\varepsilon(1+w^2)}{\phi(w)}
         v\!\left(\dfrac{z+\varepsilon-w}{\varepsilon}\right)
             +\dfrac{w(z+\varepsilon-w)}{\varepsilon},
 \end{aligned}& z<w\le z+\varepsilon,\\[5pt]
 \left\{(1+w^2)\dfrac{\overline\Phi(w)}{\phi(w)}-w\right\}Nh,
      &w>z+\varepsilon.
 \end{cases}
\]
Averaging the indicator solutions gives
\[
\begin{aligned}
 h(w)&=\varepsilon^{-1}\int_z^{z+\varepsilon}\ind_{\{w\le u\}}\,du,\\
 0\le f(w)&=\varepsilon^{-1}\int_z^{z+\varepsilon}
            \frac{\Phi(\min\{w,u\})\,\overline\Phi(\max\{w,u\})}{\phi(w)}\,du\le1.
\end{aligned}
\]
The normal tail bounds for the indicator solutions give $|f'(w)|\le1$.
Differentiating the first branch of $f$ for $w\le z$ and using
$1-Nh\le\overline\Phi(z)$ together with $|f'(w)|\le1$ for $w>z$ yields
\[
 |f'(w)|\le
 \begin{cases}
  \overline\Phi(z),&w<0,\ w\le z,\\
  \bigl\{1+w\Phi(w)/\phi(w)\bigr\}\overline\Phi(z),&0\le w\le z,\\
  1,&w>z .
 \end{cases}
\]
From $|f(w)|\le1$ and $|f'(w)|\le1$, we also have
$|F'(w)|\le |f(w)|+|w|\,|f'(w)|\le1+|w|$, which proves
\eqref{en:stein-elementary-bounds} for $h=h_{z,\varepsilon}$. Since
$z\in\mathbb R$ is arbitrary, \eqref{en:stein-elementary-bounds},
\eqref{en:stein-solution-integrals} and \eqref{en:stein-solution-branches}
also hold for $h=h_{z-\varepsilon,\varepsilon}$ with $z$ replaced by
$z-\varepsilon$.

We now prove \eqref{en:uniform-stein-envelope} for either choice
$h\in\{h_{z,\varepsilon},h_{z-\varepsilon,\varepsilon}\}$ and any $t\ge0$
satisfying $t\le\max(z,0)$ and $(1+t)\varepsilon\le1/8$. For $0\le t\le1$,
\eqref{en:stein-elementary-bounds} gives
\begin{equation}\label{en:stein-bound-small-t}
 \max\!\left\{|f(w)|,\,|f'(w)|,\,\frac{|F'(w)|}{1+|w|}\right\}
 \le1\le2e^{1/2}\frac{e^{-t^2/2}}{1+t}.
\end{equation}

Assume now that $t>1$. Since $t\le\max(z,0)$ and $t>1$, we have $t\le z$.
Moreover, $(1+t)\varepsilon\le1/8$ gives $\varepsilon\le1/16$ and
$t-\varepsilon>0$. By \eqref{en:stein-solution-integrals} applied at $z$ or
$z-\varepsilon$,
\[
 1-Nh\le\overline\Phi(z-\varepsilon)\le\overline\Phi(t-\varepsilon)
 \le C\frac{e^{-t^2/2+t\varepsilon}}{1+t-\varepsilon}
 \le C\frac{e^{-t^2/2}}{1+t}.
\]
We treat three ranges of $w$.

For $w\le0$, since $0<t-\varepsilon\le z-\varepsilon$, we have $h(u)=1$ for all
$u\le w$ and $f(w)=(1-Nh)\Phi(w)/\phi(w)$ by \eqref{en:stein-solution-branches}.
Since $\Phi(w)/\phi(w)=\int_0^\infty e^{ws-s^2/2}\,ds$,
$(1+|w|s)e^{ws}\le1$ for $s\ge0$, and $1-Nh\le Ce^{-t^2/2}/(1+t)$,
differentiation gives
\begin{equation}\label{en:stein-bound-negative-w}
 \begin{aligned}
 |f(w)|&\le(1-Nh)\int_0^\infty e^{-s^2/2}\,ds
        \le\frac{Ce^{-t^2/2}}{1+t},\\
 |f'(w)|&\le(1-Nh)\int_0^\infty s e^{-s^2/2}\,ds
         \le\frac{Ce^{-t^2/2}}{1+t},\\
 |F'(w)|&\le(1-Nh)\int_0^\infty(1+|w|s)e^{ws-s^2/2}\,ds\\
        &\le(1-Nh)\int_0^\infty e^{-s^2/2}\,ds
         \le\frac{Ce^{-t^2/2}}{1+t}.
 \end{aligned}
\end{equation}

For $0<w\le t-\varepsilon\le z-\varepsilon$, we have
$f(w)=(1-Nh)\Phi(w)/\phi(w)$, $f'(w)=wf(w)+1-Nh$, and $F'(w)=f(w)+wf'(w)$.
Hence
\[
 \max\left\{|f(w)|,\frac{|f'(w)|}{1+w},\frac{|F'(w)|}{(1+w)^2}\right\}
 \le C(1-Nh)e^{w^2/2}.
\]
Since $0<w\le t$ and $t>1$,
\[
 \big|[0,t]\cap[w-\tfrac12,w+\tfrac12]\big|
 =\min\{w,\tfrac12\}+\min\{t-w,\tfrac12\}\ge\tfrac12.
\]
On this interval $1+s\ge(1+w)/2$, so
\[
\begin{aligned}
 \int_0^t e^{sw-s^2/2}\,ds
 &=e^{w^2/2}\int_0^t e^{-(s-w)^2/2}\,ds
 \ge \tfrac12 e^{-1/8}e^{w^2/2},\\
 \int_0^t(1+s)e^{sw-s^2/2}\,ds
 &=e^{w^2/2}\int_0^t(1+s)e^{-(s-w)^2/2}\,ds
 \ge \tfrac14 e^{-1/8}(1+w)e^{w^2/2},\\
 \int_0^t(1+s)^2e^{sw-s^2/2}\,ds
 &=e^{w^2/2}\int_0^t(1+s)^2e^{-(s-w)^2/2}\,ds
 \ge \tfrac18 e^{-1/8}(1+w)^2e^{w^2/2}.
\end{aligned}
\]
Combining these lower bounds with $1-Nh\le Ce^{-t^2/2}/(1+t)$ yields
\begin{equation}\label{en:stein-bound-middle-w}
\begin{aligned}
 |f(w)|&\le\frac{Ce^{-t^2/2}}{1+t}\int_0^t e^{sw-s^2/2}\,ds,\\
 |f'(w)|&\le\frac{Ce^{-t^2/2}}{1+t}\int_0^t(1+s)e^{sw-s^2/2}\,ds,\\
 |F'(w)|&\le\frac{Ce^{-t^2/2}}{1+t}\int_0^t(1+s)^2e^{sw-s^2/2}\,ds .
\end{aligned}
\end{equation}

For $w>t-\varepsilon>0$, since $1+t-\varepsilon\ge\frac78(1+t)$, the second
integral in \eqref{en:stein-solution-integrals} and
\eqref{en:stein-elementary-bounds} give
\[
 0\le f(w)\le\frac{\overline\Phi(w)}{\phi(w)}
 \le \frac{C}{1+w}\le\frac{C}{1+t-\varepsilon}\le\frac{C}{1+t},
 \qquad |f'(w)|\le1,\qquad |F'(w)|\le1+w .
\]
Since $e^{t(w-t)}\ge e^{-t\varepsilon}\ge e^{-1/8}$,
$e^{t(w-t)}=e^{-t^2/2}e^{tw-t^2/2}$, and, using $t>1$,
\[
 \frac{1+w}{1+t}\le e^{(w-t)_+/(1+t)}
 \le e^{t(w-t)_+}\le e^{1/8}e^{t(w-t)},
\]
these three bounds give
\begin{equation}\label{en:stein-bound-large-w}
\begin{aligned}
 |f(w)| &\le \frac{C}{1+t}e^{t(w-t)}
         =\frac{Ce^{-t^2/2}}{1+t}\,e^{tw-t^2/2},\\
 |f'(w)| &\le e^{1/8}e^{t(w-t)}
          =\frac{e^{1/8}e^{-t^2/2}}{1+t}\,(1+t)e^{tw-t^2/2},\\
 |F'(w)| &\le e^{1/8}(1+t)e^{t(w-t)}
          =\frac{e^{1/8}e^{-t^2/2}}{1+t}\,(1+t)^2e^{tw-t^2/2}.
\end{aligned}
\end{equation}
Taking $C_7>0$ to be the maximum of the absolute coefficients on the right-hand
sides of \eqref{en:stein-bound-small-t}, \eqref{en:stein-bound-negative-w},
\eqref{en:stein-bound-middle-w} and \eqref{en:stein-bound-large-w} proves
\eqref{en:uniform-stein-envelope}.
\end{proof}

Recall from \eqref{en:linearized-tail-thresholds} in the proof of Proposition~\ref{lm:s3-fixed-cmd} that
\[
 z_+=x(1+\mu_g/2),\qquad z_-=z_+-x\delta/5 .
\]
We now establish a Cram\'er-type moderate deviation bound for $Z_{x,g}$.

\begin{lemma}\label{lm:s3-direct-original}
There is an absolute constant $C_8>0$ such that, for every $x>0$ satisfying
$(1+x^3)\delta\le1/C_8$ and for any $g\in\{g_+,g_-\}$ and $z\in\{z_+,z_-\}$, we have
\begin{equation}\label{en:direct-relative}
 \left|
 \frac{\p(Z_{x,g}>z)}{1-\Phi(z)}-1\right|
 \le C_8(1+x^3)\delta .
\end{equation}
\end{lemma}
\begin{proof}
Fix $x>0$ in the stated range and write
$Z=Z_{x,g}=S-(x/2)\Delta_g$.

\emph{For $x\ge1$.} To take $\lambda=x$ in
\eqref{en:tilt-domain}, note that $0<x\le8x/3$ and that \eqref{en:theta} and
$C_8\ge1024$ give
\begin{equation}\label{en:stein-tilt-check}
\begin{aligned}
 0<\sqrt L&\le\delta\le1,\\
 1024\kappa^2e^{17\kappa/16}x^2\sqrt L
 &\le 1024x^2\delta\le 1024/C_8\le1 .
\end{aligned}
\end{equation}
Take $\lambda=x$ in the kernels $K(u)$ and $\widetilde K(u)$ of
Lemma~\ref{lm:s3-stein-identity}, and let $K^*(u)$ be the truncated kernel in
Lemma~\ref{lm:s3-tilt-inputs}. By the definition of $\mathbf{1}(w,u)$ before
Lemma~\ref{lm:s3-stein-identity} and \eqref{en:scale-comparison},
\begin{equation}\label{en:stein-kernel-mass}
\begin{gathered}
 \int_{\mathbb R} K(u)\,du
   =\sum_i X_i\int_{\mathbb R} \mathbf{1}(Y_i,u)\,du
   =\sum_i X_iY_i,\\
 \e\int_{\mathbb R} K(u)\,du=\sum_i\e(X_iY_i)=1.
\end{gathered}
\end{equation}

In \eqref{en:direct-relative} we need the distribution function of $Z$ at
$z=z_+$ and $z=z_-$. Since the recursion for $x\ge1$ takes a supremum over all
real $z$, fix $z\in\mathbb R$, take $\varepsilon=\delta$, and put
$t=\min\{17x/16,\max(z,0)\}$. For $C_8\ge16$, the stated range gives
\begin{equation}\label{en:stein-smoothing-width}
 \varepsilon(1+17x/16)\le 2(1+x^3)\delta\le 2/C_8\le 1/8 .
\end{equation}
In particular, $0\le t\le\max(z,0)$ and $(1+t)\varepsilon\le1/8$, so
Lemma~\ref{lm:s3-stein-solution-bounds} applies to both $h_{z,\varepsilon}$ and
$h_{z-\varepsilon,\varepsilon}$, yielding \eqref{en:stein-elementary-bounds} and
\eqref{en:uniform-stein-envelope} for the corresponding Stein solution $f$ of
\eqref{en:smoothed-stein-equation} and $F(w)=wf(w)$.

For the upper and lower bounds at $z$, use $h_{z,\varepsilon}$ and
$h_{z-\varepsilon,\varepsilon}$, respectively. Since
$h_{z-\varepsilon,\varepsilon}\le\ind_{(-\infty,z]}\le h_{z,\varepsilon}$,
\begin{equation}\label{en:stein-smoothing-sandwich}
\begin{aligned}
 \p(Z\le z)-\Phi(z)
 &\le \e h_{z,\varepsilon}(Z)-Nh_{z,\varepsilon}
                          +\Phi(z+\varepsilon)-\Phi(z),\\
 \p(Z\le z)-\Phi(z)
 &\ge \e h_{z-\varepsilon,\varepsilon}(Z)-Nh_{z-\varepsilon,\varepsilon}
                          -\{\Phi(z)-\Phi(z-\varepsilon)\}.
\end{aligned}
\end{equation}
For each of these two choices of $h$, let $f$ be the corresponding Stein solution.
By \eqref{en:smoothed-stein-equation}, \eqref{en:stein-elementary-bounds}, and
the identity \eqref{en:stein-identity} of Lemma~\ref{lm:s3-stein-identity} with
$\lambda=x$,
\[
\begin{aligned}
 \e h(Z)-Nh
 &=\e[f'(Z)-Zf(Z)]\\
 &=\e f'(Z)-\e\int f'(Z+u)K(u)\,du\\
 &\quad+\tfrac{x}{2}\e[\Delta_g f(Z)]-\e\int f'(Z+u)\widetilde K(u)\,du\\
 &=\e f'(Z)-\e\int f'(Z+u)K^*(u)\,du\\
 &\quad-\e\int f'(Z+u)\{K(u)-K^*(u)\}\,du\\
 &\quad+\tfrac{x}{2}\e[\Delta_g f(Z)]-\e\int f'(Z+u)\widetilde K(u)\,du .
\end{aligned}
\]
Adding and subtracting $\e[f'(Z)\int K^*(u)\,du]$ in the first two terms gives
\[
\begin{aligned}
 &\e f'(Z)-\e\int f'(Z+u)K^*(u)\,du\\
 &=\e\int\{f'(Z)-f'(Z+u)\}K^*(u)\,du
     +\e\!\left[f'(Z)\left\{1-\int K^*(u)\,du\right\}\right].
\end{aligned}
\]
Consequently,
\begin{equation}\label{en:ordinary-stein-expanded}
 \e h(Z)-Nh=I_1+I_2+I_3+I_4+I_5,\qquad
 |\e h(Z)-Nh|\le\sum_{j=1}^5|I_j|,
\end{equation}
where
\[
\begin{aligned}
 I_1&=\e\int\{f'(Z)-f'(Z+u)\}K^*(u)\,du,\\
 I_2&=\e\!\left[f'(Z)\left\{1-\e\!\left[\int K^*(u)\,du\,\middle|\,Z\right]\right\}\right]
      =\e\!\left[f'(Z)\left\{1-\int K^*(u)\,du\right\}\right],\\
 I_3&=-\e\int f'(Z+u)\{K(u)-K^*(u)\}\,du,\\
 I_4&=\tfrac{x}{2}\e[\Delta_g f(Z)],\\
 I_5&=-\e\int f'(Z+u)\widetilde K(u)\,du .
\end{aligned}
\]

\emph{For $I_1$ when $x\ge1$.} For $h=h_{z,\varepsilon}$ or
$h=h_{z-\varepsilon,\varepsilon}$, the Stein equation \eqref{en:smoothed-stein-equation} gives
\[
\begin{aligned}
 I_1&=\e\int\{f'(Z)-f'(Z+u)\}K^*(u)\,du\\
 &=\e\int\{F(Z)-F(Z+u)\}K^*(u)\,du
   +\e\int\{h(Z)-h(Z+u)\}K^*(u)\,du\\
 &=I_{11}+I_{12}+I_{13}+I_{14}.
\end{aligned}
\]
Split the second integral at $|u|=1/[4(1+t)]$ and use
$K^*(u)=\e K^*(u)+\{K^*(u)-\e K^*(u)\}$ on the smaller interval. Thus
\begin{align*}
 I_{11}&=\e\int\{F(Z)-F(Z+u)\}K^*(u)\,du,\\
 I_{12}&=\e\int_{|u|>1/[4(1+t)]}
       \{h(Z)-h(Z+u)\}K^*(u)\,du,\\
 I_{13}&=\int_{|u|\le1/[4(1+t)]}
       \e[h(Z)-h(Z+u)]\,\e K^*(u)\,du,\\
 I_{14}&=\int_{|u|\le1/[4(1+t)]}
   \e\!\left[\{h(Z)-h(Z+u)\}\{K^*(u)-\e K^*(u)\}\right]\,du.
\end{align*}

\emph{For $I_{11}$.} By the fundamental theorem of calculus,
\[
 I_{11}=\e\int\{F(Z)-F(Z+u)\}K^*(u)\,du
 =-\e\int uK^*(u)\int_0^1F'(Z+vu)\,dv\,du .
\]
Applying the bound for $|F'|$ in \eqref{en:uniform-stein-envelope} at $w=Z+vu$
and using $svu\le su_+$ for $s\ge0$ and $0\le v\le1$, we obtain
\[
\begin{aligned}
 |I_{11}|
 &\le \e\int |uK^*(u)|\int_0^1 |F'(Z+vu)|\,dv\,du\\
 &\le \frac{C_7e^{-t^2/2}}{1+t}\bigg\{
   \e\int |uK^*(u)|\int_0^1 |Z+vu|\,dv\,du
   +\e\int |uK^*(u)|\,du\\
 &\qquad+\int_0^t(1+s)^2
    \e\int |uK^*(u)|e^{sZ-s^2/2+su_+}\,du\,ds\\
 &\qquad+(1+t)^2
    \e\int |uK^*(u)|e^{tZ-t^2/2+tu_+}\,du\bigg\}.
\end{aligned}
\]
For the first integral, $|Z+vu|\le |Z|+v|u|$. The fifth and second bounds in
\eqref{en:kernel-estimates} at zero, with $|K^*|\le\sum_i|K_i^*|$ and
$|K_i^*|\le |K_i|$, give
\[
\begin{aligned}
 \e\int |uK^*(u)|\int_0^1 |Z+vu|\,dv\,du
 &\le \e\!\left[|Z|\int |uK^*(u)|\,du\right]
      +\tfrac12\e\int u^2|K^*(u)|\,du\\
 &\le C_6\kappa^3(1+D)^3e^{17\kappa/8}\sqrt L
       +\tfrac12 C_6\kappa^3 e^{17\kappa/16}L\\
 &\le C\kappa^4e^{3\kappa}(1+\sqrt{|\JJ|L})^{3/2}\sqrt L
 =C\delta ,
\end{aligned}
\]
where $L\le1$, $\kappa\ge1$ and
$(1+D)^2\le2(1+D^2)\le2(1+\sqrt{|\JJ|L})$ by
\eqref{en:diagonal-moment-comparison}.
For $0\le s\le17x/16$, \eqref{en:subset-gaussian} applies with
$H=\JJ$, $\lambda=x$ and $\gamma=1$, since $C_8\ge 2e^4+4$.
By \eqref{en:subset-variance-comparison} and \eqref{en:subset-delta-coefficients},
\begin{align}
 |\va(Z)-1|&\le x\kappa^2(D+1/4)\sqrt L\le x\delta,\notag\\
 \e e^{sZ-s^2/2}&\le2\exp\{s^2(\va(Z)-1)/2\}
 \le2e^{289x^3\delta/512}
 \le2e^{289/(512C_8)}<3.
 \label{en:stein-exponential-moment}
\end{align}
Using $|K^*|\le\sum_i |K_i|$, \eqref{en:stein-tilt-check} and the first
bound in \eqref{en:kernel-estimates}, we obtain
\begin{equation}\label{en:stein-tilted-kernel-moment}
\begin{aligned}
 \e\int |uK^*(u)|e^{sZ-s^2/2+su_+}\,du
 &\le C_6\kappa^2D e^{17\kappa/16}\sqrt L\,\e e^{sZ-s^2/2}\\
 &\le 3C_6\kappa^2D e^{17\kappa/16}\sqrt L\le C\delta .
\end{aligned}
\end{equation}
Applying \eqref{en:stein-tilted-kernel-moment} at $s=0$, on $[0,t]$ and
at $s=t$ gives
\begin{equation}\label{en:stein-large-i11}
 \begin{aligned}
 |I_{11}|&\le C\delta\,\frac{e^{-t^2/2}}{1+t}
       \left\{2+\int_0^t(1+s)^2\,ds+(1+t)^2\right\}\\
 &=C\delta\,\frac{e^{-t^2/2}}{1+t}
       \left\{2+\frac{(1+t)^3-1}{3}+(1+t)^2\right\}\\
 &\le C\delta\,\frac{e^{-t^2/2}}{1+t}(1+t^3),\qquad z\in\mathbb R .
 \end{aligned}
\end{equation}

\emph{For $I_{12}$.} For either smoothing function,
\begin{align*}
 |I_{12}|
 &=\left|\e\int_{|u|>1/[4(1+t)]}
            \{h(Z)-h(Z+u)\}K^*(u)\,du\right|\\
 &\le\e\int_{|u|>1/[4(1+t)]}
            \ind_{\{Z\ge z-\varepsilon-u_+\}}|K^*(u)|\,du\\
 &\le\e\int_{|u|>1/[4(1+t)]}
            e^{t(Z-z+\varepsilon+u_+)}|K^*(u)|\,du\\
 &\le4(1+t)e^{-tz+t^2/2+t\varepsilon}
        \,\e\int |uK^*(u)|e^{tZ-t^2/2+tu_+}\,du .
\end{align*}
Indeed, if $Z<z-\varepsilon-u_+$, then
$\max\{Z,Z+u\}<z-\varepsilon$ and $h(Z)=h(Z+u)=1$.
On the integration domain, $4(1+t)|u|>1$. Since
$tz=t\max\{z,0\}\ge t^2$ and $t\varepsilon\le1/8$ by
\eqref{en:stein-smoothing-width}, we have
\[
 e^{-tz+t^2/2+t\varepsilon}
 =e^{-t^2/2}e^{-t(z-t)+t\varepsilon}
 \le e^{1/8}e^{-t^2/2}.
\]
Applying \eqref{en:stein-tilted-kernel-moment} at $s=t$ gives
\begin{equation}\label{en:stein-large-i12}
 |I_{12}|\le C\delta(1+t)e^{-t^2/2},\qquad z\in\mathbb R.
\end{equation}

\emph{For $I_{13}$.} Integrating the slope of each smoothing function from $Z$ to $Z+u$ gives
\[
\begin{aligned}
 I_{13}
 &=\int_{|u|\le1/[4(1+t)]}\e[h(Z)-h(Z+u)]\,\e K^*(u)\,du\\
 &=\begin{cases}
  \displaystyle\frac1\delta\int_{|u|\le1/[4(1+t)]}u\,\e K^*(u)
      \int_0^1\p(z-ru<Z\le z+\delta-ru)\,dr\,du,
      &h=h_{z,\delta},\\[8pt]
  \displaystyle\frac1\delta\int_{|u|\le1/[4(1+t)]}u\,\e K^*(u)
      \int_0^1\p(z-\delta-ru<Z\le z-ru)\,dr\,du,
      &h=h_{z-\delta,\delta}.
 \end{cases}
\end{aligned}
\]
Both intervals have the endpoint $z-ru$. Adding and subtracting $\Phi$
at this endpoint and at the other endpoint gives
\[
\begin{aligned}
 |I_{13}|
 &\le\frac1\delta\int_{|u|\le1/[4(1+t)]}|u|\,|\e K^*(u)|\\
 &\quad{}\times\int_0^1\max\left\{
       \int_{z-ru}^{z+\delta-ru}\phi(v)\,dv,\,
       \int_{z-\delta-ru}^{z-ru}\phi(v)\,dv\right\}\,dr\,du\\
 &\quad+\frac1\delta\int_{|u|\le1/[4(1+t)]}|u|\,|\e K^*(u)|
       \int_0^1\biggl\{|\p(Z\le z-ru)-\Phi(z-ru)|\\
 &\hspace{65pt}{}+\max_{v\in\{z-\delta-ru,\,z+\delta-ru\}}
            |\p(Z\le v)-\Phi(v)|\biggr\}\,dr\,du .
\end{aligned}
\]
In the first integral, \eqref{en:stein-smoothing-width} gives
$|v-z|\le |u|+\delta\le3/[8(1+t)]$. Since $t(z-t)\ge0$,
$t(v-t)=t(v-z)+t(z-t)\ge-t|v-z|$. Hence
\begin{equation}\label{en:stein-local-normal-density}
 \phi(v)=\phi(v-t)e^{-t(v-t)-t^2/2}
 \le \frac{e^{3/8}}{\sqrt{2\pi}}e^{-t^2/2}\le e^{-t^2/2}.
\end{equation}
The inner interval has length $\delta$. By \eqref{en:kernel-raw-moments}
in the proof of Lemma~\ref{lm:s3-kernel-bounds} and \eqref{en:theta},
\begin{equation}\label{en:stein-mean-kernel-moment}
\begin{aligned}
 \int |u|\,|\e K^*(u)|\,du
 &\le\sum_i\e\int |u|\,|K_i(u)|\,du
 =\tfrac12\sum_i\e(|X_i||Y_i|^2)\\
 &\le\tfrac12\kappa^2D\sqrt L\le \tfrac12 e^{-3}\delta ,
\end{aligned}
\end{equation}
where $\kappa\ge1$ and $D\le(1+D^2)^{3/2}\le(1+\sqrt{|\JJ|L})^{3/2}$.
Thus the first integral is at most $\tfrac12e^{-3}\delta e^{-t^2/2}$.

In the second integral, both endpoints lie within $3/[8(1+t)]$ of $z$.
By \eqref{en:stein-mean-kernel-moment}, this integral is at most
\[
\begin{aligned}
 &\frac{2}{\delta}\int |u|\,|\e K^*(u)|\,du
      \sup_{|v-z|\le3/[8(1+t)]}|\p(Z\le v)-\Phi(v)|\\
 &\qquad\le e^{-3}\sup_{|v-z|\le3/[8(1+t)]}|\p(Z\le v)-\Phi(v)|.
\end{aligned}
\]
To estimate this supremum at the weight for $z$, set
\begin{equation}\label{en:stein-clipped-error}
\begin{aligned}
 Q=\sup_{v\in\mathbb R}\;&
 \frac{(1+\min\{17x/16,\max(v,0)\})
       e^{\min\{17x/16,\max(v,0)\}^2/2}}
 {\delta\bigl[1+\min\{17x/16,\max(v,0)\}^3+
                  x(1+\min\{17x/16,\max(v,0)\}^2)\bigr]}\\
 &\times|\p(Z\le v)-\Phi(v)| .
\end{aligned}
\end{equation}
The numerator is at most $(1+17x/16)e^{(17x/16)^2/2}$ and the denominator
is at least $(1+x)\delta>0$, so $Q$ is finite. For every $v$ in the
local supremum, $|\min\{17x/16,\max(v,0)\}-t|\le|v-z|$.
When $v\le z$, the polynomial $1+w^3+x(1+w^2)$ increases for $w\ge0$,
and the change in the logarithm of $(1+w)e^{w^2/2}$ is bounded by
\[
 \int_{\min\{17x/16,\max(v,0)\}}^t
       \left(w+\frac1{1+w}\right)\,dw
 \le(1+t)|v-z|\le\tfrac38 .
\]
When $v\ge z$, $(1+w)e^{w^2/2}$ increases, and the change in the
logarithm of the polynomial satisfies
\[
 \int_t^{\min\{17x/16,\max(v,0)\}}
       \frac{3w^2+2xw}{1+w^3+x(1+w^2)}\,dw
 \le2|v-z|\le\tfrac34 ,
\]
since $3w^2\le2(1+w^3)$ and $2w\le2(1+w^2)$. Thus even if the
interval crosses $0$ or $17x/16$, \eqref{en:stein-clipped-error} gives
\begin{equation}\label{en:stein-local-cdf-error}
 \sup_{|v-z|\le3/[8(1+t)]}|\p(Z\le v)-\Phi(v)|
 \le 3Q\delta\,\frac{1+t^3+x(1+t^2)}{1+t}e^{-t^2/2},
\end{equation}
where $e^{3/4}<3$. Combining the two integrals and using
$1+t\le1+t^3+x(1+t^2)$ gives, for either smoothing function and all $z$,
\begin{equation}\label{en:stein-large-i13}
 |I_{13}|\le\delta\left(\frac{e^{-3}}2+3e^{-3}Q\right)
     \frac{1+t^3+x(1+t^2)}{1+t}e^{-t^2/2}.
\end{equation}

\emph{For $I_{14}$.} Cauchy--Schwarz and $|h(Z)-h(Z+u)|\le1$ give
\[
\begin{aligned}
 I_{14}
 &=\int_{|u|\le1/[4(1+t)]}
   \e\!\left[\{h(Z)-h(Z+u)\}\{K^*(u)-\e K^*(u)\}\right]\,du,\\
 |I_{14}|
 &\le\int_{|u|\le1/[4(1+t)]}
       \Bigl(\p\{h(Z)\ne h(Z+u)\}\\[-2pt]
 &\hspace{65pt}{}\times
       \e\!\left[\ind_{\{h(Z)\ne h(Z+u)\}}\{K^*(u)-\e K^*(u)\}^2\right]
       \Bigr)^{1/2}\,du .
\end{aligned}
\]
For the probability in this integral, a nonzero difference requires
$z-u_+<Z\le z+\delta+u_-$ for $h_{z,\delta}$ and
$z-\delta-u_+<Z\le z+u_-$ for $h_{z-\delta,\delta}$. Each interval
has length $|u|+\delta$ and each point lies within $3/[8(1+t)]$ of $z$.
Comparing the endpoint probabilities with $\Phi$ and applying
\eqref{en:stein-local-normal-density} gives
\[
\begin{aligned}
 \p\{h(Z)\ne h(Z+u)\}
 &\le \max\bigl\{\p(z-u_+<Z\le z+\delta+u_-),\\
 &\hspace{58pt}\p(z-\delta-u_+<Z\le z+u_-)\bigr\}\\
 &\le \max\left\{\int_{z-u_+}^{z+\delta+u_-}\phi(v)\,dv,\,
                 \int_{z-\delta-u_+}^{z+u_-}\phi(v)\,dv\right\}\\
 &\quad+2\sup_{|v-z|\le3/[8(1+t)]}|\p(Z\le v)-\Phi(v)|\\
 &\le (|u|+\delta)e^{-t^2/2}
      +2\sup_{|v-z|\le3/[8(1+t)]}|\p(Z\le v)-\Phi(v)|.
\end{aligned}
\]
On $\{h(Z)\ne h(Z+u)\}$, we have $Z\ge z-\delta-|u|$. Since $t(z-t)\ge0$ for every $z$,
\[
 -tZ+t^2/2\le -t^2/2-t(z-t)+t(\delta+|u|)
             \le -t^2/2+3/8.
\]
Using $e^{3/8}<3/2$ in the second factor gives
\[
 \e\!\left[\ind_{\{h(Z)\ne h(Z+u)\}}\{K^*(u)-\e K^*(u)\}^2\right]
 \le \tfrac32e^{-t^2/2}
       \e\!\left[e^{tZ-t^2/2}\{K^*(u)-\e K^*(u)\}^2\right].
\]
Substituting both factors and applying Young's inequality
$\sqrt{y}\le a+y/(4a)$ with $a=10^6\delta(1+t^2)e^{-t^2/2}$ gives
\[
\begin{aligned}
 |I_{14}|
 &\le 10^6\delta(1+t^2)e^{-t^2/2}\int_{|u|\le1/[4(1+t)]}\,du\\
 &\quad+\frac{3e^{-t^2/2}}{8\cdot10^6\delta(1+t^2)}
     \int (|u|+\delta)\,
        \e\!\left[e^{tZ-t^2/2}\{K^*(u)-\e K^*(u)\}^2\right]\,du\\
 &\quad+\frac{3}{4\cdot10^6\delta(1+t^2)}
     \sup_{|v-z|\le3/[8(1+t)]}|\p(Z\le v)-\Phi(v)|\\
 &\hspace{55pt}{}\times\int
        \e\!\left[e^{tZ-t^2/2}\{K^*(u)-\e K^*(u)\}^2\right]\,du .
\end{aligned}
\]
For the first term,
\[
 10^6\delta(1+t^2)e^{-t^2/2}\int_{|u|\le1/[4(1+t)]}\,du
 =500000\,\delta\,\frac{1+t^2}{1+t}e^{-t^2/2}.
\]
For the second term, separate $|u|$ and $\delta$. By \eqref{en:diagonal-moment-comparison} and
$(1+D)^2\le2(1+D^2)$, \eqref{en:theta} yields
\[
\begin{aligned}
 \frac{\kappa^4(1+D)^2e^{17\kappa/8}L}{\delta^2}
 &\le\frac{2e^{-31\kappa/8}}{\kappa^4(1+\sqrt{|\JJ|L})^2}
 \le 2e^{-31/8}<1,\\
 \frac{\kappa^3D(1+D)^2e^{17\kappa/8}\sqrt L}{\delta}
 &\le\frac{2}{\kappa}e^{-7\kappa/8}<1 .
\end{aligned}
\]
Take $C_5=18\,000$ as in Lemma~\ref{lm:s3-tilt-inputs}. By
\eqref{en:stein-exponential-moment}, $\e e^{tZ-t^2/2}\le3$ for every
$0\le t\le17x/16$. Applying \eqref{en:weighted-centered-kernels} of
Lemma~\ref{lm:s3-tilt-inputs} to the centered truncated kernels gives
\[
\begin{aligned}
 &\int |u|\,\e\!\left[e^{tZ-t^2/2}\{K^*(u)-\e K^*(u)\}^2\right]\,du\\
 &\quad\le C_5\kappa^4(1+D)^2e^{17\kappa/8}L(1+t^2)
              \e e^{tZ-t^2/2}
       \le 54000\,\delta^2(1+t^2),\\
 &\int \e\!\left[e^{tZ-t^2/2}\{K^*(u)-\e K^*(u)\}^2\right]\,du\\
 &\quad\le C_5\kappa^3D(1+D)^2e^{17\kappa/8}\sqrt L(1+t^2)
              \e e^{tZ-t^2/2}
       \le 54000\,\delta(1+t^2).
\end{aligned}
\]
Consequently the integral with $|u|+\delta$ is at most
$54000\,\delta^2(1+t^2)+\delta\cdot54000\,\delta(1+t^2)
=108000\,\delta^2(1+t^2)$. In the third term, the unweighted integral is at
most $54000\,\delta(1+t^2)$, and \eqref{en:stein-local-cdf-error} bounds the endpoint supremum.
Substitution gives
\begin{equation}\label{en:stein-large-i14}
\begin{aligned}
 |I_{14}|
 &\le 500000\,\delta\,\frac{1+t^2}{1+t}e^{-t^2/2}
       +\frac{3\cdot108000}{8\cdot10^6}\delta e^{-t^2/2}\\
 &\quad+\frac{3\cdot54000}{4\cdot10^6}
       \left(3Q\delta\,\frac{1+t^3+x(1+t^2)}{1+t}e^{-t^2/2}\right)\\
 &\le \delta\left(500001+\frac{121500}{10^6}Q\right)
       \frac{1+t^3+x(1+t^2)}{1+t}e^{-t^2/2}.
\end{aligned}
\end{equation}
The last inequality uses, for $x\ge1$ and $t\ge0$,
\[
 1+t^2\le x(1+t^2),\qquad
 1+t\le 1+x(1+t^2),\qquad
 \frac{3\cdot108000}{8\cdot10^6}<1.
\]

By \eqref{en:stein-large-i11} and \eqref{en:stein-large-i12}, and since
$(1+t)^2\le4(1+t^3)$ for $t\ge0$,
\[
 |I_{11}|+|I_{12}|
 \le C\delta\,\frac{e^{-t^2/2}}{1+t}\{1+t^3+(1+t)^2\}
 \le C\delta\,\frac{e^{-t^2/2}}{1+t}(1+t^3).
\]
Adding \eqref{en:stein-large-i13} and \eqref{en:stein-large-i14} gives, for every $z\in\mathbb R$ and either $h$,
\begin{equation}\label{en:stein-large-i1}
\begin{aligned}
 |I_1|&\le |I_{11}|+|I_{12}|+|I_{13}|+|I_{14}|\\
 &\le \delta\left\{C+\left(3e^{-3}+\frac{121500}{10^6}\right)Q\right\}
        \frac{e^{-t^2/2}}{1+t}\{1+t^3+x(1+t^2)\}.
\end{aligned}
\end{equation}

\emph{For $I_2$.} Conditioning on $Z$ and applying the bound for $|f'|$ in \eqref{en:uniform-stein-envelope} gives
\begin{align*}
 |I_2|&=\left|\e\!\left[f'(Z)
        \left\{1-\e\!\left[\int K^*(u)\,du\,\middle|\,Z\right]\right\}\right]\right|\\
 &=\left|\e\!\left[f'(Z)\left\{1-\int K^*(u)\,du\right\}\right]\right|
 \le \e\!\left[|f'(Z)|\,\left|1-\int K^*(u)\,du\right|\right]\\
 &\le\frac{C_7e^{-t^2/2}}{1+t}\bigg\{
        \e\left|1-\int K^*(u)\,du\right|\\
 &\qquad{}+\int_0^t(1+s)\,
        \e\!\left[e^{sZ-s^2/2}\left|1-\int K^*(u)\,du\right|\right]\,ds\\
 &\qquad{}+(1+t)\,\e\!\left[e^{tZ-t^2/2}
                      \left|1-\int K^*(u)\,du\right|\right]\bigg\}.
\end{align*}
For $0\le s\le17x/16$, \eqref{en:stein-kernel-mass} gives
\begin{align*}
 &\e\!\left[e^{sZ-s^2/2}\left|1-\int K^*(u)\,du\right|\right]\\
 &\quad=\e\!\left[e^{sZ-s^2/2}\left|1-\sum_iX_iY_i
           +\int\{K(u)-K^*(u)\}\,du\right|\right]\\
 &\quad\le\e\!\left[e^{sZ-s^2/2}\left|1-\sum_iX_iY_i\right|\right]
          +\e\int e^{sZ-s^2/2}|K(u)-K^*(u)|\,du .
\end{align*}
By Cauchy--Schwarz, \eqref{en:weighted-covariance} and
\eqref{en:stein-exponential-moment},
\begin{equation}\label{en:stein-covariance-first-moment}
\begin{aligned}
 &\e\!\left[e^{sZ-s^2/2}\left|1-\sum_iX_iY_i\right|\right]\\
 &\quad\le\left\{\e\!\left[e^{sZ-s^2/2}\left(1-\sum_iX_iY_i\right)^2\right]
                \e e^{sZ-s^2/2}\right\}^{1/2}\\
 &\quad\le3\sqrt{C_5}\,\kappa^2(1+D)e^{17\kappa/16}\sqrt{L(1+s^2)}
 \le C\delta(1+s).
\end{aligned}
\end{equation}
The last step uses $(1+D)^2\le2(1+D^2)$,
\eqref{en:diagonal-moment-comparison} and \eqref{en:theta}.
The fourth bound in \eqref{en:kernel-estimates} and
\eqref{en:stein-exponential-moment} give
\begin{equation}\label{en:stein-truncation-first-moment}
\begin{aligned}
 \e\int e^{sZ-s^2/2}|K(u)-K^*(u)|\,du
 &\le\e\int e^{sZ-s^2/2+su_+}|K(u)-K^*(u)|\,du\\
 &\le C_6\kappa^3e^{17\kappa/16}\sqrt L\,\e e^{sZ-s^2/2}
 \le C\delta .
\end{aligned}
\end{equation}
Substituting \eqref{en:stein-covariance-first-moment} and
\eqref{en:stein-truncation-first-moment} at $s=0$, on $[0,t]$ and at $s=t$ gives
\begin{equation}\label{en:stein-large-i2}
\begin{aligned}
 |I_2|&\le\frac{C\delta e^{-t^2/2}}{1+t}
       \left\{1+\int_0^t(1+s)^2\,ds+(1+t)^2\right\}\\
 &\le\frac{C\delta e^{-t^2/2}}{1+t}(1+t^3),\qquad z\in\mathbb R .
\end{aligned}
\end{equation}

\emph{For $I_3$.} By the bound for $|f'|$ in \eqref{en:uniform-stein-envelope} at $w=Z+u$,
\begin{align*}
 |I_3|&=\left|-\e\int f'(Z+u)\{K(u)-K^*(u)\}\,du\right|\\
 &\le\e\int |f'(Z+u)|\,|K(u)-K^*(u)|\,du\\
 &\le\frac{C_7e^{-t^2/2}}{1+t}\bigg\{
        \e\int|K(u)-K^*(u)|\,du\\
 &\qquad{}+\int_0^t(1+s)\,\e\int
     e^{s(Z+u)-s^2/2}|K(u)-K^*(u)|\,du\,ds\\
 &\qquad{}+(1+t)\,\e\int
     e^{t(Z+u)-t^2/2}|K(u)-K^*(u)|\,du\bigg\}.
\end{align*}
For every $0\le s\le t$, \eqref{en:stein-truncation-first-moment} gives
\[
 \e\int e^{s(Z+u)-s^2/2}|K(u)-K^*(u)|\,du
 \le \e\int e^{sZ-s^2/2+su_+}|K(u)-K^*(u)|\,du
 \le C\delta .
\]
Substituting at $s=0$, on $[0,t]$ and at $s=t$ gives
\begin{equation}\label{en:stein-large-i3}
\begin{aligned}
 |I_3|&\le\frac{C\delta e^{-t^2/2}}{1+t}
       \left\{1+\int_0^t(1+s)\,ds+(1+t)\right\}\\
 &\le\frac{C\delta e^{-t^2/2}}{1+t}(1+t^2),\qquad z\in\mathbb R .
\end{aligned}
\end{equation}

\emph{For $I_4$.} Apply the bound for $|f|$ in
\eqref{en:uniform-stein-envelope} at $w=Z$. Then
\[
\begin{aligned}
 |I_4|
 &=\frac{x}{2}\left|\e[\Delta_g f(Z)]\right|
 \le\frac{x}{2}\e[|\Delta_g|\,|f(Z)|]\\
 &\le\frac{C_7x e^{-t^2/2}}{2(1+t)}
 \left\{\e|\Delta_g|
       +\int_0^t\e[e^{sZ-s^2/2}|\Delta_g|]\,ds
       +\e[e^{tZ-t^2/2}|\Delta_g|]\right\}.
\end{aligned}
\]
For $0\le s\le17x/16$, Cauchy--Schwarz, \eqref{en:weighted-delta} and
\eqref{en:stein-exponential-moment} give
\begin{equation}\label{en:stein-delta-first-moment}
\begin{aligned}
 \e[e^{sZ-s^2/2}|\Delta_g|]
 &\le\big\{\e[e^{sZ-s^2/2}\Delta_g^2]\,\e e^{sZ-s^2/2}\big\}^{1/2}\\
 &\le\sqrt{C_5}\,\kappa^2(1+D)e^{17\kappa/16}
          \sqrt{L(1+s^2)}\,\e e^{sZ-s^2/2}\\
 &\le3\sqrt{C_5}\,\kappa^2(1+D)e^{17\kappa/16}\sqrt L(1+s)
 \le C\delta(1+s),
\end{aligned}
\end{equation}
where the last inequality follows from \eqref{en:theta} and
\eqref{en:diagonal-moment-comparison}. Substituting at $s=0$, on $[0,t]$ and at $s=t$ gives
\begin{equation}\label{en:stein-large-i4}
\begin{aligned}
 |I_4|&\le\frac{Cx\delta e^{-t^2/2}}{1+t}
       \left\{1+\int_0^t(1+s)\,ds+(1+t)\right\}\\
 &\le\frac{Cx\delta e^{-t^2/2}}{1+t}(1+t^2),\qquad z\in\mathbb R .
\end{aligned}
\end{equation}

\emph{For $I_5$.} Apply the bound for $|f'|$ in
\eqref{en:uniform-stein-envelope} at $w=Z+u$. Then
\[
\begin{aligned}
 |I_5|
 &=\left|-\e\int f'(Z+u)\widetilde K(u)\,du\right|
 \le\e\int |f'(Z+u)|\,|\widetilde K(u)|\,du\\
 &\le\frac{C_7e^{-t^2/2}}{1+t}\bigg\{\e\int |\widetilde K(u)|\,du\\
 &\qquad{}+\int_0^t(1+s)\,\e\int e^{s(Z+u)-s^2/2}|\widetilde K(u)|\,du\,ds\\
 &\qquad{}+(1+t)\,\e\int e^{t(Z+u)-t^2/2}|\widetilde K(u)|\,du\bigg\}.
\end{aligned}
\]
At $\lambda=x$ and $0\le s\le17x/16$, the third bound in
\eqref{en:kernel-estimates} and \eqref{en:stein-exponential-moment} yield
\begin{equation}\label{en:stein-correction-first-moment}
\begin{aligned}
 \e\int e^{s(Z+u)-s^2/2}|\widetilde K(u)|\,du
 &\le e^{-s^2/2}\e\!\left[e^{sZ}\int e^{su_+}|\widetilde K(u)|\,du\right]\\
 &\le C_6\kappa^2 D e^{17\kappa/16}x\sqrt L\,\e e^{sZ-s^2/2}\\
 &\le 3C_6\kappa^2 D e^{17\kappa/16}x\sqrt L\le Cx\delta
\end{aligned}
\end{equation}
by \eqref{en:theta} and \eqref{en:diagonal-moment-comparison}. Substituting at $s=0$, on $[0,t]$ and at $s=t$ gives
\begin{equation}\label{en:stein-large-i5}
\begin{aligned}
 |I_5|&\le\frac{Cx\delta e^{-t^2/2}}{1+t}
       \left\{1+\int_0^t(1+s)\,ds+(1+t)\right\}\\
 &\le\frac{Cx\delta e^{-t^2/2}}{1+t}(1+t^2),\qquad z\in\mathbb R .
\end{aligned}
\end{equation}

\Needspace{6\baselineskip}
\emph{Combining the five estimates for $x\ge1$.}
Fix $z\in\mathbb R$, take $\varepsilon=\delta$, and recall that
$t=\min\{17x/16,\max(z,0)\}$. With the maximum over
$h\in\{h_{z,\delta},h_{z-\delta,\delta}\}$, the smoothing inequalities
\eqref{en:stein-smoothing-sandwich} and the Stein decomposition
\eqref{en:ordinary-stein-expanded} give
\[
\begin{aligned}
 |\p(Z\le z)-\Phi(z)|
 &\le \max_h|\e h(Z)-Nh|+\max_{\pm}|\Phi(z\pm\delta)-\Phi(z)|\\
 &=\max_h|I_1+I_2+I_3+I_4+I_5|
      +\max_{\pm}\left|\int_z^{z\pm\delta}\phi(v)\,dv\right|\\
 &\le \max_h|I_1|+\max_h|I_2|+\max_h|I_3|\\
 &\quad{}+\max_h|I_4|+\max_h|I_5|+\delta\sup_{|v-z|\le\delta}\phi(v).
\end{aligned}
\]
Multiplying \eqref{en:stein-large-i1} by $(1+t)e^{t^2/2}/\delta$ gives
\[
 \frac{(1+t)e^{t^2/2}}{\delta}\max_h|I_1|
 \le \left\{C+\left(3e^{-3}+\frac{121500}{10^6}\right)Q\right\}
          \{1+t^3+x(1+t^2)\}.
\]
Similarly, \eqref{en:stein-large-i2}, \eqref{en:stein-large-i3},
\eqref{en:stein-large-i4} and \eqref{en:stein-large-i5} give
\[
\begin{aligned}
 \frac{(1+t)e^{t^2/2}}{\delta}\max_h|I_2|&\le C(1+t^3),\\
 \frac{(1+t)e^{t^2/2}}{\delta}\max_h|I_3|&\le C(1+t^2),\\
 \frac{(1+t)e^{t^2/2}}{\delta}\max_h|I_4|&\le Cx(1+t^2),\\
 \frac{(1+t)e^{t^2/2}}{\delta}\max_h|I_5|&\le Cx(1+t^2).
\end{aligned}
\]
For the last term, \eqref{en:stein-smoothing-width} gives
$\delta\le1/[8(1+t)]$. Hence the density estimate
\eqref{en:stein-local-normal-density} gives
\[
 \frac{(1+t)e^{t^2/2}}{\delta}
       \left\{\delta\sup_{|v-z|\le\delta}\phi(v)\right\}
 \le (1+t)e^{t^2/2}e^{-t^2/2}=1+t.
\]
Substituting the six bounds in order and using $x\ge1$ and
$1+t\le2(1+t^2)$, we obtain
\begin{equation}\label{en:stein-large-cdf}
\begin{aligned}
 &\frac{(1+t)e^{t^2/2}|\p(Z\le z)-\Phi(z)|}{\delta\{1+t^3+x(1+t^2)\}}\\
 &\quad\le C+\left(3e^{-3}+\frac{121500}{10^6}\right)Q\\
 &\qquad{}+
 \frac{C(1+t^3)+C(1+t^2)+Cx(1+t^2)+Cx(1+t^2)+(1+t)}
      {1+t^3+x(1+t^2)}\\
 &\quad\le C+\left(3e^{-3}+\frac{121500}{10^6}\right)Q .
\end{aligned}
\end{equation}

\emph{Closing the recursion for $x\ge1$.}
The left-hand side of \eqref{en:stein-large-cdf} is the expression under the
supremum in \eqref{en:stein-clipped-error} evaluated at $v=z$.
For this fixed $x\ge1$, taking the supremum over $z\in\mathbb R$ gives
\begin{equation}\label{en:stein-closed-errors}
 Q\le C+\left(3e^{-3}+\frac{121500}{10^6}\right)Q,\qquad
 Q\le\frac{C}{1-3e^{-3}-121500/10^6}\le2C .
\end{equation}
Take $z=z_+$ or $z=z_-$. By \eqref{en:linearized-threshold-distance},
$15x/16\le z\le17x/16$. Using \eqref{en:stein-closed-errors} in
\eqref{en:stein-clipped-error} at $v=z$ and then \eqref{en:normal-tail-bound}, we obtain
\begin{equation}\label{en:stein-large-relative-error}
\begin{aligned}
 \left|\frac{\p(Z>z)}{\overline\Phi(z)}-1\right|
 &=\frac{|\p(Z\le z)-\Phi(z)|}{\overline\Phi(z)}\\
 &\le 2C\,\frac{e^{-z^2/2}}{(1+z)\overline\Phi(z)}
      \,\delta\{1+z^3+x(1+z^2)\}\le C(1+x^3)\delta .
\end{aligned}
\end{equation}

\emph{For $0<x<1$.} Since $C_8\ge1024$, we have
$\delta\le(1+x^3)\delta\le 1/C_8\le1/16$.
We bound $|\p(Z\le z)-\Phi(z)|$ for every real $z$ satisfying
$|z-x|\le\delta$. By \eqref{en:linearized-tail-thresholds}, the two
thresholds at which we need this estimate are
\[
 z=z_+=x\left(1+\frac{\mu_g}{2}\right)
 \qquad\text{and}\qquad
 z=z_-=x\left(1+\frac{\mu_g}{2}\right)-\frac{x\delta}{5}.
\]
Both lie in this range, since $|\mu_g|\le\delta$ by
\eqref{en:envelope-bias-delta} and $0<x<1$ give
\[
\begin{aligned}
 |z_+-x|&=\frac{x}{2}|\mu_g|
      \le\frac{x\delta}{2}<\frac{\delta}{2},\\
 |z_--x|&=x\left|\frac{\mu_g}{2}-\frac{\delta}{5}\right|
      \le\frac{x}{2}|\mu_g|+\frac{x\delta}{5}
      \le\frac{7x\delta}{10}<\delta .
\end{aligned}
\]
In particular, $0<15x/16\le z_-\le z_+\le17x/16<17/16$.
We compare $\{Z\le z\}$ with two events. Define
\begin{equation}\label{en:bounded-zhang-events}
\begin{aligned}
 \mathcal E_0
 &=\left\{i\in\mathcal J:\sqrt{t_-/\kappa}<|X_i|<(100\kappa^2)^{-1}\right\},\\
 U_\pm
 &=\left[\begin{aligned}
 &\sum_{i\in\JJ}\left(X_i\pm\kappa^2
   \bigl(X_i^2\mathbf1_{\{i\in\mathcal E_0\}}
       -\e[X_i^2\mathbf1_{\{i\in\mathcal E_0\}}]\bigr)\right)\\
 &\quad{}\times\sum_{j\in\mathcal A_i}\left(X_j\pm\kappa^2
   \bigl(X_j^2\mathbf1_{\{j\in\mathcal E_0\}}
       -\e[X_j^2\mathbf1_{\{j\in\mathcal E_0\}}]\bigr)\right)
 \end{aligned}\right]_+^{1/2},\\
 \mathcal E_1
 &=\left\{S+\kappa^2\left(\sum_{i\in\mathcal E_0}X_i^2
           -\e\!\left[\sum_{i\in\mathcal E_0}X_i^2\right]\right)
           \le(z-18\delta)U_+\right\},\\
 \mathcal E_2
 &=\left\{S-\kappa^2\left(\sum_{i\in\mathcal E_0}X_i^2
           -\e\!\left[\sum_{i\in\mathcal E_0}X_i^2\right]\right)
           \le(z+18\delta)U_-\right\}.
\end{aligned}
\end{equation}
Splitting $\{Z\le z\}$ at $\mathcal E_2$ for the upper bound and at
$\mathcal E_1$ for the lower bound gives
\[
\begin{aligned}
 \p(Z\le z)
 &=\p(\{Z\le z\}\cap\mathcal E_2)+\p(\{Z\le z\}\cap\mathcal E_2^c)\\
 &\le\p(\mathcal E_2)+\p(\{Z\le z\}\cap\mathcal E_2^c),\\
 \p(Z\le z)
 &\ge\p(\{Z\le z\}\cap\mathcal E_1)
 =\p(\mathcal E_1)-\p(\{Z>z\}\cap\mathcal E_1).
\end{aligned}
\]
Applying these two bounds gives
\begin{equation}\label{en:bounded-zhang-decomposition}
\begin{aligned}
 &|\p(Z\le z)-\Phi(z)|\\
 &=\max\{\p(Z\le z)-\Phi(z),\,\Phi(z)-\p(Z\le z)\}\\
 &\le\max\!\left\{\begin{aligned}
 &\p(\{Z\le z\}\cap\mathcal E_2^c)+\p(\mathcal E_2)-\Phi(z),\\
 &\p(\{Z>z\}\cap\mathcal E_1)+\Phi(z)-\p(\mathcal E_1)
 \end{aligned}\right\}\\
 &\le\max\{\p(\{Z\le z\}\cap\mathcal E_2^c),\,\p(\{Z>z\}\cap\mathcal E_1)\}\\
 &\quad+\max\{|\p(\mathcal E_2)-\Phi(z+18\delta)|,\,
               |\p(\mathcal E_1)-\Phi(z-18\delta)|\}\\
 &\quad+\max_\pm|\Phi(z\pm18\delta)-\Phi(z)|\\
 &=: I_6+I_7+I_8.
\end{aligned}
\end{equation}

For $I_6$, take the union of the two events and split it according to
the three restrictions below. Then
\begin{equation}\label{en:bounded-zhang-conditions}
\begin{aligned}
 I_6
 &\le\p\bigl((\{Z\le z\}\cap\mathcal E_2^c)\cup(\{Z>z\}\cap\mathcal E_1)\bigr)\\
 &\le\p\bigl((\{Z\le z\}\cap\mathcal E_2^c)\cup(\{Z>z\}\cap\mathcal E_1),\\
 &\qquad \max_i|X_i|<(100\kappa^2)^{-1},\quad
   \left|\sum_iX_iY_i-1\right|\le\sqrt\delta,\quad
   \kappa^2\sum_{i\in\mathcal E_0}X_i^2\le1\bigr)\\
 &\quad+\sum_i\p\bigl(|X_i|\ge(100\kappa^2)^{-1}\bigr)
       +\p\!\left(\left|\sum_iX_iY_i-1\right|>\sqrt\delta\right)\\
 &\quad+\p\!\left(\kappa^2\sum_{i\in\mathcal E_0}X_i^2>1\right)\\
 &=: I_{61}+I_{62}+I_{63}+I_{64}.
\end{aligned}
\end{equation}

For the first probability on the right, we prove
$\mathcal E_1\Longrightarrow Z\le z\Longrightarrow\mathcal E_2$ under the
three restrictions in $I_{61}$. Then $I_{61}=0$. Recall from \eqref{eq:s3-local-covariance} that
\[
 V=\sqrt{\left(\sum_{i\in\mathcal J}X_iY_i\right)_+},
 \qquad Y_i=\sum_{j\in\mathcal A_i}X_j .
\]
Comparing each numerator in \eqref{en:bounded-zhang-events} with
$zV+(Z-z)$ gives, with the upper signs for $\mathcal E_1$ and the lower
signs for $\mathcal E_2$,
\[
\begin{aligned}
 &\pm\left[S\pm\left(\kappa^2\sum_{i\in\mathcal E_0}X_i^2-\kappa^2\sum_i\e[X_i^2\mathbf1_{\{i\in\mathcal E_0\}}]\right)-zV-(Z-z)\right]\\
 &=\kappa^2\sum_{i\in\mathcal E_0}X_i^2-\kappa^2\sum_i\e[X_i^2\mathbf1_{\{i\in\mathcal E_0\}}]\ \pm\{S-zV-(Z-z)\}\\
 &\ge \kappa^2\sum_{i\in\mathcal E_0}X_i^2-\kappa^2\sum_i\e[X_i^2\mathbf1_{\{i\in\mathcal E_0\}}]-|Z-z-(S-zV)|.
\end{aligned}
\]
For the centering term, \eqref{en:proof-endpoints},
\eqref{en:scale-comparison} and \eqref{en:theta} give
\[
\begin{aligned}
 \kappa^2\sum_i\e[X_i^2\mathbf1_{\{i\in\mathcal E_0\}}]
 &\le \frac{\kappa^3}{t_-}\sum_i\e X_i^4
 =\frac{4\kappa^3\sqrt{|\JJ|}\,L}{D^2}\\
 &\le4\kappa^4\sqrt{|\JJ|L}\sqrt L\le4\delta .
\end{aligned}
\]
For the last absolute difference, $V^2=\sum_iX_iY_i\ge1-\sqrt\delta\ge3/4$.
Expanding $\Delta_g$ gives
\[
\begin{aligned}
 &|Z-z-(S-zV)|\\
 &=\left|z(V-1)-\tfrac x2\left[V^2-1+\sum_i\{g(r_i)-r_i\}-\mu_g\right]\right|\\
 &=\left|\tfrac{z-x}{2}(V^2-1)-\tfrac z2(V-1)^2
              -\tfrac x2\left[\sum_i\{g(r_i)-r_i\}-\mu_g\right]\right|\\
 &\le \tfrac{\delta}{2}\sqrt\delta
       +\tfrac34\,\frac{(V^2-1)^2}{(1+V)^2}
       +\tfrac12|\mu_g|+\tfrac12\sum_i|g(r_i)-r_i|\\
 &\le 4\delta+\tfrac12\sum_i|g(r_i)-r_i|,
\end{aligned}
\]
where $|z-x|\le\delta$, $|z|\le x+\delta<1+\delta<3/2$ and
$|\mu_g|\le\delta$ by \eqref{en:envelope-bias-delta}. For the remaining sum,
$|r_i|\le\kappa\max_{j\in\mathcal A_i}X_j^2$ and
$\max_j|X_j|<(100\kappa^2)^{-1}$ give
\[
\begin{aligned}
 \sum_i|g(r_i)-r_i|
 &\le\sum_i|r_i|\mathbf1_{\{|r_i|>t_-\}}
 \le\kappa\sum_i\sum_{j\in\mathcal A_i\cap\mathcal E_0}X_j^2\\
 &=\kappa\sum_{j\in\mathcal E_0}X_j^2\,|\{i:j\in\mathcal A_i\}|
 \le \kappa^2\sum_{i\in\mathcal E_0}X_i^2 .
\end{aligned}
\]
Substitution in the numerator comparison yields
\[
 \pm\left[S\pm\left(\kappa^2\sum_{i\in\mathcal E_0}X_i^2-\kappa^2\sum_i\e[X_i^2\mathbf1_{\{i\in\mathcal E_0\}}]\right)-zV-(Z-z)\right]
 \ge\tfrac12\,\kappa^2\sum_{i\in\mathcal E_0}X_i^2-8\delta .
\]

For the right sides in \eqref{en:bounded-zhang-events}, $U_\pm\ge0$ and
$V^2\ge3/4$ give $V+U_\pm>0$. Thus
\[
\begin{aligned}
 \pm\{(z\mp18\delta)U_\pm-zV\}
 &=\pm z(U_\pm-V)-18\delta U_\pm\\
 &\le |z|\,|U_\pm-V|-18\delta U_\pm\\
 &=|z|\,\frac{|U_\pm^2-V^2|}{V+U_\pm}-18\delta U_\pm .
\end{aligned}
\]
For the numerator, $V^2=\sum_i\sum_{j\in\mathcal A_i}X_iX_j$.
The positive part is $1$-Lipschitz, so subtracting $X_iX_j$ from each
product in $U_\pm^2$ gives
\[
\begin{aligned}
 &|U_\pm^2-V^2|\\
 &\le\sum_i\sum_{j\in\mathcal A_i}
       \left|\kappa^2\bigl(X_i^2\mathbf1_{\{i\in\mathcal E_0\}}-\e[X_i^2\mathbf1_{\{i\in\mathcal E_0\}}]\bigr)\right|\left|X_j\pm\kappa^2\bigl(X_j^2\mathbf1_{\{j\in\mathcal E_0\}}-\e[X_j^2\mathbf1_{\{j\in\mathcal E_0\}}]\bigr)\right|\\
 &\quad+\sum_i\sum_{j\in\mathcal A_i}|X_i|\left|\kappa^2\bigl(X_j^2\mathbf1_{\{j\in\mathcal E_0\}}-\e[X_j^2\mathbf1_{\{j\in\mathcal E_0\}}]\bigr)\right|.
\end{aligned}
\]
For the two factors needed here,
\[
\begin{aligned}
 \left|\kappa^2\bigl(X_i^2\mathbf1_{\{i\in\mathcal E_0\}}-\e[X_i^2\mathbf1_{\{i\in\mathcal E_0\}}]\bigr)\right|&\le\kappa^2(100\kappa^2)^{-2},\\
 \left|X_j\pm\kappa^2\bigl(X_j^2\mathbf1_{\{j\in\mathcal E_0\}}-\e[X_j^2\mathbf1_{\{j\in\mathcal E_0\}}]\bigr)\right|&\le (100\kappa^2)^{-1}
                    +\kappa^2(100\kappa^2)^{-2}\le 2/(100\kappa^2).
\end{aligned}
\]
Since $|\mathcal A_i|\le\kappa$ and $|\{i:j\in\mathcal A_i\}|\le\kappa$,
the two double sums give
\[
\begin{aligned}
 |U_\pm^2-V^2|
 &\le\frac{3}{100\kappa}\sum_i\left|\kappa^2\bigl(X_i^2\mathbf1_{\{i\in\mathcal E_0\}}-\e[X_i^2\mathbf1_{\{i\in\mathcal E_0\}}]\bigr)\right|\\
 &\le\frac{3}{100\kappa}\left(\kappa^2\sum_{i\in\mathcal E_0}X_i^2+\kappa^2\sum_i\e[X_i^2\mathbf1_{\{i\in\mathcal E_0\}}]\right)\\
 &\le\frac{3}{100\kappa}\left(\kappa^2\sum_{i\in\mathcal E_0}X_i^2+4\delta\right).
\end{aligned}
\]
For the denominator, $\kappa^2\sum_{i\in\mathcal E_0}X_i^2\le1$,
$\kappa\ge1$ and $\delta\le1/16$ give
\[
\begin{aligned}
 |U_\pm^2-V^2|&\le\frac{3(1+4\delta)}{100\kappa}
 \le\frac{3}{100}\left(1+\frac14\right)=\frac{3}{80},\\
 U_\pm^2&\ge V^2-|U_\pm^2-V^2|
 \ge\frac34-\frac{3}{80}=\frac{57}{80}\ge\frac14.
\end{aligned}
\]
Taking square roots yields $U_\pm\ge1/2$, hence $V+U_\pm\ge V+1/2$.
Substituting the numerator and denominator bounds gives
\[
\begin{aligned}
 \pm\{(z\mp18\delta)U_\pm-zV\}
 &\le\frac{3|z|}{100\kappa(V+1/2)}
         \left(\kappa^2\sum_{i\in\mathcal E_0}X_i^2+4\delta\right)
         -18\delta\cdot\tfrac12\\
 &\le\tfrac14\,\kappa^2\sum_{i\in\mathcal E_0}X_i^2-8\delta .
\end{aligned}
\]
Subtracting this threshold bound from the numerator bound leaves at least
\[
 \left(\tfrac12\,\kappa^2\sum_{i\in\mathcal E_0}X_i^2-8\delta\right)
 -\left(\tfrac14\,\kappa^2\sum_{i\in\mathcal E_0}X_i^2-8\delta\right)
 =\tfrac14\,\kappa^2\sum_{i\in\mathcal E_0}X_i^2\ge0 .
\]
Thus the left side minus the right side in \eqref{en:bounded-zhang-events}
is at least $Z-z$ for $\mathcal E_1$ and at most $Z-z$ for $\mathcal E_2$.
On these outcomes $\mathcal E_1\Longrightarrow Z\le z\Longrightarrow\mathcal E_2$,
so both intersections in $I_{61}$ are empty and $I_{61}=0$.

For $I_{62}$, Markov's inequality gives
\[
 I_{62}=\sum_i\p\bigl(|X_i|\ge(100\kappa^2)^{-1}\bigr)
 \le(100\kappa^2)^4\sum_i\e X_i^4
 =10^8\kappa^8 L\le10^8\delta^2 .
\]
For $I_{63}$, $\sum_i\e(X_iY_i)=1$ by \eqref{en:scale-comparison}.
By Chebyshev's inequality, (LD2) and \eqref{en:moment-inputs} of Lemma~\ref{lm:s3-moments},
\[
\begin{aligned}
 I_{63}=\p\!\left(\left|\sum_iX_iY_i-1\right|>\sqrt\delta\right)
 &\le\frac1\delta\,\va\!\left(\sum_iX_iY_i\right)
 \le\frac1\delta\sum_i\sum_{j\in\mathcal N_i}q_iq_j\\
 &\le\frac1\delta\sum_i\sum_{j\in\mathcal N_i}\frac{q_i^2+q_j^2}{2}
 \le\frac{\kappa^3 L}{\delta}\le\delta .
\end{aligned}
\]
For $I_{64}$, Markov's inequality gives
\[
 I_{64}=\p\!\left(\kappa^2\sum_{i\in\mathcal E_0}X_i^2>1\right)
 \le\kappa^2\sum_i\e[X_i^2\mathbf1_{\{i\in\mathcal E_0\}}]
 \le\frac{\kappa^3L}{t_-}\le4\delta .
\]
Hence \eqref{en:bounded-zhang-conditions} yields
\[
 I_6\le I_{61}+I_{62}+I_{63}+I_{64}
 \le 0+10^8\delta^2+\delta+4\delta\le C\delta .
\]

For $I_7$, we must bound
\[
 \max\!\left\{|\p(\mathcal E_2)-\Phi(z+18\delta)|,\,
              |\p(\mathcal E_1)-\Phi(z-18\delta)|\right\}.
\]
In \citet[Theorem~2.1]{zhang2021berryesseen}, make the substitutions
\[
 X_i\ \longmapsto\
 X_i\pm\kappa^2\!\left(X_i^2\mathbf1_{\{i\in\mathcal E_0\}}
                  -\e[X_i^2\mathbf1_{\{i\in\mathcal E_0\}}]\right),
 \qquad V\ \longmapsto\ U_\pm,\qquad y=z\mp18\delta .
\]
By \eqref{en:bounded-zhang-events}, the event $\{S\le yV\}$ in the theorem
is $\mathcal E_1$ with the upper signs and $\mathcal E_2$ with the lower signs.
The bound is uniform in $y\in\mathbb R$, so the lower threshold $z-18\delta$ may be negative.
Each centered summand is a function of $X_i$,
so (LD1) and (LD2) hold and both neighborhood counts are at most
$|\mathcal N_i|\le\kappa$. For the standard deviations, $B=1$ and (LD2) give
\[
\begin{aligned}
 &\left|\sqrt{\va\!\left(S\pm \kappa^2\sum_{i\in\mathcal E_0}X_i^2\right)}-1\right|
 \le\sqrt{\va\!\left(\kappa^2\sum_{i\in\mathcal E_0}X_i^2\right)}\\
 &\quad\le\left(\kappa^4\sum_i\sum_{j\in\mathcal N_i}
           (\e X_i^4\,\e X_j^4)^{1/2}\right)^{1/2}
 \le\left(\kappa^5\sum_i\e X_i^4\right)^{1/2}
 \le\delta .
\end{aligned}
\]
Since $\delta\le1/16$, both standard deviations are at least $1-\delta\ge1/2$.
Substituting this lower bound into the two large-observation terms and the third-moment term gives
\[
\begin{aligned}
 I_7&\le\max_\pm\Bigg\{
       \sum_i\p\!\left(\bigl|X_i\pm\kappa^2\bigl(X_i^2\mathbf1_{\{i\in\mathcal E_0\}}-\e[X_i^2\mathbf1_{\{i\in\mathcal E_0\}}]\bigr)\bigr|>\frac{1}{2\kappa}\right)\\
 &\qquad+600\kappa\sum_i\e\!\left[\begin{aligned}
       &\bigl|X_i\pm\kappa^2\bigl(X_i^2\mathbf1_{\{i\in\mathcal E_0\}}-\e[X_i^2\mathbf1_{\{i\in\mathcal E_0\}}]\bigr)\bigr|^2\\[-2pt]
       &\quad{}\times\mathbf1_{\{\left|X_i\pm\kappa^2\bigl(X_i^2\mathbf1_{\{i\in\mathcal E_0\}}-\e[X_i^2\mathbf1_{\{i\in\mathcal E_0\}}]\bigr)\right|>1/(2\kappa)\}}
       \end{aligned}\right]\\
 &\qquad+18400\kappa^2\!\left(1+4\sum_i\sum_{j\in\mathcal A_i}
       \e\!\left[\begin{aligned}
       &\bigl|X_i\pm\kappa^2\bigl(X_i^2\mathbf1_{\{i\in\mathcal E_0\}}-\e[X_i^2\mathbf1_{\{i\in\mathcal E_0\}}]\bigr)\bigr|\\[-2pt]
       &\quad{}\times\bigl|X_j\pm\kappa^2\bigl(X_j^2\mathbf1_{\{j\in\mathcal E_0\}}-\e[X_j^2\mathbf1_{\{j\in\mathcal E_0\}}]\bigr)\bigr|
       \end{aligned}\right]\right)\\
 &\hspace{70pt}{}\times\sum_i\e\bigl|X_i\pm\kappa^2\bigl(X_i^2\mathbf1_{\{i\in\mathcal E_0\}}-\e[X_i^2\mathbf1_{\{i\in\mathcal E_0\}}]\bigr)\bigr|^3\Bigg\}\\
 &\le C\max_\pm\Bigg\{
    (\kappa^4+\kappa^3)\sum_i\e\left|X_i\pm\kappa^2\bigl(X_i^2\mathbf1_{\{i\in\mathcal E_0\}}-\e[X_i^2\mathbf1_{\{i\in\mathcal E_0\}}]\bigr)\right|^4\\
 &\qquad+\kappa^2\left(1+\kappa\sum_i\e\left|X_i\pm\kappa^2\bigl(X_i^2\mathbf1_{\{i\in\mathcal E_0\}}-\e[X_i^2\mathbf1_{\{i\in\mathcal E_0\}}]\bigr)\right|^2\right)\\
 &\hspace{70pt}{}\times\sum_i\e\left|X_i\pm\kappa^2\bigl(X_i^2\mathbf1_{\{i\in\mathcal E_0\}}-\e[X_i^2\mathbf1_{\{i\in\mathcal E_0\}}]\bigr)\right|^3\Bigg\}.
\end{aligned}
\]
For the second inequality, use $|\mathcal A_i|,|\{j:i\in\mathcal A_j\}|\le\kappa$ and
\[
 \mathbf1_{\{|w|>1/(2\kappa)\}}\le(2\kappa)^4 w^4,\qquad
 w^2\mathbf1_{\{|w|>1/(2\kappa)\}}\le(2\kappa)^2w^4,\qquad
 2|uw|\le u^2+w^2 .
\]
For the fourth, second and third moments in the bound, respectively,
$0\le\kappa^2 X_i^2\mathbf1_{\{i\in\mathcal E_0\}}\le |X_i|/100$ gives
\[
\begin{aligned}
 \left\|X_i\pm\kappa^2\bigl(X_i^2\mathbf1_{\{i\in\mathcal E_0\}}-\e[X_i^2\mathbf1_{\{i\in\mathcal E_0\}}]\bigr)\right\|_p
 &\le\|X_i\|_p+2\kappa^2\|X_i^2\mathbf1_{\{i\in\mathcal E_0\}}\|_p\\
 &\le(1+2/100)\|X_i\|_p,\qquad p=4,2,3 .
\end{aligned}
\]
Hence, by \eqref{en:basic-moments} of Lemma~\ref{lm:s3-moments},
\[
 \begin{aligned}
 &\sum_i\e\left|X_i\pm\kappa^2\bigl(X_i^2\mathbf1_{\{i\in\mathcal E_0\}}-\e[X_i^2\mathbf1_{\{i\in\mathcal E_0\}}]\bigr)\right|^p
\\
 &\qquad\le (1+2/100)^p\sum_i\e|X_i|^p
 \le\begin{cases}
 C L,&p=4,\\
 C D^2,&p=2,\\
 C D\sqrt L,&p=3 .
 \end{cases}
\end{aligned}
\]
Substituting these bounds, using $\sqrt L\le\delta\le1/16$ and
$D^2\le\sqrt{|\JJ|L}$ from \eqref{en:diagonal-moment-comparison}, gives
\[
\begin{aligned}
 I_7&\le C\{(\kappa^4+\kappa^3)L+\kappa^2(1+\kappa D^2)D\sqrt L\}\\
 &\le C\kappa^4(1+\sqrt{|\JJ|L})^{3/2}\sqrt L\le C\delta .
\end{aligned}
\]

For $I_8$,
\[
 I_8=\max_\pm|\Phi(z\pm18\delta)-\Phi(z)|
 =\max_\pm\left|\int_z^{z\pm18\delta}\phi(y)\,dy\right|
 \le18\delta\sup_y\phi(y)=\frac{18\delta}{\sqrt{2\pi}} .
\]
Substituting the three estimates into \eqref{en:bounded-zhang-decomposition} gives
\begin{equation}\label{en:stein-small-cdf}
\begin{aligned}
 |\p(Z\le z)-\Phi(z)|
 &\le I_6+I_7+I_8\\
 &\le C\delta+C\delta+\frac{18\delta}{\sqrt{2\pi}}\le C\delta,
 \qquad |z-x|\le\delta,\quad 0<x<1 .
\end{aligned}
\end{equation}
Evaluating \eqref{en:stein-small-cdf} at $z=z_+$ and $z=z_-$ gives
\[
\begin{aligned}
 |\p(Z>z_+)-\overline\Phi(z_+)|
 &=|\p(Z\le z_+)-\Phi(z_+)|\le C\delta,\\
 |\p(Z>z_-)-\overline\Phi(z_-)|
 &=|\p(Z\le z_-)-\Phi(z_-)|\le C\delta .
\end{aligned}
\]
Since $z\le17x/16<17/16$ at both endpoints,
\begin{equation}\label{en:stein-small-relative-error}
 \left|\frac{\p(Z>z)}{\overline\Phi(z)}-1\right|
 \le\frac{C\delta}{\overline\Phi(z)}
 \le\frac{C\delta}{\overline\Phi(17/16)}\le C(1+x^3)\delta .
\end{equation}

Take $C_8$ to be the maximum of $1024$, $2e^4+4$ and the two coefficients
of $(1+x^3)\delta$ in the final bounds of \eqref{en:stein-large-relative-error}
and \eqref{en:stein-small-relative-error}. Then \eqref{en:direct-relative} holds
in both ranges.
\end{proof}

\subsection{Proof of Remark~\ref{rem:exponential-neighborhood}}
\label{subsec:proof-exponential-neighborhood}

\begin{proof}
Fix $n>10^{25}$ and $\log n\le\kappa\le n^{1/12}$, and put $x=x_n=n^{1/8}$.
For the neighborhood assertions, the blocks and singletons are mutually independent, and
\[
 \mathcal N_i=\mathcal A_i=\mathcal B_i,\qquad
 X_{\mathcal A_i}\ \text{is independent of }X_{\mathcal A_i^c}.
\]
Thus \textup{(LD1)} and \textup{(LD2)} hold with $\max_i|\mathcal N_i|=\kappa$.
For distinct $i,j$ in the same complete block,
$\e(X_iX_j)=\e\xi_b^2=x^2/\lfloor(n+1)/2\rfloor>0$, so \textup{(LD1)} requires $j\in\mathcal A_i$.
For \eqref{eq:s3-scaled-moments}, symmetry and \eqref{eq:rare-block-law} give
\[
\begin{aligned}
 \e X_i&=0,\qquad
 \e|\xi_b|^4=\frac{x^4}{\lfloor(n+1)/2\rfloor^2}\frac{\lfloor(n+1)/2\rfloor^2}{x^4}=1,\\
 B^2&=\va\left(\sum_{i=1}^{\lfloor(n+1)/2\rfloor}X_i+
                  \kappa\sum_{b=1}^{\lfloor n/(2\kappa)\rfloor}\xi_b\right)
 =\lfloor(n+1)/2\rfloor+\left\lfloor\frac{n}{2\kappa}\right\rfloor\frac{\kappa^2x^2}{\lfloor(n+1)/2\rfloor}
 \ge\frac n2 .
\end{aligned}
\]
Hence $\max_i\e|X_i|^4=1\le4B^4/n^2$, as required for $a=4$.

To prove \eqref{eq:rare-block-relative-lower}, write $\overline\Phi=1-\Phi$ and $\phi=\Phi'$, and take
\[
 E_0=\bigcap_b\{\xi_b=0\},\qquad
 E_1=\bigcup_b\left(\left\{\xi_b=\frac{\sqrt{\lfloor(n+1)/2\rfloor}}{x}\right\}
                      \cap\bigcap_{j\ne b}\{\xi_j=0\}\right),
\]
where the block indices range from $1$ to $\lfloor n/(2\kappa)\rfloor$. Since $E_0\cap E_1=\varnothing$,
\begin{equation}\label{eq:two-event-relative-tail}
\begin{aligned}
 \frac{\p(\widetilde T\ge x)}{\overline\Phi(x)}-1
 &\ge\frac{\p(\widetilde T>x,E_0\cup E_1)}{\overline\Phi(x)}-1\\
 &=\left\{\frac{\p(\widetilde T>x,E_0)}{\overline\Phi(x)}-1\right\}
       +\frac{\p(\widetilde T>x,E_1)}{\overline\Phi(x)}.
\end{aligned}
\end{equation}

\emph{The first term in \eqref{eq:two-event-relative-tail}.}
On $E_0$, $r_i=0$ for every $i$, so
\[
 \widetilde V^2=\lfloor(n+1)/2\rfloor,\qquad
 \widetilde T=W:=\frac{\sum_{i=1}^{\lfloor(n+1)/2\rfloor}X_i}{\sqrt{\lfloor(n+1)/2\rfloor}}.
\]
Since $W$ is independent of the block variables,
\[
\begin{aligned}
 \frac{\p(\widetilde T>x,E_0)}{\overline\Phi(x)}-1
 &=\p(E_0)\frac{\p(W>x)}{\overline\Phi(x)}-1\\
 &=-\p(E_0^c)-\p(E_0)\left\{1-\frac{\p(W>x)}{\overline\Phi(x)}\right\}.
\end{aligned}
\]
For the first summand, \eqref{eq:rare-block-law} gives $p=\p(\xi_b\ne0)=x^4/\lfloor(n+1)/2\rfloor^2$ and
\begin{equation}\label{eq:rare-block-none}
 \p(E_0^c)=1-(1-p)^{\lfloor n/(2\kappa)\rfloor}
 \le\left\lfloor\frac{n}{2\kappa}\right\rfloor p
 \le\frac{n}{2\kappa}\frac{\sqrt n}{(n/2)^2}
 =\frac{2}{\kappa\sqrt n}.
\end{equation}

For the second summand, take $1\le t\le x$ and let $\Delta=2/\sqrt{\lfloor(n+1)/2\rfloor}$
be the lattice spacing of $W$. With $z$ ranging over the lattice points,
\[
\begin{aligned}
 \frac{\p(W>t)}{\overline\Phi(t)}
 &\ge\frac{1}{\overline\Phi(t)}\sum_{t<z\le2x}\p(W=z)\\
 &\ge\min_{t<z\le2x}\frac{\p(W=z)}{\Delta\phi(z)}
       \;\frac{\sum_{t<z\le2x}\Delta\phi(z)}{\overline\Phi(t)}.
\end{aligned}
\]
For the first factor, put $u=z/\sqrt{\lfloor(n+1)/2\rfloor}$ and
$I(u)=\{(1+u)\log(1+u)+(1-u)\log(1-u)\}/2$.
For $0\le z\le2x$ we have $0\le u\le1/2$. Taking Stirling's lower bound for the
numerator factorial and its upper bound for each denominator factorial gives
\begin{align*}
 \p(W=z)
 &=2^{-\lfloor(n+1)/2\rfloor}
   \frac{\lfloor(n+1)/2\rfloor!}
        {\bigl(\lfloor(n+1)/2\rfloor(1+u)/2\bigr)!\,\bigl(\lfloor(n+1)/2\rfloor(1-u)/2\bigr)!}\\
 &\ge 2^{-\lfloor(n+1)/2\rfloor}\sqrt{2\pi\lfloor(n+1)/2\rfloor}
         \left(\frac{\lfloor(n+1)/2\rfloor}{e}\right)^{\lfloor(n+1)/2\rfloor}\\
 &\quad{}\times
    \frac{\exp\{-1/(6\lfloor(n+1)/2\rfloor(1+u))\}}
         {\sqrt{\pi\lfloor(n+1)/2\rfloor(1+u)}
          \left(\frac{\lfloor(n+1)/2\rfloor(1+u)}{2e}\right)^{\lfloor(n+1)/2\rfloor(1+u)/2}}\\
 &\quad{}\times
    \frac{\exp\{-1/(6\lfloor(n+1)/2\rfloor(1-u))\}}
         {\sqrt{\pi\lfloor(n+1)/2\rfloor(1-u)}
          \left(\frac{\lfloor(n+1)/2\rfloor(1-u)}{2e}\right)^{\lfloor(n+1)/2\rfloor(1-u)/2}}\\
 &=\frac{2(1+u)^{-\lfloor(n+1)/2\rfloor(1+u)/2}(1-u)^{-\lfloor(n+1)/2\rfloor(1-u)/2}}
        {\sqrt{2\pi\lfloor(n+1)/2\rfloor}\sqrt{1-u^2}}\\
 &\quad{}\times \exp\left\{-\frac{1}{3\lfloor(n+1)/2\rfloor(1-u^2)}\right\}\\
 &=\frac{2}{\sqrt{2\pi\lfloor(n+1)/2\rfloor}\sqrt{1-u^2}}\\
 &\quad{}\times\exp\left\{-\lfloor(n+1)/2\rfloor I(u)-\frac{1}{3\lfloor(n+1)/2\rfloor(1-u^2)}\right\}.
\end{align*}
Since $\Delta\phi(z)=2e^{-\lfloor(n+1)/2\rfloor u^2/2}/\sqrt{2\pi\lfloor(n+1)/2\rfloor}$, division gives
\[
 \frac{\p(W=z)}{\Delta\phi(z)}
 \ge\frac{1}{\sqrt{1-u^2}}
       \exp\left\{-\lfloor(n+1)/2\rfloor\{I(u)-u^2/2\}
                    -\frac{1}{3\lfloor(n+1)/2\rfloor(1-u^2)}\right\}.
\]
Using $3(1-u^2)\ge1$ and
\[
 0\le I(u)-u^2/2
 =\int_0^u(u-v)\frac{v^2}{1-v^2}\,dv
 \le\frac43\int_0^u(u-v)v^2\,dv=\frac{u^4}{9}\le u^4,
\]
we obtain, for $t<z\le2x$,
\[
 \frac{\p(W=z)}{\Delta\phi(z)}
 \ge\exp\left\{-\lfloor(n+1)/2\rfloor u^4-\frac{1}{\lfloor(n+1)/2\rfloor}\right\}
 =\exp\left\{-\frac{z^4+1}{\lfloor(n+1)/2\rfloor}\right\}.
\]
Consequently,
\begin{equation}\label{eq:rademacher-lattice-mass}
 \min_{t<z\le2x}\frac{\p(W=z)}{\Delta\phi(z)}
 \ge\exp\left\{-\frac{16x^4+1}{\lfloor(n+1)/2\rfloor}\right\}.
\end{equation}

For the second factor, monotonicity of $\phi$ on $[0,\infty)$ gives
\[
\begin{aligned}
 \frac{\sum_{t<z\le2x}\Delta\phi(z)}{\overline\Phi(t)}
 &\ge\frac{\sum_{t<z\le2x}\int_z^{z+\Delta}\phi(v)\,dv}{\overline\Phi(t)}
 \ge\frac{\int_{t+\Delta}^{2x}\phi(v)\,dv}{\overline\Phi(t)}\\
 &=1-\frac{\int_t^{t+\Delta}\phi(v)\,dv}{\overline\Phi(t)}
     -\frac{\overline\Phi(2x)}{\overline\Phi(t)}.
\end{aligned}
\]
By Mills' inequality, the first fraction is at most
$\Delta\phi(t)/\overline\Phi(t)\le\Delta(t+1/t)\le\Delta(x+1)$.
For the last fraction, use
\begin{equation}\label{eq:normal-tail-translation}
 \overline\Phi(t+s)=\int_t^\infty e^{-sv-s^2/2}\phi(v)\,dv
 \le e^{-ts-s^2/2}\overline\Phi(t),\qquad s,t\ge0.
\end{equation}
Taking $s=2x-t$ gives $\overline\Phi(2x)/\overline\Phi(t)
\le e^{-(4x^2-t^2)/2}\le e^{-3x^2/2}$.
Combining the two factors using \eqref{eq:rademacher-lattice-mass} and $1-e^{-v}\le v$ for $v\ge0$ yields
\begin{equation}\label{eq:rademacher-lattice-tail}
\begin{aligned}
 1-\frac{\p(W>t)}{\overline\Phi(t)}
 &\le\frac{16x^4+1}{\lfloor(n+1)/2\rfloor}+\Delta(x+1)+e^{-3x^2/2}\\
 &\le(34+4\sqrt 2+1)n^{-3/8}<50n^{-3/8},\qquad 1\le t\le x .
\end{aligned}
\end{equation}
The last line uses $\lfloor(n+1)/2\rfloor\ge n/2$, $\Delta\le2\sqrt{2/n}$ and $e^{-3x^2/2}\le x^{-3}=n^{-3/8}$.
Thus \eqref{eq:rare-block-none} and \eqref{eq:rademacher-lattice-tail} at $t=x$ give
\[
 \frac{\p(\widetilde T>x,E_0)}{\overline\Phi(x)}-1
 \ge-\frac{2}{\kappa\sqrt n}-50n^{-3/8}.
\]

\emph{The second term in \eqref{eq:two-event-relative-tail}.}
On $E_1$, $S/\sqrt{\lfloor(n+1)/2\rfloor}=W+\kappa/x$ and $\widetilde V$ has the
same value whichever block is nonzero. Writing $y$ for the value of
$x\widetilde V/\sqrt{\lfloor(n+1)/2\rfloor}-\kappa/x$ on $E_1$, we have
\[
\begin{aligned}
 \frac{\p(\widetilde T>x,E_1)}{\overline\Phi(x)}
 &=\frac{\p(W>y,E_1)}{\overline\Phi(x)}
 =\p(E_1)\,\frac{\p(W>y)}{\overline\Phi(y)}
             \,\frac{\overline\Phi(y)}{\overline\Phi(x)} .
\end{aligned}
\]
For $\p(E_1)$, the block law \eqref{eq:rare-block-law} and \eqref{eq:rare-block-none} give
\begin{equation}\label{eq:rare-block-one}
\begin{aligned}
 \p(E_1)
 &=\left\lfloor\frac{n}{2\kappa}\right\rfloor\frac p2(1-p)^{\lfloor n/(2\kappa)\rfloor-1}\\
 &\ge\left(\frac{n}{2\kappa}-1\right)
       \frac{\sqrt n}{2\lfloor(n+1)/2\rfloor^2}\left(1-\frac{2}{\kappa\sqrt n}\right)\\
 &\ge\frac{(1-2\kappa/n)(1+1/n)^{-2}}{\kappa\sqrt n}
       \left(1-\frac{2}{\kappa\sqrt n}\right)
 \ge\frac{0.99}{\kappa\sqrt n}.
\end{aligned}
\end{equation}

For the two tail ratios, we compute $y$. On $E_1$, trimming removes the $\kappa$
squares equal to $\lfloor(n+1)/2\rfloor/x^2>1$ and $\lceil\sqrt n\rceil-\kappa$ unit squares. Hence
\[
 \tau_1=\frac{\lfloor(n+1)/2\rfloor-\lceil\sqrt n\rceil+\kappa}{\sqrt n}
 \le\frac{\lfloor(n+1)/2\rfloor}{\sqrt n}
 <\frac{(\kappa-1)\lfloor(n+1)/2\rfloor}{x^2}.
\]
The rightmost quantity equals $r_i$ in the nonzero block, while $r_i=0$ elsewhere.
It follows from \eqref{eq:s3-trimmed-cutoff} that
\[
 \widetilde V^2=\lfloor(n+1)/2\rfloor+\frac{\kappa\lfloor(n+1)/2\rfloor}{x^2}+\kappa\tau_1 .
\]
Substitution in $y$ and $\sqrt{1+u}\le1+u/2$ give
\begin{equation}\label{eq:rare-block-shifted-threshold}
\begin{aligned}
 1<x(1-n^{-1/6})\le x-\frac{\kappa}{x}
 &\le y=x\sqrt{1+\frac{\kappa}{x^2}+\frac{\kappa\tau_1}{\lfloor(n+1)/2\rfloor}}
             -\frac{\kappa}{x}\\
 &\le x-\frac{\kappa}{2x}\left(1-\frac{x^2}{\sqrt n}\right)\le x .
\end{aligned}
\end{equation}
Thus \eqref{eq:rademacher-lattice-tail} at $t=y$ gives
$\p(W>y)/\overline\Phi(y)\ge1-50n^{-3/8}$.
For the normal tail ratio, squaring the upper bound in \eqref{eq:rare-block-shifted-threshold} gives
\[
\begin{aligned}
 y^2
 &\le x^2-\kappa\left(1-\frac{x^2}{\sqrt n}\right)
       +\frac{\kappa^2}{4x^2}\left(1-\frac{x^2}{\sqrt n}\right)^2\\
 &\le x^2-\kappa+n^{-1/6}+\tfrac14 n^{-1/12}
 < x^2-\kappa+0.003 .
\end{aligned}
\]
By \eqref{eq:normal-tail-translation} at $t=y$ and $s=x-y$,
\[
 \frac{\overline\Phi(y)}{\overline\Phi(x)}
 \ge e^{(x^2-y^2)/2}\ge e^{(\kappa-0.003)/2}>0.99e^{\kappa/2}.
\]
Multiplying the two tail ratios and \eqref{eq:rare-block-one} yields
\[
 \frac{\p(\widetilde T>x,E_1)}{\overline\Phi(x)}
 \ge 0.99^2(1-50n^{-3/8})\,\frac{e^{\kappa/2}}{\kappa\sqrt n}.
\]

Substituting the two event bounds in \eqref{eq:two-event-relative-tail} gives
\[
\begin{aligned}
 \frac{\p(\widetilde T\ge x)}{\overline\Phi(x)}-1
 &\ge\frac{e^{\kappa/2}}{\kappa\sqrt n}
 \left\{0.99^2(1-50n^{-3/8})-50\kappa n^{1/8}e^{-\kappa/2}-2e^{-\kappa/2}\right\}\\
 &\ge\frac{e^{\kappa/2}}{\kappa\sqrt n}
 \left\{0.99^2(1-50n^{-3/8})-50(\log n)n^{-3/8}-2n^{-1/2}\right\}\\
 &\ge 0.9\,\frac{e^{\kappa/2}}{\kappa\sqrt n}.
\end{aligned}
\]
Here $\kappa e^{-\kappa/2}\le(\log n)n^{-1/2}$ since $\kappa\ge\log n>2$,
and $(\log n)n^{-3/8}$ decreases for $n\ge10^{25}$.
Finally, $(1+x^3)e^{-3\kappa/8}\le(1+n^{3/8})n^{-3/8}=1+n^{-3/8}$, so
\[
 \frac{\p(\widetilde T\ge x_n)}{1-\Phi(x_n)}-1
 \ge\frac{0.9}{1+n^{-3/8}}\frac{1+x_n^3}{\sqrt n}\frac{e^{\kappa/8}}{\kappa}
 \ge\frac12\,\frac{1+x_n^3}{\sqrt n}\frac{e^{\kappa/8}}{\kappa}.\qedhere
\]
\end{proof}

\subsection{Proof of Remark~\ref{rem:fourth-moment-sharpness}}
\label{subsec:proof-fourth-moment-sharpness}

\begin{proof}
Distinct pairs $(X_{2k-1},X_{2k})$ are independent, so \textup{(LD1)} and \textup{(LD2)} hold with $\mathcal N_{2k-1}=\mathcal N_{2k}=\{2k-1,2k\}$ and $\kappa=2$. Since $|\varepsilon_k|=1$ and $\p(A_k>1)=1$, we have $|X_{2k-1}|=|X_{2k}|=A_k>1$ a.s. For $0<p<4$ and $1\le i\le n$,
\[
 \e|X_i|^p = \e A_1^p = 1 + p\int_1^\infty u^{p-5}(1+\log u)\,du
 = 1 + \frac{p}{4-p} + \frac{p}{(4-p)^2},
\]
which gives $\e A_1^2=5/2$, $\e A_1^3=7$, $B^2=\va\bigl(2\sum_{k=1}^m\varepsilon_k A_k\bigr)=4m\e A_1^2=5n$, and $\max_{1\le i\le n}\e|X_i|^p=(\e A_1^p/5^{p/2})B^p/n^{p/2}$. Moreover, for every $M>1$,
\[
\begin{aligned}
 \e\bigl[\min(A_1,M)^4\bigr]
 &= 4\int_0^M u^3\p(A_1>u)\,du
  = 1 + 4\int_1^M u^{-1}(1+\log u)\,du\\
 &= 1 + 4\log M + 2(\log M)^2,
\end{aligned}
\]
so letting $M\to\infty$ gives $\e|X_i|^4=\e A_1^4=\infty$ for every $1\le i\le n$ by the monotone convergence theorem.

Fix an even integer $n=2m\ge e^{10^5}$. Since $X_{2k-1}^2=X_{2k}^2=A_k^2\ge1$ and $r_{2k-1}=r_{2k}=A_k^2$, by \eqref{eq:s3-trimmed-cutoff} both $\tau=n^{-1/2}\sum_{i\in\mathcal I}X_i^2$ and
\[
 \widetilde V^2
 = 2\sum_{k=1}^m\bigl\{A_k^2+\min(A_k^2,\tau)\bigr\}
 = 4\sum_{k=1}^m A_k^2 - 2\sum_{k=1}^m(A_k^2-\tau)_+
 \in\left(0,\,4\sum_{k=1}^m A_k^2\right]
\]
depend only on $(A_1,\ldots,A_m)$. Applying the Berry--Esseen inequality with constant $0.56$ \citep{Shevtsova2010} conditionally on $(A_1,\ldots,A_m)$ and using $\Phi'(u)\ge\Phi'(1)$ on $[0,1]$, we obtain
\[
\begin{aligned}
 &\frac{\p(\widetilde T\ge1)}{1-\Phi(1)}-1\\
 &\quad=\frac{1}{1-\Phi(1)}\,\e\!\left[\p\!\left(\frac{\sum_{k=1}^m\varepsilon_k A_k}{\bigl(\sum_{k=1}^m A_k^2\bigr)^{1/2}}\ge\frac{\widetilde V}{2\bigl(\sum_{k=1}^m A_k^2\bigr)^{1/2}}\,\middle|\,A_1,\ldots,A_m\right)-\bigl(1-\Phi(1)\bigr)\right]\\
 &\quad\ge\frac{1}{1-\Phi(1)}\left\{\e\!\left[\Phi(1)-\Phi\!\left(\frac{\widetilde V}{2\bigl(\sum_{k=1}^m A_k^2\bigr)^{1/2}}\right)\right]-0.56\,\e\!\left[\frac{\sum_{k=1}^m A_k^3}{\bigl(\sum_{k=1}^m A_k^2\bigr)^{3/2}}\right]\right\}\\
 &\quad=\frac{1}{1-\Phi(1)}\left\{\e\!\int_{\widetilde V/\{2(\sum_{k=1}^m A_k^2)^{1/2}\}}^{1}\Phi'(u)\,du-0.56\,\e\!\left[\frac{\sum_{k=1}^m A_k^3}{\bigl(\sum_{k=1}^m A_k^2\bigr)^{3/2}}\right]\right\}\\
 &\quad\ge\frac{1}{1-\Phi(1)}\left\{\Phi'(1)\,\e\!\left[1-\frac{\widetilde V}{2\bigl(\sum_{k=1}^m A_k^2\bigr)^{1/2}}\right]-0.56\,\e\!\left[\frac{\sum_{k=1}^m A_k^3}{\bigl(\sum_{k=1}^m A_k^2\bigr)^{3/2}}\right]\right\}\\
 &\quad=:\frac{\Phi'(1)\,I_1 - 0.56\,I_2}{1-\Phi(1)}.
\end{aligned}
\]

\emph{For $I_1$.} Since $|\mathcal I|=\lfloor n-\sqrt n\rfloor\le n-2$, we have $\tau\le\frac{1}{\sqrt n}\sum_{i\notin\{2k-1,2k\}}X_i^2=\frac{2}{\sqrt n}\sum_{j\ne k}A_j^2$ for each $1\le k\le m$. Together with $\widetilde V\le2\bigl(\sum_{j=1}^m A_j^2\bigr)^{1/2}$, $9\sqrt n\le n/4$, independence, and Markov's inequality, this gives
\[
\begin{aligned}
 I_1
 &=\e\!\left[\frac{4\sum_{k=1}^m A_k^2-\widetilde V^2}{2\bigl(\sum_{j=1}^m A_j^2\bigr)^{1/2}\Bigl\{2\bigl(\sum_{j=1}^m A_j^2\bigr)^{1/2}+\widetilde V\Bigr\}}\right]\\
 &\ge\frac{1}{4}\sum_{k=1}^m\e\!\left[\frac{(A_k^2-\tau)_+}{\sum_{j=1}^m A_j^2}\right]\\
 &\ge\frac{1}{4}\sum_{k=1}^m\e\!\left[\frac{A_k^2-\frac{2}{\sqrt n}\sum_{j\ne k}A_j^2}{A_k^2+\sum_{j\ne k}A_j^2}\,\ind_{\{A_k>3n^{1/4},\ \sum_{j\ne k}A_j^2\le2n\}}\right]\\
 &\ge\frac{1}{4}\sum_{k=1}^m\frac{9\sqrt n-4\sqrt n}{9\sqrt n+2n}\,\p\!\left(A_k>3n^{1/4},\ \sum_{j\ne k}A_j^2\le2n\right)\\
 &\ge\frac{5\sqrt n}{18}\,\p(A_1>3n^{1/4})\,\p\!\left(\sum_{j=2}^m A_j^2\le2n\right)\\
 &\ge\frac{5\sqrt n}{18}\,(3n^{1/4})^{-4}\bigl\{1+\log(3n^{1/4})\bigr\}\!\left(1-\frac{(m-1)\e A_1^2}{2n}\right)\\
 &>\frac{5\sqrt n}{18}\cdot\frac{\log n}{324n}\cdot\frac{3}{8}
 =\frac{5\log n}{15552\sqrt n}.
\end{aligned}
\]

\emph{For $I_2$.} Since $A_k\ge1$ and $\e A_1^3=7$,
\[
 I_2
 =\e\!\left[\frac{\sum_{k=1}^m A_k^3}{\bigl(\sum_{k=1}^m A_k^2\bigr)^{3/2}}\right]
 \le\frac{1}{m^{3/2}}\sum_{k=1}^m\e A_k^3
 =\frac{7}{\sqrt m}
 =\frac{7\sqrt2}{\sqrt n}.
\]

Substituting the bounds for $I_1$ and $I_2$ and using $\Phi'(1)>0.24$, $1-\Phi(1)<0.2$, and $\log n\ge10^5$, we obtain
\[
\begin{aligned}[b]
 \frac{\p(\widetilde T\ge1)}{1-\Phi(1)}-1
 &\ge\frac{1}{1-\Phi(1)}\left(\frac{5\Phi'(1)\log n}{15552\sqrt n}-\frac{0.56\times7\sqrt2}{\sqrt n}\right)\\
 &\ge\frac{1}{1-\Phi(1)}\left(\frac{1}{12960}-\frac{5.55}{10^5}\right)\frac{\log n}{\sqrt n}
 \ge10^{-4}\frac{\log n}{\sqrt n}.
\end{aligned}\qedhere
\]
\end{proof}

\section{Proofs of applications}\label{sec:application-proofs}

\subsection{Proof of Theorem~\ref{cor:s4-m-dependent}}

\begin{proof}
We apply \eqref{eq:s3-trimmed-cmd} of Corollary~\ref{cor:s3-trimmed} to both tails. Assumption
\eqref{eq:s4-moment} supplies its fourth-moment condition. It remains to verify
the local independence conditions and determine $\kappa$. Take
\[
 \mathcal A_i=\{j\in\mathcal J:|j-i|\le m\},\qquad
 \mathcal B_i=\{j\in\mathcal J:|j-i|\le2m\}.
\]
The distances from $i$ to each index in $\mathcal A_i^c$ and from each
index in $\mathcal A_i$ to each index in $\mathcal B_i^c$ exceed $m$.
Thus $m$-dependence gives \textup{(LD1)} and \textup{(LD2)}. Moreover,
\[
 j\in\mathcal N_i
 \ \Longrightarrow\ \mathcal B_i\cap\mathcal B_j\ne\varnothing
 \ \Longrightarrow\ |i-j|\le4m,\qquad
 |\mathcal N_i|\le8m+1 .
\]
Substituting $\kappa=8m+1$ in \eqref{en:cor-constants} gives
\[
\begin{aligned}
 \theta &= (8m+1)^4e^{3(8m+1)}\sqrt a(1+\sqrt a)^{3/2},\\
 \theta^{1/3} &= (8m+1)^{4/3}e^{8m+1}a^{1/6}(1+\sqrt a)^{1/2}.
\end{aligned}
\]
Using $\theta$ in the error bound and $\theta^{1/3}$ in the range of
\eqref{eq:s3-trimmed-cmd} of Corollary~\ref{cor:s3-trimmed} gives
\eqref{eq:s4-clipped-cmd} and its left-tail counterpart.
\end{proof}

\subsection{Proof of Example~\ref{ex:s4-heavy-ma}}
\label{subsec:proof-heavy-ma}

\begin{proof}
\emph{The corrected statistic $\widetilde T$.}
Since $X_i=\eta_{i-1}+\eta_i$, the sequence is centered and $1$-dependent.
To verify the moment properties and \eqref{eq:s4-moment}, note that by
\eqref{eq:s4-heavy-law}--\eqref{eq:s4-heavy-model},
\begin{align*}
 B^2
 &=\va\left(\eta_0+2\sum_{i=1}^{n-1}\eta_i+\eta_n\right)
 =(4n-2)\sigma^2\ge n,
 \qquad \sigma^2=\frac{\zeta(4)}{2\zeta(6)}>\frac12,\\
 \frac{n^2}{B^4}\max_{1\le i\le n}\e|X_i|^4
 &\le\frac{8n^2}{B^4}\max_{1\le i\le n}
       \{\e|\eta_{i-1}|^4+\e|\eta_i|^4\}
 \le16\,\e|\eta_0|^4
 =16\,\frac{\zeta(2)}{2\zeta(6)}<16 .
\end{align*}
Here $\zeta(2)=\pi^2/6<2$ and $\zeta(6)>1$, which also shows that
$\e|X_i|^4\le16\,\e|\eta_0|^4<16$. Moreover, by \eqref{eq:s4-heavy-law}
and independence of $\eta_{i-1}$ and $\eta_i$,
\[
 \e|\eta_i|^5=\frac{1}{2\zeta(6)}\sum_{k=1}^\infty k^{-1}=\infty,
 \qquad
 \e|X_i|^5\ge\e\bigl(|\eta_i|^5\ind_{\{\eta_{i-1}=0\}}\bigr)=\frac12\,\e|\eta_i|^5=\infty .
\]
For $m=1$ and $a=16$, $\theta$ is an absolute constant exceeding $1$, so
$C_2\theta^{1/3}\le C_2\theta$. Taking the absolute constant $C_3=C_2\theta$ in
\eqref{eq:s4-clipped-cmd} of Theorem~\ref{cor:s4-m-dependent} gives
\[
 \left|\frac{\p(\widetilde T\ge x)}{1-\Phi(x)}-1\right|
 \le C_3\frac{1+x^3}{\sqrt n},\qquad
 0<x\le\frac{n^{1/6}}{C_3}.
\]
In particular, at $x_n=n^{1/8}$,
\[
 \frac{C_3x_n}{n^{1/6}}=C_3n^{-1/24}\longrightarrow0,\qquad
 C_3\frac{1+x_n^3}{\sqrt n}=C_3(n^{-1/2}+n^{-1/8})\longrightarrow0 .
\]

\emph{The untruncated statistic $T$.}
For a lower bound on $\p(T\ge x_n)/(1-\Phi(x_n))$, put $\ell_n=\lceil n^{3/4}\rceil$
and take the event
\[
 \mathcal F_n=\bigl\{\eta_0=\eta_5=\eta_9=\eta_{10}=0,\quad
 (\eta_1,\eta_2,\eta_3,\eta_4,\eta_6,\eta_7,\eta_8)
   =\ell_n(1,-2,2,-1,1,-1,1)\bigr\}.
\]
On $\{S\ge\ell_n,\ 2n\sigma^2\le\sum_iX_iY_i\le6n\sigma^2\}$, we have
$V>0$ and $T\ge\ell_n/\sqrt{6n\sigma^2}\ge n^{1/4}/\sqrt{6\sigma^2}>x_n$
for all sufficiently large $n$. Hence
\begin{equation}\label{eq:ma-counter-tail-product}
\begin{aligned}
 \frac{\p(T\ge x_n)}{1-\Phi(x_n)}
 &\ge\frac{\p\bigl(\mathcal F_n,\ S\ge\ell_n,\
                  2n\sigma^2\le\sum_iX_iY_i\le6n\sigma^2\bigr)}{1-\Phi(x_n)}\\
 &=\frac{\p(\mathcal F_n)}{1-\Phi(x_n)}
   \,\p\left(S\ge\ell_n,\ 2n\sigma^2\le\sum_iX_iY_i\le6n\sigma^2
             \,\middle|\,\mathcal F_n\right).
\end{aligned}
\end{equation}

For $\p(\mathcal F_n)$, independence, \eqref{eq:s4-heavy-law} and
$\ell_n\le2n^{3/4}$ give
\begin{equation}\label{eq:s4-counter-event-probability}
\begin{aligned}
 \p(\mathcal F_n)
 &=\left(\frac12\right)^4
   \left(\frac{\ell_n^{-6}}{4\zeta(6)}\right)^5
   \left(\frac{(2\ell_n)^{-6}}{4\zeta(6)}\right)^2\\
 &=\frac{\ell_n^{-42}}{2^{16}(4\zeta(6))^7}
 \ge\frac{n^{-63/2}}{2^{58}(4\zeta(6))^7}.
\end{aligned}
\end{equation}

For the conditional probability in \eqref{eq:ma-counter-tail-product},
\[
\begin{aligned}
 &\p\left(S\ge\ell_n,\ 2n\sigma^2\le\sum_i X_iY_i\le6n\sigma^2
              \,\middle|\,\mathcal F_n\right)\\
 &\qquad\ge 1-\p(S<\ell_n\mid\mathcal F_n)
        -\p\left(\left|\sum_iX_iY_i-4n\sigma^2\right|>2n\sigma^2
                    \,\middle|\,\mathcal F_n\right).
\end{aligned}
\]
For the first error, on $\mathcal F_n$,
\[
 (X_1,\ldots,X_{10})=\ell_n(1,-1,0,1,-1,1,0,0,1,0),\qquad
 S=2\ell_n+2\sum_{i=11}^{n-1}\eta_i+\eta_n .
\]
The innovations $\eta_{11},\ldots,\eta_n$ are independent of $\mathcal F_n$.
Chebyshev's inequality therefore gives
\[
 \p(S<\ell_n\mid\mathcal F_n)
 =\p\left(2\sum_{i=11}^{n-1}\eta_i+\eta_n<-\ell_n\right)
 \le\frac{(4n-43)\sigma^2}{\ell_n^2}
 \le\frac{4\sigma^2}{\sqrt n}.
\]

For the second error, the displayed values of $X_1,\ldots,X_{10}$ give
\[
 \sum_{i=1}^{10}X_i^2+2\sum_{i=1}^{9}X_iX_{i+1}
      =6\ell_n^2-6\ell_n^2=0,\qquad X_{10}X_{11}=0 .
\]
Thus, by \eqref{eq:s4-local-sums}, on $\mathcal F_n$,
\[
 \sum_iX_iY_i=\sum_{i=11}^nX_iY_i
             =\sum_{i=11}^nX_i^2+2\sum_{i=11}^{n-1}X_iX_{i+1}.
\]
Since $X_{11}=\eta_{11}$ on $\mathcal F_n$, the conditional mean is
\begin{equation}\label{eq:ma-counter-rest-moments}
 \e\left(\sum_iX_iY_i\,\middle|\,\mathcal F_n\right)
 =\sigma^2+2(n-11)\sigma^2+2(n-11)\sigma^2=(4n-43)\sigma^2 .
\end{equation}
Centering at \eqref{eq:ma-counter-rest-moments} and applying Chebyshev's inequality
gives, for $n\ge43$,
\[
\begin{aligned}
 &\p\left(\left|\sum_iX_iY_i-4n\sigma^2\right|>2n\sigma^2
                     \,\middle|\,\mathcal F_n\right)\\
 &\qquad\le\p\left(\left|\sum_iX_iY_i-(4n-43)\sigma^2\right|>(2n-43)\sigma^2
                     \,\middle|\,\mathcal F_n\right)
 \le\frac{\va\bigl(\sum_{i=11}^nX_iY_i\,\big|\,\mathcal F_n\bigr)}{n^2\sigma^4}.
\end{aligned}
\]
To bound this variance, note that $X_iY_i$ depends only on innovations with indices
between $i-2$ and $i+1$. Conditional on $\mathcal F_n$, the terms at $i,j\ge11$
are independent when $|i-j|>3$. Hence
\[
\begin{aligned}
 \va\left(\sum_{i=11}^nX_iY_i\,\middle|\,\mathcal F_n\right)
 &=\sum_{\substack{11\le i,j\le n\\|i-j|\le3}}
       \operatorname{Cov}(X_iY_i,X_jY_j\mid\mathcal F_n)\\
 &\le 7n\max_{11\le i\le n}\e(X_i^2Y_i^2\mid\mathcal F_n).
\end{aligned}
\]
For $i\ge11$, $Y_i$ has at most three summands and $X_{10}=0$ on $\mathcal F_n$, so
\[
\begin{aligned}
 \e(X_i^2Y_i^2\mid\mathcal F_n)
 &\le3\sum_{\substack{j\in\mathcal J\\|j-i|\le1}}
        \e(X_i^2X_j^2\mid\mathcal F_n)\\
 &\le9\max_{11\le j\le n}\e(X_j^4\mid\mathcal F_n)
 \le9\cdot16\,\e|\eta_0|^4 .
\end{aligned}
\]
Substituting both error bounds gives
\begin{equation}\label{eq:s4-counter-rest-probability}
\begin{aligned}
 &\p\left(S\ge\ell_n,\ 2n\sigma^2\le\sum_iX_iY_i\le6n\sigma^2
                \,\middle|\,\mathcal F_n\right)\\
 &\qquad\ge1-\frac{4\sigma^2}{\sqrt n}
            -\frac{7\cdot9\cdot16\,\e|\eta_0|^4}{n\sigma^4}
 \longrightarrow1.
\end{aligned}
\end{equation}
Finally, insert \eqref{eq:s4-counter-event-probability} and
\eqref{eq:s4-counter-rest-probability} in \eqref{eq:ma-counter-tail-product}.
For all sufficiently large $n$, the conditional probability is at least $1/2$.
Using $1-\Phi(x_n)\le e^{-x_n^2/2}/(\sqrt{2\pi}\,x_n)$ gives
\[
 \frac{\p(T\ge x_n)}{1-\Phi(x_n)}
 \ge\frac{n^{-63/2}}{2^{59}(4\zeta(6))^7\{1-\Phi(x_n)\}}
 \ge\frac{\sqrt{2\pi}}{2^{59}(4\zeta(6))^7}\,
       n^{-63/2+1/8}e^{n^{1/4}/2}\longrightarrow\infty .\qedhere
\]
\end{proof}

\subsection{Proof of Theorem~\ref{cor:bonf-mean}}
\label{subsec:proof-bonf-mean}

\begin{proof}
Let $z=\Phi^{-1}(1-\alpha/(2p))$. By \eqref{eq:bonf-stat}, the interval
in \eqref{eq:bonf-ci} for $\mu_j$ is
\[
 I_{nj}=\left[\bar Z_j-\frac{z}{n}\widetilde V_{nj}(\bar Z_j),\;
               \bar Z_j+\frac{z}{n}\widetilde V_{nj}(\bar Z_j)\right],
 \qquad j=1,\ldots,p.
\]
By the union bound,
\begin{equation}\label{eq:bonf-union}
\begin{aligned}
 1-\p\left(\bigcap_{j=1}^p\{\mu_j\in I_{nj}\}\right)
 &=\p\left(\bigcup_{j=1}^p\{\mu_j\notin I_{nj}\}\right)\\
 &\le\sum_{j=1}^p\p(\mu_j\notin I_{nj})
 =\sum_{j=1}^p\p\bigl(|S_{nj}(\mu_j)|>z\widetilde V_{nj}(\bar Z_j)\bigr).
\end{aligned}
\end{equation}
Fix $j$ and write $x_i=Z_{ij}-\mu_j$, $S=S_{nj}(\mu_j)=n(\bar Z_j-\mu_j)$ and
$B^2=\va(S)$. By \eqref{eq:bonf-uniform},
\[
 B^2\ge bn,\qquad \max_i\e|x_i|^4\le M\le\frac{aB^4}{n^2},
 \qquad a=M/b^2.
\]
To compare the denominators at $\bar Z_j$ and $\mu_j$, take
\begin{equation}\label{eq:bonf-good-event}
 \mathcal G_j=\left\{0<\sqrt n\,\tau_{nj}(\mu_j)\le(1+\sqrt a)B^2,\
                   \widetilde V_{nj}(\mu_j)\ge B/2\right\}.
\end{equation}
The $j$th summand in \eqref{eq:bonf-union} satisfies
\begin{equation}\label{eq:bonf-coordinate-split}
 \p\bigl(|S|>z\widetilde V_{nj}(\bar Z_j)\bigr)
 \le\p\bigl(|S|>z\widetilde V_{nj}(\bar Z_j),\,\mathcal G_j\bigr)
       +\p(\mathcal G_j^c).
\end{equation}

\emph{For the first probability in \eqref{eq:bonf-coordinate-split}.}
To apply Corollary~\ref{cor:s3-trimmed} to $|\widetilde T_{nj}(\mu_j)|$ at
$z-n^{-1/6}$, split the missed-interval event at
$|S|=(z-n^{-1/6})\widetilde V_{nj}(\mu_j)$. Since
$\widetilde V_{nj}(\mu_j)\ge B/2>0$ on $\mathcal G_j$,
\[
\begin{aligned}
 &\p\bigl(|S|>z\widetilde V_{nj}(\bar Z_j),\,\mathcal G_j\bigr)\\
 &=\p\bigl(z\widetilde V_{nj}(\bar Z_j)<|S|\le
                   (z-n^{-1/6})\widetilde V_{nj}(\mu_j),\,\mathcal G_j\bigr)\\
 &\quad+\p\bigl(|S|>z\widetilde V_{nj}(\bar Z_j),\
         |\widetilde T_{nj}(\mu_j)|>z-n^{-1/6},\,\mathcal G_j\bigr)\\
 &\le\p\bigl(z\widetilde V_{nj}(\bar Z_j)<|S|\le
                   (z-n^{-1/6})\widetilde V_{nj}(\mu_j),\,\mathcal G_j\bigr)
       +\p\bigl(|\widetilde T_{nj}(\mu_j)|>z-n^{-1/6}\bigr).
\end{aligned}
\]
We show that the first event on the right is empty for all sufficiently large $n$.
Its two inequalities for $|S|$ would give
\[
\begin{aligned}
 n^{-1/6}
 &\le z-\frac{|S|}{\widetilde V_{nj}(\mu_j)}
 < z\frac{\widetilde V_{nj}(\mu_j)-\widetilde V_{nj}(\bar Z_j)}
           {\widetilde V_{nj}(\mu_j)}\\
 &=z\frac{\widetilde V_{nj}^2(\mu_j)-\widetilde V_{nj}^2(\bar Z_j)}
          {\widetilde V_{nj}(\mu_j)
           \{\widetilde V_{nj}(\mu_j)+\widetilde V_{nj}(\bar Z_j)\}}
 \le z\frac{|\widetilde V_{nj}^2(\mu_j)-\widetilde V_{nj}^2(\bar Z_j)|}
             {\widetilde V_{nj}^2(\mu_j)} .
\end{aligned}
\]
We bound this last numerator. By \eqref{eq:bonf-stat},
$Z_{ij}-\bar Z_j=x_i-S/n$, and both $w\mapsto w_+$ and $w\mapsto\chi_t(w)$ are $1$-Lipschitz. Thus
\begin{equation}\label{eq:bonf-denominator-split}
\begin{aligned}
 |\widetilde V_{nj}^2(\mu_j)-\widetilde V_{nj}^2(\bar Z_j)|
 &\le\left|\sum_i(x_i-S/n)^2-\sum_i x_i^2\right|
      +\sum_i|r_{ij}(\bar Z_j)-r_{ij}(\mu_j)|\\
 &\quad+\sum_i\left|\chi_{\tau_{nj}(\bar Z_j)}(r_{ij}(\mu_j))
                   -\chi_{\tau_{nj}(\mu_j)}(r_{ij}(\mu_j))\right|.
\end{aligned}
\end{equation}
For the first term, $\sum_i x_i=S$ gives
\[
 \left|\sum_i(x_i-S/n)^2-\sum_i x_i^2\right|
 =\left|-\frac{2S}{n}\sum_i x_i+\frac{S^2}{n}\right|=\frac{S^2}{n}.
\]
For the second term, $|\mathcal A_{ij}|\le\kappa$ and
$|\{i:h\in\mathcal A_{ij}\}|\le|\mathcal N_{hj}|\le\kappa$ give
\[
\begin{aligned}
 \sum_i|r_{ij}(\bar Z_j)-r_{ij}(\mu_j)|
 &=\sum_i\left|\sum_{h\in\mathcal A_{ij}\setminus\{i\}}
       \left\{-\frac S n(x_i+x_h)+\frac{S^2}{n^2}\right\}\right|\\
 &\le\frac{2\kappa|S|}{n}\sum_i|x_i|+\frac{\kappa S^2}{n}
 \le 2\kappa|S|\sqrt{\frac{\sum_i x_i^2}{n}}+\frac{\kappa S^2}{n}.
\end{aligned}
\]
For the third term, $|\chi_s(r)-\chi_t(r)|\le|\chi_t(r)|\,|s-t|/t$
for $s\ge0$, $t>0$. Since $\tau_{nj}(\mu_j)>0$ on $\mathcal G_j$,
\[
\begin{aligned}
 &\sum_i\left|\chi_{\tau_{nj}(\bar Z_j)}(r_{ij}(\mu_j))
              -\chi_{\tau_{nj}(\mu_j)}(r_{ij}(\mu_j))\right|\\
 &\qquad\le
 \frac{\sum_i|\chi_{\tau_{nj}(\mu_j)}(r_{ij}(\mu_j))|}
      {\sqrt n\,\tau_{nj}(\mu_j)}
 \;\sqrt n\,|\tau_{nj}(\bar Z_j)-\tau_{nj}(\mu_j)|.
\end{aligned}
\]
For the first factor, each of the $n-\lfloor n-\sqrt n\rfloor=\lceil\sqrt n\rceil$ omitted indices belongs to
at most $\kappa$ neighborhoods. On the remaining neighborhoods, $2|x_ix_h|\le x_i^2+x_h^2$. Hence
\[
\begin{aligned}
 \sum_i|\chi_{\tau_{nj}(\mu_j)}(r_{ij}(\mu_j))|
 &\le \kappa\lceil\sqrt n\rceil\,\tau_{nj}(\mu_j)
    +\frac12\sum_{i:\,\mathcal A_{ij}\subseteq\mathcal I_j(\mu_j)}
       \sum_{h\in\mathcal A_{ij}\setminus\{i\}}(x_i^2+x_h^2)\\
 &\le \kappa\lceil\sqrt n\rceil\,\tau_{nj}(\mu_j)
       +\kappa\sum_{i\in\mathcal I_j(\mu_j)}x_i^2
 \le 3\kappa\sqrt n\,\tau_{nj}(\mu_j).
\end{aligned}
\]
For the second factor, $\sqrt n\,\tau_{nj}(u)=
\min_{|H|=\lfloor n-\sqrt n\rfloor}\sum_{i\in H}(Z_{ij}-u)^2$, so
\[
\begin{aligned}
 \sqrt n\,|\tau_{nj}(\bar Z_j)-\tau_{nj}(\mu_j)|
 &\le\max_{|H|=\lfloor n-\sqrt n\rfloor}
       \left|\sum_{i\in H}\left(-\frac{2S}{n}x_i+\frac{S^2}{n^2}\right)\right|\\
 &\le\frac{2|S|}{n}\sum_i|x_i|+\frac{S^2}{n}
 \le 2|S|\sqrt{\frac{\sum_i x_i^2}{n}}+\frac{S^2}{n}.
\end{aligned}
\]
Substituting the three bounds in \eqref{eq:bonf-denominator-split} gives
\[
 |\widetilde V_{nj}^2(\mu_j)-\widetilde V_{nj}^2(\bar Z_j)|
 \le(1+4\kappa)\left(2|S|\sqrt{\frac{\sum_i x_i^2}{n}}+\frac{S^2}{n}\right).
\]
To divide by $\widetilde V_{nj}^2(\mu_j)$, use the clipped-sum estimate above
and \eqref{eq:bonf-good-event} to obtain
\[
\begin{aligned}
 \sum_i x_i^2
 &\le \widetilde V_{nj}^2(\mu_j)+\sum_i|\chi_{\tau_{nj}(\mu_j)}(r_{ij}(\mu_j))|\\
 &\le \widetilde V_{nj}^2(\mu_j)+3\kappa(1+\sqrt a)B^2
 \le \{1+12\kappa(1+\sqrt a)\}\widetilde V_{nj}^2(\mu_j).
\end{aligned}
\]
On the event under consideration, $|S|\le(z-n^{-1/6})\widetilde V_{nj}(\mu_j)
\le z\widetilde V_{nj}(\mu_j)$. Thus
\[
\begin{aligned}
 n^{-1/6}
 &< z\frac{|\widetilde V_{nj}^2(\mu_j)-\widetilde V_{nj}^2(\bar Z_j)|}
             {\widetilde V_{nj}^2(\mu_j)}\\
 &\le(1+4\kappa)\left(2\sqrt{1+12\kappa(1+\sqrt a)}\,\frac{z^2}{\sqrt n}
                         +\frac{z^3}{n}\right)
 =o(n^{-1/6}),
\end{aligned}
\]
since $1-\Phi(z)=\alpha/(2p)\le e^{-z^2/2}$ gives
$z^2\le 2\log(2p/\alpha)=o(n^{1/3})$. Hence, for all sufficiently large $n$ and every $j$,
\[
 \p\bigl(z\widetilde V_{nj}(\bar Z_j)<|S|\le
             (z-n^{-1/6})\widetilde V_{nj}(\mu_j),\,\mathcal G_j\bigr)=0.
\]

For the remaining probability, $p\to\infty$ and $z=o(n^{1/6})$ give
$0<z-n^{-1/6}\le n^{1/6}/(C_2\theta^{1/3})$ for all sufficiently large $n$,
with $\theta$ as in \eqref{en:cor-constants}. By \eqref{eq:s3-trimmed-cmd}
of Corollary~\ref{cor:s3-trimmed},
\begin{equation}\label{eq:bonf-good-tail}
\begin{aligned}
 \p\bigl(|S|>z\widetilde V_{nj}(\bar Z_j),\,\mathcal G_j\bigr)
 &\le \p\bigl(|\widetilde T_{nj}(\mu_j)|>z-n^{-1/6}\bigr)\\
 &=\p\bigl(\widetilde T_{nj}(\mu_j)>z-n^{-1/6}\bigr)
   +\p\bigl(-\widetilde T_{nj}(\mu_j)>z-n^{-1/6}\bigr)\\
 &\le 2\{1-\Phi(z-n^{-1/6})\}
       \left(1+C_2\theta\frac{1+(z-n^{-1/6})^3}{\sqrt n}\right).
\end{aligned}
\end{equation}

\emph{For the second probability in \eqref{eq:bonf-coordinate-split}.}
Use $D^2,L,\delta,t_-,t_+$ and $V_{g_-}$ for the normalized observations $x_i/B$.
Their cutoff is $\tau_{nj}(\mu_j)/B^2$. By \eqref{en:cor-moment-comparison} and
\eqref{en:cor-theta-bound} in the proof of Corollary~\ref{cor:s3-trimmed},
\[
 1/\kappa\le D^2\le\sqrt a,\qquad L\le a/n,\qquad
 2\delta\le2\theta/\sqrt n\le\min\{1/16,1/C_4\}
\]
for all sufficiently large $n$, uniformly in $j$. By \eqref{en:proof-endpoints} and
\eqref{en:envelope-order}, on $\{t_-\le\tau_{nj}(\mu_j)/B^2\le t_+\}$ we have
\[
 0< D^2/4\le\sqrt n\,\tau_{nj}(\mu_j)/B^2\le D^2+1\le\sqrt a+1,
 \qquad \widetilde V_{nj}(\mu_j)/B\ge V_{g_-}.
\]
It follows from \eqref{eq:bonf-good-event} that
\[
 \p(\mathcal G_j^c)
 \le\p\left(\frac{\tau_{nj}(\mu_j)}{B^2}<t_-\right)
    +\p\left(\frac{\tau_{nj}(\mu_j)}{B^2}>t_+\right)
    +\p(V_{g_-}<1/2).
\]
Apply \eqref{en:cutoff-lower-probability}, \eqref{en:cutoff-probability} and
\eqref{en:zero-denominator-use} in the proof of Theorem~\ref{thm:s3-main} at $x=1$.
For the three terms, respectively, we obtain
\begin{align*}
 \p\left(\frac{\tau_{nj}(\mu_j)}{B^2}<t_-\right)
 &\le e^{-D^4/(8\kappa L)}
 \le e^{-n/(8\kappa^3a)}
 \le e^{-\sqrt n/(8\kappa)},\\
 \p\left(\frac{\tau_{nj}(\mu_j)}{B^2}>t_+\right)
 &\le \exp\left\{-\frac{1}{2\kappa\{L+\sqrt{L/\lceil\sqrt n\rceil}\}}\right\}
      +e^{-\lceil\sqrt n\rceil/(2\kappa)}\\
 &\le 2e^{-\sqrt n/(4\kappa)},\\
 \p(V_{g_-}<1/2)
 &\le 2e^{-1/(32\kappa^3\sqrt L)}
 \le 2e^{-\sqrt n/(32\kappa^3\sqrt a)} .
\end{align*}
For the upper tail, $\lceil\sqrt n\rceil\ge\sqrt n$ and
$L+\sqrt{L/\lceil\sqrt n\rceil}\le a/n+\sqrt a/n^{3/4}\le2/\sqrt n$ eventually.
Since $\kappa\sqrt a\ge1$, summing gives
\[
 \p(\mathcal G_j^c)\le 5e^{-\sqrt n/(32\kappa^3\sqrt a)} .
\]

Substituting \eqref{eq:bonf-good-tail} and the bound for $\p(\mathcal G_j^c)$ in
\eqref{eq:bonf-coordinate-split}, summing in
\eqref{eq:bonf-union} and using $2p\{1-\Phi(z)\}=\alpha$, we obtain
\[
\begin{aligned}
 1-\p\left(\bigcap_{j=1}^p\{\mu_j\in I_{nj}\}\right)
 &\le \alpha\,\frac{1-\Phi(z-n^{-1/6})}{1-\Phi(z)}
      \left(1+C_2\theta\frac{1+(z-n^{-1/6})^3}{\sqrt n}\right)\\
 &\quad+5e^{\log p-\sqrt n/(32\kappa^3\sqrt a)} .
\end{aligned}
\]
For the tail ratio, Mills' inequality gives
\[
 0\le\log\frac{1-\Phi(z-n^{-1/6})}{1-\Phi(z)}
 =\int_{z-n^{-1/6}}^z\frac{\phi(v)}{1-\Phi(v)}\,dv
 \le n^{-1/6}(z+1)\longrightarrow0.
\]
Since $(1+z^3)/\sqrt n\to0$ and $\log p=o(n^{1/3})$, we conclude that
\[
 \liminf_{n\to\infty}\p\left(\bigcap_{j=1}^{p_n}\{\mu_j\in I_{nj}\}\right)
 \ge1-\alpha .\qedhere
\]
\end{proof}

\subsection{Proof of Theorem~\ref{cor:dependency-graph-cmd}}

\begin{proof}
To deduce \eqref{eq:graph-cmd} from \eqref{eq:s3-trimmed-cmd} of Corollary~\ref{cor:s3-trimmed},
we need a neighborhood bound in terms of the maximum degree $d$.
By \eqref{eq:graph-neighborhoods}, $\mathcal A_i$ is the closed ball of
radius one about $i$. Take $\mathcal B_i$ to be the closed ball of radius two.
There are no edges from $i$ to $\mathcal A_i^c$ or from $\mathcal A_i$ to
$\mathcal B_i^c$, so the dependency-graph property gives \textup{(LD1)} and \textup{(LD2)}.
If $j\in\mathcal N_i$, a vertex in $\mathcal B_i\cap\mathcal B_j$ is within
two steps of both $i$ and $j$. Hence $\mathcal N_i$ lies in the closed ball
of radius four about $i$. Each vertex in this ball can be reached in four
steps allowing stays, with at most $d+1$ choices per step. Thus
$\max_i|\mathcal N_i|\le(d+1)^4$. The fourth-moment bound
\eqref{eq:graph-fourth-moment} is precisely \eqref{eq:s3-scaled-moments}.
Substituting $\kappa=(d+1)^4$ in \eqref{en:cor-constants} gives
\[
\begin{aligned}
 \theta &= (d+1)^{16}e^{3(d+1)^4}\sqrt a(1+\sqrt a)^{3/2},\\
 \theta^{1/3} &= (d+1)^{16/3}e^{(d+1)^4}a^{1/6}(1+\sqrt a)^{1/2}.
\end{aligned}
\]
The second identity gives the range \eqref{eq:graph-deviation-range}, and
the first gives the error bound in \eqref{eq:graph-cmd} for both tails. For fixed $d$ and $a$, the
right-hand side of \eqref{eq:graph-cmd} tends to zero uniformly on
$0<x\le b_n$ since $(1+b_n^3)/\sqrt n\to0$.
\end{proof}

\subsection{Proof of Theorem~\ref{cor:graph-incomplete-u}}

\begin{proof}
By \eqref{eq:graph-incomplete-u}, $n(U_{N,H}-\mu_h)=\sum_{e\in E(H_N)}X_e$, so we apply
\eqref{eq:graph-cmd} of Theorem~\ref{cor:dependency-graph-cmd} to the centered edge scores.
Join two edges of $H_N$ when they share an endpoint. This gives the line
graph of $H_N$. Two collections of edges with no endpoint in common
involve disjoint sets of independent observations, so the line graph is
a dependency graph. For an edge $\{u,w\}$, the other edges at $u$ and at $w$
form disjoint sets because $H_N$ is simple. The corresponding vertex
in the line graph has degree $d_u+d_w-2\le2(d-1)$.

For the fourth-moment hypothesis \eqref{eq:graph-fourth-moment}, \eqref{eq:graph-u-moments}
gives $\e X_e^4=av^2$. It suffices to show $B^2\ge nv$. In the variance
of $\sum_e X_e$, disjoint edges have zero covariance. For two distinct
edges sharing a vertex, conditional independence given the shared
observation and symmetry of $h$ give the covariance
\[
 \zeta=\va\bigl(\e\{h(Z_1,Z_2)\mid Z_1\}\bigr)\ge0 .
\]
Each unordered pair of intersecting edges is counted exactly once at its
common vertex. Summing the covariances therefore gives
\begin{equation}\label{eq:graph-u-variance}
 B^2=n^2\va(U_{N,H})=nv+2\zeta\sum_{u=1}^N\binom{d_u}{2}\ge nv.
\end{equation}
Therefore $\e X_e^4=av^2\le aB^4/n^2$ for every $e$.
The degree and moment bounds now allow us to apply
Theorem~\ref{cor:dependency-graph-cmd} with degree bound $2(d-1)$.
Since $1+2(d-1)=2d-1$, substituting $2(d-1)$ for $d$ and $n=|E(H_N)|$ in \eqref{eq:graph-deviation-range}
and \eqref{eq:graph-cmd} gives the range \eqref{eq:graph-u-range} and the bound
\eqref{eq:graph-u-cmd}, respectively. The left-tail assertion follows by the same substitution. If the average degree is bounded away from zero,
then $n\asymp N$ since $2n/N\le d$. Thus $b_N=o(N^{1/6})$ implies
$b_N=o(n^{1/6})$ and $(1+b_N^3)/\sqrt n\to0$.
\end{proof}

\begin{acks}[Declaration on the use of AI tools]
The main results, proof strategies, and core proofs in this paper were developed by the authors. AI tools (including ChatGPT and Gemini) were used to assist with the proofs of some auxiliary lemmas, check proofs, adjust the structure of the manuscript, and improve the exposition. All proofs have been independently verified by the authors, who take full responsibility for the content of this paper.
\end{acks}

\bibliographystyle{imsart-nameyear}
\bibliography{refs}

\begin{thebibliography}{31}

\bibitem[\protect\citeauthoryear{Baldi and Rinott}{1989}]{Baldi-and-Rinott1989}
\begin{barticle}[author]
\bauthor{\bsnm{Baldi},~\bfnm{Pierre}\binits{P.}} \AND
  \bauthor{\bsnm{Rinott},~\bfnm{Yosef}\binits{Y.}}
(\byear{1989}).
\btitle{On normal approximations of distributions in terms of dependency
  graphs}.
\bjournal{The Annals of Probability}
\bvolume{17}
\bpages{1646--1650}.
\bdoi{10.1214/aop/1176991178}
\end{barticle}
\endbibitem

\bibitem[\protect\citeauthoryear{Barbour, Karo{\'n}ski and
  Ruci{\'n}ski}{1989}]{BARBOUR1989125}
\begin{barticle}[author]
\bauthor{\bsnm{Barbour},~\bfnm{A.~D.}\binits{A.~D.}},
  \bauthor{\bsnm{Karo{\'n}ski},~\bfnm{Micha{\l}}\binits{M.}} \AND
  \bauthor{\bsnm{Ruci{\'n}ski},~\bfnm{Andrzej}\binits{A.}}
(\byear{1989}).
\btitle{A central limit theorem for decomposable random variables with
  applications to random graphs}.
\bjournal{Journal of Combinatorial Theory, Series B}
\bvolume{47}
\bpages{125--145}.
\bdoi{10.1016/0095-8956(89)90014-2}
\end{barticle}
\endbibitem

\bibitem[\protect\citeauthoryear{Blom}{1976}]{Blom1976}
\begin{barticle}[author]
\bauthor{\bsnm{Blom},~\bfnm{Gunnar}\binits{G.}}
(\byear{1976}).
\btitle{Some properties of incomplete {$U$}-statistics}.
\bjournal{Biometrika}
\bvolume{63}
\bpages{573--580}.
\bdoi{10.1093/biomet/63.3.573}
\end{barticle}
\endbibitem

\bibitem[\protect\citeauthoryear{Cai, Shao and
  Zhang}{2026}]{Cai-Shao-Zhang2026}
\begin{bmisc}[author]
\bauthor{\bsnm{Cai},~\bfnm{Zhi-Jun}\binits{Z.-J.}},
  \bauthor{\bsnm{Shao},~\bfnm{Qi-Man}\binits{Q.-M.}} \AND
  \bauthor{\bsnm{Zhang},~\bfnm{Zhuo-Song}\binits{Z.-S.}}
(\byear{2026}).
\btitle{Refined {Berry--Esseen} bounds under local dependence}.
\bhowpublished{arXiv preprint arXiv:2602.02217}.
\bdoi{10.48550/arXiv.2602.02217}
\end{bmisc}
\endbibitem

\bibitem[\protect\citeauthoryear{Chen, Fang and
  Shao}{2013}]{Chen-Fang-Shao2013}
\begin{barticle}[author]
\bauthor{\bsnm{Chen},~\bfnm{Louis H.~Y.}\binits{L.~H.~Y.}},
  \bauthor{\bsnm{Fang},~\bfnm{Xiao}\binits{X.}} \AND
  \bauthor{\bsnm{Shao},~\bfnm{Qi-Man}\binits{Q.-M.}}
(\byear{2013}).
\btitle{From {Stein} identities to moderate deviations}.
\bjournal{The Annals of Probability}
\bvolume{41}
\bpages{262--293}.
\bdoi{10.1214/12-AOP746}
\end{barticle}
\endbibitem

\bibitem[\protect\citeauthoryear{Chen, Goldstein and
  Shao}{2011}]{chen2010normal}
\begin{bbook}[author]
\bauthor{\bsnm{Chen},~\bfnm{Louis H.~Y.}\binits{L.~H.~Y.}},
  \bauthor{\bsnm{Goldstein},~\bfnm{Larry}\binits{L.}} \AND
  \bauthor{\bsnm{Shao},~\bfnm{Qi-Man}\binits{Q.-M.}}
(\byear{2011}).
\btitle{{Normal Approximation by Stein's Method}}.
\bseries{Probability and Its Applications}.
\bpublisher{Springer-Verlag}, \baddress{Berlin, Heidelberg}.
\bdoi{10.1007/978-3-642-15007-4}
\end{bbook}
\endbibitem

\bibitem[\protect\citeauthoryear{Chen and Kato}{2019}]{Chen-Kato2019}
\begin{barticle}[author]
\bauthor{\bsnm{Chen},~\bfnm{Xiaohui}\binits{X.}} \AND
  \bauthor{\bsnm{Kato},~\bfnm{Kengo}\binits{K.}}
(\byear{2019}).
\btitle{Randomized incomplete {$U$}-statistics in high dimensions}.
\bjournal{The Annals of Statistics}
\bvolume{47}
\bpages{3127--3156}.
\bdoi{10.1214/18-AOS1773}
\end{barticle}
\endbibitem

\bibitem[\protect\citeauthoryear{Chen and Shao}{2004}]{ChenandShao}
\begin{barticle}[author]
\bauthor{\bsnm{Chen},~\bfnm{Louis H.~Y.}\binits{L.~H.~Y.}} \AND
  \bauthor{\bsnm{Shao},~\bfnm{Qi-Man}\binits{Q.-M.}}
(\byear{2004}).
\btitle{{Normal approximation under local dependence}}.
\bjournal{The Annals of Probability}
\bvolume{32}
\bpages{1985--2028}.
\bdoi{10.1214/009117904000000450}
\end{barticle}
\endbibitem

\bibitem[\protect\citeauthoryear{Chen et~al.}{2016}]{Chen-Shao-Wu-Xu2016}
\begin{barticle}[author]
\bauthor{\bsnm{Chen},~\bfnm{Xiaohong}\binits{X.}},
  \bauthor{\bsnm{Shao},~\bfnm{Qi-Man}\binits{Q.-M.}},
  \bauthor{\bsnm{Wu},~\bfnm{Wei~Biao}\binits{W.~B.}} \AND
  \bauthor{\bsnm{Xu},~\bfnm{Lihu}\binits{L.}}
(\byear{2016}).
\btitle{Self-normalized {Cram{\'e}r}-type moderate deviations under
  dependence}.
\bjournal{The Annals of Statistics}
\bvolume{44}
\bpages{1593--1617}.
\bdoi{10.1214/15-AOS1429}
\end{barticle}
\endbibitem

\bibitem[\protect\citeauthoryear{Chernozhukov, Chetverikov and
  Kato}{2013}]{Chernozhukov-Chetverikov-Kato2013}
\begin{barticle}[author]
\bauthor{\bsnm{Chernozhukov},~\bfnm{Victor}\binits{V.}},
  \bauthor{\bsnm{Chetverikov},~\bfnm{Denis}\binits{D.}} \AND
  \bauthor{\bsnm{Kato},~\bfnm{Kengo}\binits{K.}}
(\byear{2013}).
\btitle{{Gaussian} approximations and multiplier bootstrap for maxima of sums
  of high-dimensional random vectors}.
\bjournal{The Annals of Statistics}
\bvolume{41}
\bpages{2786--2819}.
\bdoi{10.1214/13-AOS1161}
\end{barticle}
\endbibitem

\bibitem[\protect\citeauthoryear{Chernozhukov, Chetverikov and
  Kato}{2017}]{MR3693963}
\begin{barticle}[author]
\bauthor{\bsnm{Chernozhukov},~\bfnm{Victor}\binits{V.}},
  \bauthor{\bsnm{Chetverikov},~\bfnm{Denis}\binits{D.}} \AND
  \bauthor{\bsnm{Kato},~\bfnm{Kengo}\binits{K.}}
(\byear{2017}).
\btitle{Central limit theorems and bootstrap in high dimensions}.
\bjournal{The Annals of Probability}
\bvolume{45}
\bpages{2309--2352}.
\bdoi{10.1214/16-AOP1113}
\end{barticle}
\endbibitem

\bibitem[\protect\citeauthoryear{Cram{\'e}r}{1938}]{Cramer1938}
\begin{barticle}[author]
\bauthor{\bsnm{Cram{\'e}r},~\bfnm{Harald}\binits{H.}}
(\byear{1938}).
\btitle{Sur un nouveau th{\'e}or{\`e}me-limite de la th{\'e}orie des
  probabilit{\'e}s}.
\bjournal{Actualit{\'e}s Scientifiques et Industrielles}
\bvolume{736}
\bpages{5--23}.
\end{barticle}
\endbibitem

\bibitem[\protect\citeauthoryear{de~la Pe{\~n}a, Lai and
  Shao}{2009}]{pena2009self}
\begin{bbook}[author]
\bauthor{\bparticle{de~la} \bsnm{Pe{\~n}a},~\bfnm{Victor~H.}\binits{V.~H.}},
  \bauthor{\bsnm{Lai},~\bfnm{Tze~Leung}\binits{T.~L.}} \AND
  \bauthor{\bsnm{Shao},~\bfnm{Qi-Man}\binits{Q.-M.}}
(\byear{2009}).
\btitle{{Self-Normalized Processes: Limit Theory and Statistical
  Applications}}.
\bseries{Probability and Its Applications}.
\bpublisher{Springer-Verlag}, \baddress{Berlin, Heidelberg}.
\bdoi{10.1007/978-3-540-85636-8}
\end{bbook}
\endbibitem

\bibitem[\protect\citeauthoryear{Fan and Shao}{2025}]{Fan-Shao2025}
\begin{barticle}[author]
\bauthor{\bsnm{Fan},~\bfnm{Xiequan}\binits{X.}} \AND
  \bauthor{\bsnm{Shao},~\bfnm{Qi-Man}\binits{Q.-M.}}
(\byear{2025}).
\btitle{Self-normalized {Cram{\'e}r} type moderate deviations for martingales
  and applications}.
\bjournal{Bernoulli}
\bvolume{31}
\bpages{130--161}.
\bdoi{10.3150/24-BEJ1722}
\end{barticle}
\endbibitem

\bibitem[\protect\citeauthoryear{Fang, Luo and Shao}{2020}]{Fang-Luo-Shao2020}
\begin{barticle}[author]
\bauthor{\bsnm{Fang},~\bfnm{Xiao}\binits{X.}},
  \bauthor{\bsnm{Luo},~\bfnm{Li}\binits{L.}} \AND
  \bauthor{\bsnm{Shao},~\bfnm{Qi-Man}\binits{Q.-M.}}
(\byear{2020}).
\btitle{A refined {Cram{\'e}r}-type moderate deviation for sums of local
  statistics}.
\bjournal{Bernoulli}
\bvolume{26}
\bpages{2319--2352}.
\bdoi{10.3150/20-BEJ1195}
\end{barticle}
\endbibitem

\bibitem[\protect\citeauthoryear{Gao, Shao and Shi}{2022}]{Lan-Gao}
\begin{barticle}[author]
\bauthor{\bsnm{Gao},~\bfnm{Lan}\binits{L.}},
  \bauthor{\bsnm{Shao},~\bfnm{Qi-Man}\binits{Q.-M.}} \AND
  \bauthor{\bsnm{Shi},~\bfnm{Jiasheng}\binits{J.}}
(\byear{2022}).
\btitle{{Refined Cram{\'e}r-type moderate deviation theorems for general
  self-normalized sums with applications to dependent random variables and
  winsorized mean}}.
\bjournal{The Annals of Statistics}
\bvolume{50}
\bpages{673--697}.
\bdoi{10.1214/21-AOS2122}
\end{barticle}
\endbibitem

\bibitem[\protect\citeauthoryear{Janson}{1984}]{Janson1984}
\begin{barticle}[author]
\bauthor{\bsnm{Janson},~\bfnm{Svante}\binits{S.}}
(\byear{1984}).
\btitle{The asymptotic distributions of incomplete {$U$}-statistics}.
\bjournal{Zeitschrift f{\"u}r Wahrscheinlichkeitstheorie und Verwandte Gebiete}
\bvolume{66}
\bpages{495--505}.
\bdoi{10.1007/BF00531887}
\end{barticle}
\endbibitem

\bibitem[\protect\citeauthoryear{Jing, Shao and Wang}{2003}]{Shao-and-Jing2003}
\begin{barticle}[author]
\bauthor{\bsnm{Jing},~\bfnm{Bing-Yi}\binits{B.-Y.}},
  \bauthor{\bsnm{Shao},~\bfnm{Qi-Man}\binits{Q.-M.}} \AND
  \bauthor{\bsnm{Wang},~\bfnm{Qiying}\binits{Q.}}
(\byear{2003}).
\btitle{{Self-normalized Cram{\'e}r-type large deviations for independent
  random variables}}.
\bjournal{The Annals of Probability}
\bvolume{31}
\bpages{2167--2215}.
\bdoi{10.1214/aop/1068646382}
\end{barticle}
\endbibitem

\bibitem[\protect\citeauthoryear{Liu and
  Zhang}{2023}]{Liu-and-zhang-Cramer-type}
\begin{barticle}[author]
\bauthor{\bsnm{Liu},~\bfnm{Song-Hao}\binits{S.-H.}} \AND
  \bauthor{\bsnm{Zhang},~\bfnm{Zhuo-Song}\binits{Z.-S.}}
(\byear{2023}).
\btitle{{Cram{\'e}r-type moderate deviations under local dependence}}.
\bjournal{The Annals of Applied Probability}
\bvolume{33}
\bpages{4747--4797}.
\bdoi{10.1214/23-AAP1931}
\end{barticle}
\endbibitem

\bibitem[\protect\citeauthoryear{Miglioli and Awan}{2026}]{Miglioli-Awan2026}
\begin{bmisc}[author]
\bauthor{\bsnm{Miglioli},~\bfnm{Cesare}\binits{C.}} \AND
  \bauthor{\bsnm{Awan},~\bfnm{Jordan}\binits{J.}}
(\byear{2026}).
\btitle{Incomplete {$U$}-statistics of equireplicate designs: {Berry--Esseen}
  bound and efficient construction}.
\bhowpublished{arXiv preprint arXiv:2510.20755}.
\bdoi{10.48550/arXiv.2510.20755}
\end{bmisc}
\endbibitem

\bibitem[\protect\citeauthoryear{Petrov}{1975}]{petrov1975sums}
\begin{bbook}[author]
\bauthor{\bsnm{Petrov},~\bfnm{V.~V.}\binits{V.~V.}}
(\byear{1975}).
\btitle{{Sums of Independent Random Variables}}.
\bseries{Ergebnisse der Mathematik und ihrer Grenzgebiete}
\bvolume{82}.
\bpublisher{Springer-Verlag}, \baddress{Berlin, Heidelberg}.
\bdoi{10.1007/978-3-642-65809-9}
\end{bbook}
\endbibitem

\bibitem[\protect\citeauthoryear{Qiu, Chen and Shao}{2025}]{Qiu-Chen-Shao2025}
\begin{barticle}[author]
\bauthor{\bsnm{Qiu},~\bfnm{Jingkun}\binits{J.}},
  \bauthor{\bsnm{Chen},~\bfnm{Song~Xi}\binits{S.~X.}} \AND
  \bauthor{\bsnm{Shao},~\bfnm{Qi-Man}\binits{Q.-M.}}
(\byear{2025}).
\btitle{Self-normalized {Cram{\'e}r} type moderate deviation theorem for
  {Gaussian} approximation}.
\bjournal{The Annals of Statistics}
\bvolume{53}
\bpages{1319--1346}.
\bdoi{10.1214/25-AOS2507}
\end{barticle}
\endbibitem

\bibitem[\protect\citeauthoryear{Rai{\v{c}}}{2007}]{Raic2007}
\begin{barticle}[author]
\bauthor{\bsnm{Rai{\v{c}}},~\bfnm{Martin}\binits{M.}}
(\byear{2007}).
\btitle{{CLT}-related large deviation bounds based on {Stein}'s method}.
\bjournal{Advances in Applied Probability}
\bvolume{39}
\bpages{731--752}.
\bdoi{10.1239/aap/1189518636}
\end{barticle}
\endbibitem

\bibitem[\protect\citeauthoryear{Shao}{1997}]{Shao1997}
\begin{barticle}[author]
\bauthor{\bsnm{Shao},~\bfnm{Qi-Man}\binits{Q.-M.}}
(\byear{1997}).
\btitle{Self-normalized large deviations}.
\bjournal{The Annals of Probability}
\bvolume{25}
\bpages{285--328}.
\bdoi{10.1214/aop/1024404289}
\end{barticle}
\endbibitem

\bibitem[\protect\citeauthoryear{Shao}{1999}]{shao1999cramer}
\begin{barticle}[author]
\bauthor{\bsnm{Shao},~\bfnm{Qi-Man}\binits{Q.-M.}}
(\byear{1999}).
\btitle{A Cram{\'e}r type large deviation result for Student's
  {$t$}-statistic}.
\bjournal{Journal of Theoretical Probability}
\bvolume{12}
\bpages{385--398}.
\bdoi{10.1023/A:1021626127372}
\end{barticle}
\endbibitem

\bibitem[\protect\citeauthoryear{Shao}{2010}]{ShaoX2010}
\begin{barticle}[author]
\bauthor{\bsnm{Shao},~\bfnm{Xiaofeng}\binits{X.}}
(\byear{2010}).
\btitle{A self-normalized approach to confidence interval construction in time
  series}.
\bjournal{Journal of the Royal Statistical Society: Series B (Statistical
  Methodology)}
\bvolume{72}
\bpages{343--366}.
\bdoi{10.1111/j.1467-9868.2009.00737.x}
\end{barticle}
\endbibitem

\bibitem[\protect\citeauthoryear{Shao and Wang}{2013}]{shao-and-wang2013survey}
\begin{barticle}[author]
\bauthor{\bsnm{Shao},~\bfnm{Qi-Man}\binits{Q.-M.}} \AND
  \bauthor{\bsnm{Wang},~\bfnm{Qiying}\binits{Q.}}
(\byear{2013}).
\btitle{{Self-normalized limit theorems: A survey}}.
\bjournal{Probability Surveys}
\bvolume{10}
\bpages{69--93}.
\bdoi{10.1214/13-PS216}
\end{barticle}
\endbibitem

\bibitem[\protect\citeauthoryear{Shao and Zhou}{2016}]{Shao-and-Zhou2016}
\begin{barticle}[author]
\bauthor{\bsnm{Shao},~\bfnm{Qi-Man}\binits{Q.-M.}} \AND
  \bauthor{\bsnm{Zhou},~\bfnm{Wen-Xin}\binits{W.-X.}}
(\byear{2016}).
\btitle{{Cram{\'e}r type moderate deviation theorems for self-normalized
  processes}}.
\bjournal{Bernoulli}
\bvolume{22}
\bpages{2029--2079}.
\bdoi{10.3150/15-BEJ719}
\end{barticle}
\endbibitem

\bibitem[\protect\citeauthoryear{Shevtsova}{2010}]{Shevtsova2010}
\begin{barticle}[author]
\bauthor{\bsnm{Shevtsova},~\bfnm{Irina~G.}\binits{I.~G.}}
(\byear{2010}).
\btitle{An improvement of convergence rate estimates in the {Lyapunov}
  theorem}.
\bjournal{Doklady Mathematics}
\bvolume{82}
\bpages{862--864}.
\bdoi{10.1134/S1064562410060062}
\end{barticle}
\endbibitem

\bibitem[\protect\citeauthoryear{Stein}{1972}]{stein1972bound}
\begin{binproceedings}[author]
\bauthor{\bsnm{Stein},~\bfnm{Charles}\binits{C.}}
(\byear{1972}).
\btitle{A bound for the error in the normal approximation to the distribution
  of a sum of dependent random variables}.
In \bbooktitle{Proceedings of the {S}ixth {B}erkeley {S}ymposium on
  {M}athematical {S}tatistics and {P}robability, {V}ol. {II}: {P}robability
  {T}heory}
\bpages{583--602}.
\bpublisher{Univ. California Press}, \baddress{Berkeley, CA}.
\end{binproceedings}
\endbibitem

\bibitem[\protect\citeauthoryear{Zhang}{2024}]{zhang2021berryesseen}
\begin{barticle}[author]
\bauthor{\bsnm{Zhang},~\bfnm{Zhuo-Song}\binits{Z.-S.}}
(\byear{2024}).
\btitle{{Berry--Esseen} bounds for self-normalized sums of locally dependent
  random variables}.
\bjournal{Science China Mathematics}
\bvolume{67}
\bpages{2629--2652}.
\bdoi{10.1007/s11425-023-2189-9}
\end{barticle}
\endbibitem

\end{thebibliography}
\end{document}